\documentclass[11pt,reqno]{amsart}
\usepackage[letterpaper,textwidth=6.08in,textheight=8.78in,centering]{geometry}
\usepackage[T1]{fontenc}
\usepackage{lmodern,amsmath,amssymb,amsthm}
\usepackage{tikz}
\usetikzlibrary{arrows.meta}
\usepackage[expansion=false]{microtype}
\usepackage[hidelinks]{hyperref}
\hypersetup{pdftitle={Canonical symplectic forms on Horikawa surfaces},pdfauthor={Anar Akhmedov, Denis Auroux, and Ludmil Katzarkov}}
\newtheorem{proposition}{Proposition}[section]
\newtheorem{lemma}[proposition]{Lemma}

\newtheorem*{mainthm}{Theorem A}
\newtheorem*{higherthm}{Theorem B}
\newtheorem*{pencilthm}{Theorem D}
\newtheorem*{spherecor}{Corollary C}
\theoremstyle{definition}

\newcommand{\F}{\mathbb F}
\newcommand{\PP}{\mathbb P}
\renewcommand{\Re}{\operatorname{Re}}
\renewcommand{\Im}{\operatorname{Im}}
\newcommand{\PD}{\operatorname{PD}}
\newcommand{\Xsp}{X_{\mathrm{sp}}}
\newcommand{\Xgen}{X_{\mathrm{gen}}}
\title[Canonical forms on Horikawa surfaces]{Canonical symplectic forms on\\ Horikawa surfaces}
\author{Anar Akhmedov}
\address{School of Mathematics, University of Minnesota, Minneapolis, MN 55455, USA}
\curraddr{Visiting Scholar, Department of Mathematics, Harvard University, 1 Oxford Street, Cambridge, MA 02138, USA}
\email{akhmedov@umn.edu, akhmedov@math.harvard.edu}
\author{Denis Auroux}
\address{Department of Mathematics, Harvard University, Cambridge, MA 02138, USA}
\email{auroux@math.harvard.edu}
\author{Ludmil Katzarkov}
\address{Department of Mathematics, University of Miami, Ungar Building, 1365 Memorial Drive, Coral Gables, FL 33146, USA}
\curraddr{Simons Center for Geometry and Physics, Stony Brook University, Stony Brook, NY 11794-3636, USA}
\email{Ludmil.Katzarkov@scgp.stonybrook.edu, l.katzarkov@miami.edu}
\subjclass[2020]{Primary 53D35, 57K40; Secondary 14J29.}
\keywords{Horikawa surface, canonical symplectic form, Luttinger surgery, Lagrangian disk, Lefschetz pencil, Hurwitz equivalence}
\date{}
\begin{document}
\begin{abstract}
We prove that Horikawa surfaces in the two deformation families with
\(K^2=16\) and \(p_g=10\), equipped with their canonical K\"ahler forms,
are symplectomorphic, answering a longstanding open question in
4-dimensional symplectic topology. We give two proofs. The first uses the description
of the two surfaces as genus-two fiber sums whose gluing maps differ by
a Dehn twist, and relies on the construction of suitable Lagrangian disks
in the two summands to arrive at a pair of symplectomorphisms whose
boundary restrictions differ by the desired fiberwise twist.
The second establishes the Hurwitz equivalence of the monodromy
factorizations of the canonical pencils on the two surfaces.
We extend the first construction to the higher Horikawa pairs with
\(K^2=16m\), \(m\geq 1\). We also show that the classes of embedded
Lagrangian spheres generate the orthogonal complement of the canonical
class in integral homology, which has rank one
more than the span of the algebraic vanishing cycles.
Every class of square $-2$ in this orthogonal complement is
represented by a Lagrangian sphere, and the group generated by Dehn
twists about Lagrangian spheres acts transitively on these classes.
\end{abstract}
\maketitle

\section{Introduction}\label{sec:setup}

A minimal complex surface of general type carries a canonical
symplectic structure which, up to symplectomorphism, depends only
on the deformation type of the surface \cite{Catanese}. A longstanding test case
for the converse is provided by the Horikawa surfaces. In his
classification of surfaces on the Noether line \(K^2=2p_g-4\),
Horikawa \cite{Horikawa} showed that for each \(m\geq 1\) there
are two deformation types with \(K^2=16m\) and \(p_g=8m+2\).
The corresponding surfaces are simply connected and homeomorphic.
Are they diffeomorphic? Are they symplectomorphic with respect to
their canonical forms? Both questions are discussed by Fintushel
and Stern \cite[Lectures~1 and~6]{FS} and appear as Problem~4.94
in the K3 problem list of Baykur, Kirby and Ruberman \cite{BKR}.
Donaldson singles out the first pair (with $K^2=16$) in his survey of the
classification problem for smooth 4-manifolds \cite[\S5.1.1]{DonaldsonSurvey}.

The first and third authors recently constructed, for each $m$, a
diffeomorphism between the two surfaces preserving the integral
canonical class \cite[Theorem~A]{smooth}. In this paper we answer
the symplectic question affirmatively as well.

We first consider the pair with \(K^2=16\) and \(p_g=10\).
Both surfaces admit genus-two fibrations. Let \(\Xsp\) be the double cover of the Hirzebruch surface \(\F_6\) branched along its exceptional section ``at infinity'' \(S\) (with $S^2=-6$) and a disjoint smooth member of \(|5S_+|\), where \(f\) is a ruling fiber and \(S_+=S+6f\) is the class of a section of square $+6$ disjoint from $S$. Let \(\Xgen\) be the double cover of \(\PP^1\times\PP^1\) branched along a smooth curve of bidegree \((6,12)\). On each surface the canonical class is ample. We call a K\"ahler form in this class a canonical form.

\begin{mainthm}
Let \(\omega_{\mathrm{sp}}\) and \(\omega_{\mathrm{gen}}\) be canonical forms on \(\Xsp\) and \(\Xgen\), respectively. There exists a diffeomorphism \(\Phi:\Xsp\to\Xgen\) such that
\[
                   \Phi^*\omega_{\mathrm{gen}}=\omega_{\mathrm{sp}} .
\]
\end{mainthm}

A difficulty in comparing the two surfaces is that no homeomorphism
between them can identify the homology classes of the fibers of their
genus-two fibrations \cite[Proposition~6.2]{smooth}
(see also \cite[Proposition~2.11]{Auroux}).

We give two independent proofs of Theorem~A. The first, in
Sections~\ref{sec:forms}--\ref{sec:comparison}, uses the genus-two
Lefschetz fibrations on the two surfaces to construct a symplectomorphism
which necessarily fails to preserve these fibrations; this proof extends to the
higher Horikawa pairs. The second, in
Sections~\ref{sec:canonical-pencils}--\ref{sec:hurwitz}, uses instead the
more intrinsic description of the two surfaces by their canonical pencils,
and establishes the Hurwitz equivalence of their genus~17 monodromy
factorizations computed in \cite{Auroux}
(Theorem~D below). These last two sections can be read independently
of Sections~\ref{sec:forms}--\ref{sec:sphere-span}.

The starting point for the first proof is the observation that the
two surfaces can be obtained from each other by a Luttinger surgery
on a Lagrangian torus in \(\Xsp\) \cite[Theorem~4.3]{Auroux}.
Downstairs, this surgery braids the exceptional section with one sheet
of the other branch component. The resulting branch curve is connected,
and its double cover carries the canonical form of \(\Xgen\).
Thus it suffices to identify the canonical form on \(\Xsp\) with the
form obtained after surgery.

In terms of the genus-two fibrations, the two surfaces are fiber sums
of the same two pieces, and the surgery changes the gluing map by a
Dehn twist in the fiber. The key idea used by the first and third
authors in their smooth comparison result \cite{smooth} is to factor
this fiberwise twist into two twists supported near the same rim torus,
neither of which preserves the fibration. We construct a symplectomorphism
of each piece whose boundary restriction represents the corresponding
twist class. By computing the two maps in a collar of the gluing
hypersurface, we show that their boundary restrictions differ by the
desired fiberwise twist after a Hamiltonian correction.

The bulk of the first proof consists in constructing Lagrangian analogues
of the two $(-1)$-framed disks used in \cite{smooth} to extend the
boundary twists over the two pieces. On the first side, a neighborhood
of the distinguished section lying over the exceptional section of the
Hirzebruch surface supplies a Lagrangian disk. On the second side
we start with two copies of this construction. To each disk we
attach a Lagrangian annulus running along a vanishing thimble of
the genus-two fibration, so that its boundary now goes once around
the vanishing cycle as it goes around the base. We join the two
resulting disks by a Lagrangian pair of pants. The latter
is the graph of an orientation-reversing, area-preserving map between
two pairs of pants, one in the base of the fibration and the other
in its fiber. After we cap two boundary circles of the graph, the
remaining circle bounds a Lagrangian disk and lies on a torus parallel
to the gluing torus. To extend the boundary twist it suffices to continue a neighborhood
of the disk to the gluing torus.

The same method extends to the higher Horikawa pairs. Following
the notation of \cite{smooth}, for an odd integer $r=2m+1\ge3$
let $\Xsp(r)$ be the double cover of $\F_{2r}$ branched
along its exceptional section $S$ and a disjoint smooth member
of $|5S_+|$, where $S_+=S+2rf$, and let $\Xgen(r)$
be the double cover of $\PP^1\times\PP^1$ branched along
a smooth curve of bidegree $(6,4r)$. Their canonical classes
are ample, and $K^2=8r-8=16m$, $p_g=4r-2=8m+2$.
Thus the first pair above is $\Xsp=\Xsp(3)$ and
$\Xgen=\Xgen(3)$. We suppress the parameter in
Sections~\ref{sec:forms}--\ref{sec:comparison} and
\ref{sec:canonical-pencils}--\ref{sec:hurwitz}.

\begin{higherthm}
For each odd $r\ge3$, the surfaces $\Xsp(r)$ and $\Xgen(r)$,
equipped with any K\"ahler representatives of their integral
canonical classes, are symplectomorphic.
\end{higherthm}

Section~\ref{sec:higher} explains how to modify the argument of
Sections~\ref{sec:forms}--\ref{sec:comparison} to prove Theorem~B. A degree-$r$ cyclic base
change replaces the base pair of pants by a sphere with $r$
holes, while leaving the auxiliary blocks unchanged.
The new Lagrangian disk is obtained by capping the graph of
an immersion of this planar surface into the genus-two fiber.
The local cap and boundary-extension results are reused;
the additional arguments concern the area budget, the planar
graph, and the identification with the higher branched cover.
\medskip

We now turn to a consequence of Theorem~B concerning the relation
between Lagrangian spheres and algebraic vanishing cycles.
Donaldson \cite[Question~4]{DonaldsonQuestion} asked whether every
Lagrangian sphere in a complex projective manifold arises as a
vanishing cycle of a nodal algebraic degeneration.
Counterexamples have been found in higher dimension:
Greer \cite{Greer} gave examples of rigid Calabi--Yau threefolds
containing Lagrangian spheres which are not vanishing cycles of
nodal degenerations.

For Horikawa surfaces, Donaldson suggested comparing the homology classes
represented by embedded Lagrangian spheres as a way of distinguishing
the two deformation types symplectically
\cite[Remark~2.12]{Auroux}.
To see why this might work, recall that for the surfaces under
consideration the canonical map exhibits the canonical model as a
double cover of a Hirzebruch surface \cite[Theorem~1.6]{Horikawa}.
Thus in a nodal degeneration the double cover varies with the
surface, and the canonical image remains smooth. It follows that
the vanishing cycles map to zero in the homology of the ruled surface.
In fact, degenerations of the branch curve alone give vanishing
cycles generating the entire kernel over $\mathbb Z$
(Lemma~\ref{lem:vanishing-span}).

For the first pair the orthogonal complement of
the algebraic vanishing cycles in integral cohomology is an even
lattice on $\Xgen$ and an odd lattice on $\Xsp$
(see the proof of \cite[Proposition~2.11]{Auroux}). Indeed, on
$\Xgen$ it is the pullback of $H^2(\PP^1\times\PP^1;\mathbb Z)$,
whereas on $\Xsp$ it contains the class of the ramification
section, of square $-3$. Thus it would have sufficed to show that
passing from algebraic vanishing cycles to all Lagrangian spheres
does not enlarge their rational span.

On each member of every pair, however, this span increases by one
dimension. By transporting algebraic vanishing cycles from one
surface to the other we obtain the following integral statement.

\begin{spherecor}
Let $X$ be either $\Xsp(r)$ or $\Xgen(r)$, for odd $r\ge3$,
equipped with a canonical K\"ahler form. The subgroup of
$H_2(X;\mathbb Z)$ generated by the classes of embedded Lagrangian
spheres is
\[
 K_X^\perp=\{v\in H_2(X;\mathbb Z):\langle K_X,v\rangle=0\}.
\]
Moreover, every class of square $-2$ in $K_X^\perp$ is represented
by an embedded Lagrangian sphere, and the group generated by Dehn
twists about Lagrangian spheres acts transitively on these classes.
\end{spherecor}

For $\Xgen(3)$ the first part of Corollary~C was already obtained in
\cite[Theorem~C]{smooth}. For every odd $r\geq 3$, the first and third
authors also construct Lagrangian sections of the genus-two fibration
on $\Xgen(r)$ for suitable choices of the branch curve and canonical
form \cite[Theorem~9.1]{smooth}.
Our proof in Section~\ref{sec:sphere-span} is independent of that
construction. It uses the fiber-class calculation of
\cite[Proposition~6.1]{smooth} and applies uniformly to both
members of every pair.

\subsection*{First proof of Theorem A: genus-two fibrations}
Write \(R\) for the distinguished ramification section on \(\Xsp\) (the preimage of $S$ under the double covering map) and \(F\) for a regular genus-two fiber (denoted $F_{\mathrm{sp}}$ in \cite{smooth}). The canonical class on \(\F_6\) is \(-2S-8f\), and half the branch divisor is \(3S+15f\). The double-cover formula gives
\begin{equation}\label{eq:canonical}
       K_{\Xsp}=\PD(2[R]+7[F]),\qquad
       R^2=-3,\qquad R\cdot F=1,\qquad F^2=0 .
\end{equation}
For the canonical form, \(\operatorname{area}(F)=2\) and \(\operatorname{area}(R)=1\).

The smooth members of \(|5(S+6f)|\) disjoint from \(S\) form a nonempty Zariski open subset of the projective linear system, hence the space of valid choices for constructing the double cover \(\Xsp\) is path connected. The same holds for the smooth members of \(|\mathcal O(6,12)|\). Along a path in either locus, the family of double covers (with \(S\) included in the branch divisor on \(\F_6\)) gives a smooth deformation. The canonical symplectic structure is invariant under smooth deformation of minimal surfaces of general type \cite{Catanese}. We may therefore choose a special branch curve lifted from a simpler configuration by a cyclic base change operation.

For the auxiliary surface take the double cover of \(\F_2\) branched along its exceptional section and a smooth five-section disjoint from it, in the class of five times the positive section. Choose the five-section to have simple branch points over the ruling base. Deleting the preimage of a regular base disk gives the block \(A\), a genus two Lefschetz fibration over the disk with 40 critical points used extensively in \cite{smooth}; the cap removed from the auxiliary surface can be identified with the product of a disk and a genus-two surface $\Sigma$. Under degree-three cyclic base change branched at two values in the cap, the cap lifts to a pair of pants \(P\) with three copies of \(A\) attached. Separating one copy gives
\[
                 \Xsp=A\cup_\psi B,\qquad
                 B=(\Sigma\times P)\cup(A_1\sqcup A_2).
\]
Here $B$ is the two-block piece $B_2$ in the notation of \cite{smooth}.
The gluing fixes the marked genus-two fiber \(\Sigma\) and reverses the boundary angles, so \(\theta_A=-\theta_B\). 

In the quotient of a regular fiber we choose three disjoint arcs pairing its six branch points. The lifts \(a,b,c\) of these arcs cut \(\Sigma\) into pants \(Q_+\) and \(Q_-\), exchanged by the deck involution.
The arc defining \(c\) is chosen to join the branch point on the exceptional section $S$ to one of the other five branch points, while the remaining two arcs are vanishing arcs for the genus-two fibration.
We label the inner cuffs of \(P\) (on the sides where $A_1$ and $A_2$ are attached) by \(a,b\), and the outer cuff by \(c\).

The arguments in Sections~\ref{sec:inner} and~\ref{sec:pants} produce two
Lagrangian disks whose boundaries lie on shifted copies of the torus
\(T=c\times S^1\subset \Sigma\times
S^1\), and extend their neighborhoods to a neighborhood of $T$,
providing the input needed to construct the symplectic extensions
of the boundary twists.

To give a precise description of the boundary twists, choose annular coordinates \((x,s)\) on
a neighborhood of $c$ in $\Sigma$, where $x$ is a coordinate in the direction normal to $c$
(with $x=0$ on $c$), \(s\in\mathbb R/\mathbb Z\)
is a coordinate along \(c\), and the fiber area form is \(dx\wedge ds\).
Write \(\theta_B\in\mathbb R/\mathbb Z\) for the base angle.
For an integral direction \(v=mc+n\theta_B\) on \(T\), the boundary
torus twist \(D_v\) is represented near \(T\) by
\[
 (x,s,\theta_B)\longmapsto
 (x,s+m\chi(x),\theta_B+n\chi(x)),
\]
where \(\chi\) is a smooth step function taking the value $0$ near one end of the annulus and $1$ near
the other end. Since $m$ and $n$ are integers, this map is the identity
near both ends and extends by the identity over the rest of the gluing hypersurface.
In the markings used below, the required change of gluing factors as
\begin{equation}\label{eq:smooth}
 D_{\theta_B-c}^{-1}D_{\theta_B}=D_c.
\end{equation}
This differs from the factorization used in the smooth comparison
in \cite{smooth} by replacing $\theta_B+c$ with $\theta_B-c$
and reversing both twist signs; the resulting boundary shear
is unchanged.

The section disk on \(A\) and the capped pants graph on \(B\)
provide disks of relative framing \(-1\) whose boundary loops, oriented
suitably and expressed in the $B$-side marking, represent the classes
$\theta_B$ and $\theta_B-c$ respectively. These disks allow the two factors
in the left-hand side of \eqref{eq:smooth}
to extend smoothly over the respective pieces using Gompf's fishtail
extension result \cite[Theorem 4.1]{Gompf}. To construct symplectic
extensions, we require Lagrangian disks, and modify the representative of the
boundary twist as follows.
Choose a signed collar coordinate \(u\), with the gluing hypersurface given by \(\{u=0\}\), so
that near \(T\) the symplectic form is
\[
 \omega=dx\wedge ds+du\wedge d\theta_B.
\]
Simply translating \(\theta_B\) by \(\chi(x)\) would add
\(\chi'(x)\,du\wedge dx\) to this form.
Instead, let \(I_v=mx+nu+C_v\) be the {\em action} of the vanishing cycle $v$, i.e.\ the
Hamiltonian which generates unit-speed translation in the direction of
\(v\), normalized to vanish on the loop parallel to $v$ that bounds the corresponding Lagrangian disk.
The symplectic representative is
\[
 (x,u,s,\theta_B)\longmapsto
 \bigl(x,u,\,
 s+m\chi(x)+I_v(x,u)\chi'(x),\,
 \theta_B+n\chi(x)\bigr).
\]
Thinking of $(s,\theta_B)$ as cotangent coordinates over a base with coordinates $(x,u)$, this
amounts to vertical translation by \(d(\chi I_v)=\chi\,dI_v+I_v\,d\chi\), i.e.\ it is the time-one
map generated by the Hamiltonian $I_v(x,u)\chi(x)$. 
On the boundary the extra translation in the $s$ direction is supported where \(\chi'\ne0\); multiplying that translation by a factor varying between $0$ and $1$ gives an isotopy of boundary maps, showing that the mapping class is unchanged. 

Sections~\ref{sec:forms}--\ref{sec:comparison} carry out this proof
of Theorem~A. In Section~\ref{sec:forms} we choose a symplectic form
representing the canonical class on $\Xsp$. Section~\ref{sec:inner}
constructs the section disk and its neighborhood in $A$
(Proposition~\ref{prop:Asupport}), as well as the two caps in
$A_1$ and $A_2$ (Proposition~\ref{prop:realization}).
In Section~\ref{sec:pants} we join the caps by the pair of pants,
extend the resulting disk neighborhood to the gluing torus and compute
the vanishing action there (Proposition~\ref{prop:Bsupport}).
In Section~\ref{sec:shears} we extend the two boundary twists and
show that the difference of the actions on the two sides gives the
required surgery shear after a Hamiltonian correction
(Proposition~\ref{prop:matching}). Finally, Section~\ref{sec:comparison}
identifies the resulting symplectic form with the canonical form on
$\Xgen$.

\subsection*{Second proof of Theorem A: canonical pencils}
By Donaldson's asymptotic uniqueness theorem \cite{Donaldson}, if the two surfaces are
symplectomorphic with their canonical forms, then for all sufficiently large $k$ the monodromy
factorizations of generic pencils in $|kK|$ on the two surfaces agree
up to Hurwitz moves and simultaneous conjugation. Conversely, by a result of
Gompf \cite{GompfPencils}, it suffices to establish this equivalence
for a single value of $k$ to prove Theorem~A
(see \cite[Corollary~2.5]{Auroux}). We show that one can in fact
take $k=1$.

A generic canonical pencil on either surface has fibers of genus~17,
sixteen base points and 196 critical points. As in \cite{Auroux},
we separate coincident critical values by a small perturbation.
Removing small disks about the base points in a reference fiber,
we obtain a surface of genus~17 with sixteen boundary components.
We denote its mapping class group, with the boundary fixed pointwise,
by $\mathrm{Map}_{17,16}$.

\begin{pencilthm}
The monodromy factorizations of the canonical pencils on $\Xsp$ and
$\Xgen$ given in \cite[Theorems~3.2 and~4.4]{Auroux} are Hurwitz
equivalent in $\mathrm{Map}_{17,16}$.
\end{pencilthm}

Thus Theorem~D implies Theorem~A. The calculation in
\cite[Theorem~5.1]{Auroux} shows that one passes
from the factorization for $\Xsp$ to that for $\Xgen$ by conjugating
the first 64 of the 196 factors by a single Dehn twist $\phi$.
(This partial conjugation describes the effect of the above-mentioned
Luttinger surgery at the level of the canonical pencils.)
Thus the question is whether this partial conjugation can be achieved
simply by changing the paths from the reference point to the critical
values of the pencil.

Suppose that a circle in the base separates the critical values into
two groups, and that a vanishing path on one side of the circle gives
a vanishing cycle preserved by the monodromy around the circle.
Then by Hurwitz moves we can conjugate the factors on either side
by the twist about this cycle, leaving the other factors unchanged
(Section~\ref{subsec:partial-conjugations}).

Catanese and Wajnryb \cite{CW} used this observation to prove the
diffeomorphism of certain simply connected $abc$-surfaces belonging to
distinct deformation classes. In their description of the Lefschetz
fibrations as fiber sums, the change in the gluing map is a product
of Dehn twists about vanishing cycles on one side of the sum.

In our case the difficulty is that, for the circle separating the
first 64 critical values from the others, $\phi$ belongs to neither
of the two monodromy groups taken separately.
We change the separating circle and use two vanishing paths, one on
each side. The construction of these paths in Section~\ref{subsec:two-paths}
was guided by the search for analogues, in the canonical pencil,
of the two Lagrangian disks used in the first proof. However, we do not know
whether the resulting Lefschetz thimbles can be identified with those
disks. In Section~\ref{sec:hurwitz} we use the first path, a full twist
of a disk in the base and the lantern relation in the mapping class
group of the fiber to obtain the desired partial conjugation up to
one additional Dehn twist. The second path allows us to undo this
extra twist. Appendix~\ref{app:verification} describes a computer
verification of the Hurwitz equivalence.

As a byproduct, in Section~\ref{subsec:matching-path} we give an explicit
matching path in the canonical pencil of $\Xgen$ for which the class
of the associated Lagrangian sphere lies outside the span of the
algebraic vanishing cycles. We also exhibit a vanishing path in the
canonical pencil of $\Xsp$ for which the twist about the vanishing
cycle is $\phi$.

\subsection*{Acknowledgments}
The authors thank Ivan Smith for asking a question which led them to
the second part of Corollary~C.
The first author thanks the Department of Mathematics at Harvard University for its hospitality during his stay as a Visiting Scholar.  
{\setlength{\emergencystretch}{5em}L.~Katzarkov is supported by Simons Foundation grant \mbox{SFI-MPS-T-Institutes-00007697} and the Simons Investigators Award no.~003136. He also acknowledges support from the Ministry of Education and Science of the Republic of Bulgaria under grant \mbox{DO1-239/10.12.2024} and from the National Science Foundation under FRG grants \mbox{DMS-2245099} and \mbox{DMS-2255039}.\par}

\subsection*{AI disclosure}
Large language models were used at various stages in the preparation
and revision of this paper. Regarding the mathematical content of the
paper, ChatGPT was used to go over some of the symplectic area
calculations in Section~\ref{sec:inner}, particularly the zero-action
condition for the Lagrangian disks, and to check the signs and
normalizations in the gluing argument, as well as some details of
the Hamiltonian correction in Proposition~\ref{prop:matching}.
In a subsequent revision, it was also used to streamline and revise
the geometric argument in Section~\ref{sec:inner}, and to draft the
argument for the second part of Corollary~C.

ChatGPT was also used to assist in the search for the vanishing paths
constructed in Sections~\ref{subsec:two-paths} and~\ref{subsec:matching-path},
and in developing the argument establishing Hurwitz equivalence in
Section~\ref{sec:hurwitz}. The computer programs and Lean code
accompanying this paper were written by ChatGPT and subsequently
checked by the authors.

Finally, ChatGPT was used to draft parts of the manuscript and to
assist in subsequent revisions. The authors have carefully verified
all the mathematical arguments and extensively revised the presentation
and exposition. They take full responsibility for the content of the paper.

\section{A representative of the canonical class}\label{sec:forms}

We construct a canonical form on the Horikawa surface $\Xsp$ obtained by
degree-three cyclic base change from an auxiliary double cover of $\F_2$.
Recall that the latter is branched along the exceptional section of
$\F_2$ and a smooth five-section disjoint from it. Denote by
$f:M\to\PP^1$ the genus-two fibration induced on this double cover by
the ruling of $\F_2$.

Let $\Delta$ be a closed disk of regular values of $f$, and denote by
$A$ the complement in $M$ of the interior of the cap
$f^{-1}(\Delta)\simeq\Sigma\times\Delta$, where $\Sigma$ is a regular
fiber. If we choose the two branch values of the cyclic base change in
the interior of $\Delta$, then $\Delta$ lifts to a pair of pants $P$,
while its complement lifts to three copies of itself. Thus $\Xsp$ is
obtained by attaching three copies $A,A_1,A_2$ of the same block to
$\Sigma\times P$ along its three boundary components.

We will arrange that the symplectic form is a product on $\Sigma\times P$
and that the three section disks outside the lifted cap all have the
same small positive area $\epsilon$. Since the distinguished ramification
section $R\subset\Xsp$ has total area $1$, this determines the area
of the pair of pants $P$ used in Section~\ref{sec:pants}, namely
$1-3\epsilon$.

\subsection*{The auxiliary surface}
The auxiliary double cover $M$ of $\F_2$ has a distinguished ramification
section $R_0$ of square $-1$ (projecting to the exceptional section of
$\F_2$). Denote by $F_0$ the fiber over the center of $\Delta$ and by
$b:M\to\overline M$ the blowdown of $R_0$. The class $\PD([F_0]+[R_0])$
descends to an ample class $L$ on $\overline M$. Indeed, twice the
pullback of $L$ is the pullback from $\F_2$ of the class of its positive
section, which is nef and contracts only the exceptional section.

Choose a coordinate $\tau$ on the base with $F_0=f^{-1}(0)$, scaled so
that the disk $|\tau|\le 2$ consists of regular values. We will specify
the radius of $\Delta$ below. Near the base point of the pencil on
$\overline M$ take holomorphic coordinates $(Z_1,Z_2)$ in which
$\tau=Z_1/Z_2$. The deck involution acts by $-1$ in these coordinates.
Fix an invariant K\"ahler form $\omega_L$ in $L$, flat near the
blowdown point, and normalize the coordinates so that the radial areas
for $2\omega_L$ are $|Z_1|^2$ and $|Z_2|^2$. Write $\omega_{\rm FS}$
for the Fubini--Study form of area one in the coordinate $\tau$.
For $0<\epsilon<1/6$ put
\begin{equation}\label{eq:aux}
 \omega_0=2b^*\omega_L,\qquad
 \omega_\epsilon=\omega_0+2\epsilon f^*\omega_{\rm FS},\qquad
 [\omega_\epsilon]=2\PD[R_0]+(2+2\epsilon)\PD[F_0].
\end{equation}
The form $\omega_0$ is nondegenerate away from the exceptional locus
$R_0$ of the blowup, and along $R_0$ its kernel is precisely $TR_0$.
Since $f^*\omega_{\rm FS}$ restricts to a positive area form on $R_0$,
$\omega_\epsilon$ is K\"ahler. It is invariant under the deck involution.
The section $R_0$ has area $2\epsilon$ and the fiber $F_0$ has area $2$.
We will choose $\Delta$ so that the portion of $R_0$ inside the cap
has area $\epsilon$.

\subsection*{A product near the central fiber}
Over the disk $|\tau|\le 2$, use radial symplectic parallel transport
from the central fiber to identify the cap with $\Sigma\times D^2$
and write the symplectic form as
\[
                       \omega_\epsilon=\sigma-d(H\,d\theta).
\]
Here $\sigma$ is the area form on the central fiber $\Sigma=F_0$,
$\theta$ is an angular coordinate on the base disk with period one,
and $H/r^2$ is positive and smooth at the center in polar base
coordinates $r,\theta$. We take $\tau=re^{-2\pi i\theta}$, so that
$\theta$ is oriented as the boundary of the block $A$.

Radial parallel transport induces symplectomorphisms between the
fibers, so the fiberwise symplectic form $\sigma$ is pulled back
from the central fiber and independent of the base coordinates.
This choice of symplectic trivialization also kills the radial--vertical
component of the symplectic form. We claim that, because
$\omega_\epsilon$ is closed, we can express its horizontal component
as $-\partial_r H\,dr\wedge d\theta$ and its vertical--angular
component as $-d_\Sigma H\wedge d\theta$, for a smooth function $H$
with the properties noted above.

Indeed, write the horizontal component of $\omega_\epsilon$ as
$-r\,h(\tau,p)\,dr\wedge d\theta$, where $\tau$ is the base coordinate
and $p$ is the fiber coordinate, and set
\[
                        H(\tau,p)/r^2=\int_0^1 t\,h(t\tau,p)\,dt.
\]
Thus $\partial_r H=rh$ and $H=0$ on the central fiber. For any
vector field $v$ on $\Sigma$ independent of the base coordinates,
\[
 0=d\omega_\epsilon(\partial_r,\partial_\theta,v)
   =\partial_r\bigl(\omega_\epsilon(\partial_\theta,v)-d_\Sigma H(v)\bigr).
\]
Since both $\partial_\theta$ and $d_\Sigma H$ vanish on the central
fiber, it follows that $\omega_\epsilon(\partial_\theta,v)=d_\Sigma H(v)$
everywhere, as claimed.

Both the restriction of $\omega_\epsilon$ to the fibers and the
symplectic parallel transport are independent of $\epsilon$, since
the term added to $\omega_0$ in \eqref{eq:aux} is pulled back from
the base. Even though $\omega_0$ degenerates along $R_0$, its
restriction to each fiber over this disk is a positive area form,
since the blowdown $b$ restricts to an immersion of each such fiber.
Writing $H_0$ for the function obtained in the same way from $\omega_0$,
we have
\[
                 H=H_0+2\epsilon\,\frac{r^2}{1+r^2}.
\]
The section $R_0$ is horizontal by invariance under the deck involution.
Since the kernel of $\omega_0$ along $R_0$ is precisely $TR_0$, the
horizontal component of $\omega_0$ vanishes along $R_0$, and hence
so does $H_0$. On compact fiber regions disjoint from $R_0$,
the horizontal density of $\omega_0$, and hence $H_0/r^2$, has a
positive lower bound. We keep the ruling chart fixed as $\epsilon$ varies.

The radial map $\tau\mapsto(\sqrt H/r)\tau$ is smooth at the center
and strictly increasing along each ray. Pullback by its inverse gives
the product form $\sigma-d(r^2\,d\theta)$ on a smaller cap. Since
$H_0\ge 0$, at $r=2$ we have $H\ge 8\epsilon/5$ for every $p$.
Thus we can perform this rescaling on a neighborhood of
$\{H\le\epsilon\}$ and extend it by an involution-invariant radial
isotopy to the identity near $r=2$. The radial rescaling map depends
on the fiber coordinate $p$, but it sends each fiber to a radial
graph of constant angle. The restriction of the symplectic form to
that graph is again $\sigma$, so the forms remain fiber-positive
throughout the isotopy.

On the smaller neighborhood where the rescaled form is
$\sigma-d(r^2\,d\theta)$, set $H=r^2$. We henceforth take
$\Delta=\{H\le\epsilon\}$ and remove the interior of the product cap
$\Sigma\times\Delta$ to obtain $A$. Since $\theta$ has period one,
the section disk inside the cap has area $\epsilon$, leaving a
section disk of area $\epsilon$ in $A$. Before radial rescaling,
the boundary of the block is given by the same equation $H=\epsilon$
in the radial trivialization.

\subsection*{The cyclic base change}
With the two branch values in the interior of $\Delta$, pull back
the resulting form under degree-three cyclic base change and add a nonnegative base form $\beta$ supported
in the interior of $P$, positive at the two ramification points. Choose
\[
                           \int_P\beta=1-6\epsilon>0.
\]
The section $R_0$ pulls back to the section $R$ and the fiber $F_0$
to three copies of the fiber $F$, so this choice of $\beta$ ensures
that $R$ has symplectic area $6\epsilon+\int_P\beta=1$, while the
fiber $F$ has area $2$. Thus the resulting form represents
$2\PD[R]+7\PD[F]=K_{\Xsp}$, by \eqref{eq:canonical}.
We may take both branch values and the projection of the support
of $\beta$ in an arbitrarily small disk about the center of $\Delta$.
We use this freedom in Section~\ref{sec:comparison}.

The radial isotopy lifts to a path of forms by cyclic pullback
followed by addition of the same $\beta$. Indeed, writing $\pi$ for
the cyclic covering map and $\omega_v$ for the forms along the
radial isotopy, the square of each form on the lifted path is
\[
 (\pi^*\omega_v+\beta)^2
 =\pi^*(\omega_v^2)+2\pi^*\omega_v\wedge\beta .
\]
Away from the two ramification fibers the first term is positive
and the second is nonnegative. Along those fibers the second term
is positive by fiber positivity. Before radial normalization the
cyclic covering map is holomorphic, and at this endpoint the form
is a canonical K\"ahler form. Our symplectic form is isotopic,
through symplectic forms in the canonical class, to this K\"ahler
form, and on the lifted cap $\Sigma\times P$ it is the split form
$\sigma+\nu$, where $\nu$ is a positive area form on $P$.

Since the involution exchanges the two pairs of pants $Q_+$ and $Q_-$
in $\Sigma$, and the portions of $R$ in $A,A_1,A_2$ each have area
$\epsilon$, we have
\begin{equation}\label{eq:budget}
 \int_{Q_+}\sigma=\int_{Q_-}\sigma=1,\qquad
 \int_P\nu=1-3\epsilon .
\end{equation}

\section{Lagrangian disks in the auxiliary blocks}\label{sec:inner}

We first construct a Lagrangian disk in $A$ whose boundary goes once
around the base at a fixed point of the fiber in the radial
trivialization of Section~\ref{sec:forms}. This boundary lies slightly
inside the block, and we construct a neighborhood of the disk which
reaches the gluing hypersurface. In $A_1$ and $A_2$ we start with the
same disk, but we want its boundary to go once around the vanishing
circle $a$ or $b$ in the fiber as it goes around the base. We accomplish
this by adding a Lagrangian annulus which runs out along a vanishing
thimble and back.

\subsection*{The section disk and its neighborhood}
We work on $M$ before radial normalization. In the radial
trivialization over $|\tau|\le 2$ put
\[
 J=2\epsilon-H,\qquad
 \omega_\epsilon=\sigma+dJ\wedge d\theta .
\]
Near the boundary of $A$, the Hamiltonian $J$ generates the circle
action which increases $\theta$ at unit speed with the fiber
coordinate $p\in\Sigma$ fixed. It takes the value $\epsilon$ at the
boundary and decreases as we move into the block.

Write $p_\infty=R_0\cap\Sigma$. We will extend $J$ and the circle
action it generates to a closed neighborhood of
$\partial A\cup(R_0\cap A)$ in $A$. We will identify the orbit space
with $[-\epsilon,\epsilon]\times\Sigma$, with first coordinate $J$.
For $J$ close to $\epsilon$ the orbit map will simply be
$(J,\theta,p)\mapsto(J,p)$ in the product coordinates above.
The section $R_0\cap A$ will be the preimage of
$[0,\epsilon]\times\{p_\infty\}$, with the unique fixed point
of the action lying over $(0,p_\infty)$.

Away from a fixed small disk about
$p_\infty$ in $\Sigma$, the radial trivialization already gives us
the full range $-\epsilon\le J\le\epsilon$ for sufficiently small
$\epsilon$. Indeed, on this part of the fiber the uniform positive
lower bound for $H_0/r^2$ from Section~\ref{sec:forms} ensures that
$H$ reaches $3\epsilon$ along every ray before $r=2$. Thus we
only need to extend the action near $R_0$. On $R_0$ itself we have
$J=2\epsilon/(1+r^2)$, so the radial chart does not even reach
the level $J=0$.

For this extension we use the flat chart at the blowdown point,
which after blowing up gives us a neighborhood of the \emph{entire}
section $R_0$.
In this chart write $\rho=|Z_1|^2+|Z_2|^2$ and take a small tube
$\rho\le\rho_0$ about $R_0$. In the blowup chart $(\tau,Z_2)$ we
have $Z_1=\tau Z_2$. Taking $\arg$ in $\mathbb R/\mathbb Z$ throughout,
we obtain
\[
 \omega_\epsilon=d\rho\wedge d\arg Z_2-dH\wedge d\theta,\qquad
 H=(\rho+2\epsilon)\frac{|\tau|^2}{1+|\tau|^2}.
\]
Indeed, the angles of $Z_1$ and $Z_2$ differ by $-\theta$, and
$|Z_1|^2=\rho|\tau|^2/(1+|\tau|^2)$. In particular, radial
transport preserves the fiber coordinates $\rho$ and $\arg Z_2$, so these formulas agree
with those of Section~\ref{sec:forms} on the overlap.
On the central fiber $\Sigma=\{\tau=0\}$ we have $\rho=|Z_2|^2$.
Thus, identifying a neighborhood of $p_\infty$ in $\Sigma$ with a
disk in $\mathbb C$ by means of the coordinate $Z_2$, the fiber
coordinate in the radial trivialization is
\[
                    p=\sqrt{\rho}\,e^{2\pi i\arg Z_2}.
\]

The circle action in the tube rotates $Z_1$ in the negative
direction while keeping $Z_2$ fixed. In the opposite blowup chart
$(\xi,Z_1)$, where $\xi=1/\tau$ and $Z_2=\xi Z_1$, the action and
its Hamiltonian are given by
\[
 (\xi,Z_1)\longmapsto(e^{2\pi i\alpha}\xi,e^{-2\pi i\alpha}Z_1),
 \qquad
 J=2\epsilon\frac{|\xi|^2}{1+|\xi|^2}-|Z_1|^2.
\]
Both extend smoothly across $\xi=0$. This gives the required
Hamiltonian circle action near the boundary of $A$ and in the
part of the tube lying in $A$.

For $0<j\le\epsilon$ the orbit on $R_0$ at level $J=j$ is given by
$Z_1=0$, $|\xi|^2=j/(2\epsilon-j)$. As $j$ decreases to zero this
circle shrinks to the fixed point $\xi=Z_1=0$. For $-\epsilon\le j<0$ we continue
the family by taking the circles $|Z_1|^2=-j$ in the fiber $\xi=0$
of the genus-two fibration. We will label all these orbits by
$p_\infty$, including the fixed point at $j=0$.

We now explain how to label all the orbits at each level
$-\epsilon\le j\le\epsilon$ by points $p$ of $\Sigma$, retaining
the radial trivialization wherever it was defined above. For this
purpose introduce standard symplectic coordinates in the tube by
\[
 U=\xi\sqrt{|Z_1|^2+\frac{2\epsilon}{1+|\xi|^2}},\qquad
 V=Z_1\sqrt{1+|\xi|^2}.
\]
Indeed, $|U|^2=\rho+J$, $|V|^2=\rho$, $\arg U=\theta$ and
$\arg V=\arg Z_2-\theta$, so
\[
 \omega_\epsilon=d|U|^2\wedge d\arg U+d|V|^2\wedge d\arg V,
 \qquad J=|U|^2-|V|^2.
\]
Conversely $\xi=U/\sqrt{2\epsilon-J}$ and
$Z_1=V/\sqrt{1+|\xi|^2}$, so these coordinates cover the entire
part of the tube with $|J|\le\epsilon$.

At fixed $J$ the orbits are distinguished by the product $UV$.
The fiber coordinate $p=\sqrt{\rho}\,e^{2\pi i\arg Z_2}$ of the radial
trivialization becomes $p=UV/|U|$. This too is a coordinate on the
orbit space at fixed $J$ wherever $U\ne0$. Indeed, each such orbit
has a unique representative with $U$ real and positive, for which
$p=V$ and $U=\sqrt{J+|V|^2}$.

To interpolate between $UV$ near $U=0$ and $UV/|U|$ on the radial
product region, choose a smooth nondecreasing function $k$ on $[0,\infty)$ equal
to a positive multiple of its argument near zero and equal to one
on $[\epsilon/3,\infty)$. In the tube put
\[
 p=UV\sqrt{\frac{k(|U|^2)}{|U|^2}} .
\]
This is a constant multiple of $UV$ near $U=0$ and agrees with
the radial coordinate $p$ for $|\tau|\le 2$, since there
$|U|^2=(\rho+2\epsilon)/(1+|\tau|^2)\ge 2\epsilon/5$.

To see that $p$ still distinguishes the orbits at fixed $J=j$, observe
that
\[
 |UV|^2=\rho(\rho+j),\qquad |p|^2=\rho\,k(\rho+j).
\]
Both expressions increase strictly with $\rho$ for $\rho\ge\max(0,-j)$,
since $k$ is nondecreasing and positive on $(0,\infty)$. Thus $|p|$
is a strictly increasing function of $|UV|$, and for $UV\ne0$ we
have $\arg p=\arg(UV)$. As $\rho$ increases from $\max(0,-j)$ to
$\rho_0$, $|p|^2$ increases from zero to $\rho_0$ for $\epsilon$
sufficiently small. Thus at every level the tube supplies the whole
disk $|p|^2\le\rho_0$ about $p_\infty$. Outside the smaller
disk $|p|^2<\rho_0/2$ we already have the radial product coordinates
for the full interval of levels. This gives the claimed identification
of the orbit space with $[-\epsilon,\epsilon]\times\Sigma$.
Away from the fixed point the orbit coordinates are smooth,
as one sees in the tube by fixing the phase of whichever of $U,V$
is nonzero.

The region in which we have performed this construction is a compact
neighborhood of $(R_0\cap A)\cup\partial A$ in $A$, with $J=\epsilon$
on $\partial A$. Outside any fixed tube about $R_0$, it is contained
in an arbitrarily thin collar of $\partial A$ for sufficiently small
$\epsilon$. Indeed, there $\epsilon\le H\le 3\epsilon$, so
$r=O(\sqrt\epsilon)$ by the lower bound for $H_0/r^2$ away from $R_0$.

Let $\gamma$ be an embedded arc in $\Sigma$ starting at $p_\infty$
and radial near that point. The inverse image of $\{0\}\times\gamma$
under the orbit map is an embedded Lagrangian disk
\[
 D_\gamma=\{J=0,\ p\in\gamma\}.
\]
Indeed, the circle orbits over $\gamma$ collapse to a point at its
initial endpoint. Away from the fixed point one
tangent direction generates the circle action and the other is
tangent to the zero level of its Hamiltonian. Over a ray of
argument $\psi$ near the fixed point the disk is simply the plane
$V=e^{2\pi i\psi}\overline U$. If $\gamma$ ends in the radial
product region, the boundary of $D_\gamma$ is the circle
$H=2\epsilon$ at the endpoint of $\gamma$, whereas the boundary
of the block is at $H=\epsilon$.

\begin{proposition}\label{prop:Asupport}
The block $A$ contains a Lagrangian section disk whose boundary
lies on a torus parallel to $T=c\times S^1$. The disk admits a neighborhood
carrying a proper Lagrangian torus fibration over a disk with one
simple focus--focus point. The fibration agrees with the marked
product near $T$ on the gluing hypersurface. The action coordinate
of its vanishing cycle $\theta_A$ is $J$, equal to $0$ on the
boundary of the disk and to $\epsilon$ on the gluing hypersurface.
\end{proposition}

\begin{proof}
Choose the lift $c$ of the branch arc to be straight near $p_\infty$
in the flat fiber coordinate used above. In an annular neighborhood
of $c$, choose $x$ to measure signed swept area in the fiber, normalized
by $x=0$ on $c$. Choose the period-one angular coordinate $s$ along $c$
compatibly, so that $\sigma=dx\wedge ds$ and the deck involution acts
by $(x,s)\mapsto(-x,-s)$, with $s=0$ at $p_\infty$. We may
assume that the transversal $s=0$ is straight near $p_\infty$ in
the flat coordinate, by adding an odd function of $x$ to $s$.
Write $c_x$ for the parallel circles.
The desired tori are
\[
 \{J=j,\ p\in c_x\}.
\]
Each regular fiber is a circle bundle over a circle, and is
Lagrangian by the same argument as for $D_\gamma$. The only
singularity occurs at $(j,x)=(0,0)$. Up to a rotation and rescaling,
the quadratic parts of $J$ and $x(p)$ there are
$|U|^2-|V|^2$ and $\Re(UV)$, the standard focus--focus pair.

Take the full inverse image of the closed rectangle
$|j|\le\epsilon$, $|x|\le\delta$ for $\delta>0$ small, rounding
its corners. The edge $j=\epsilon$ corresponds to the boundary
of the block. We leave a segment of this edge about $x=0$
unchanged, so that its inverse image is a neighborhood of $T$
in the gluing hypersurface.

For $\gamma$ take the line segment $s=0$ from $x=0$ to a fixed
$x_*\in(0,\delta)$. Since its endpoint is distinct from $p_\infty$,
for sufficiently small $\epsilon$ the orbit over this endpoint at
$J=0$ lies in the radial product region. Thus $D_\gamma$ has
boundary on the torus $J=0$, $p\in c_{x_*}$.
The circle which collapses in $D_\gamma$ is $\theta_A$, and $J$
vanishes at the fixed point.
\end{proof}

\subsection*{Changing the boundary slope}
In either inner block $A_1$ or $A_2$, let $d=a$ or $b$ be the chosen
vanishing circle of the genus-two fibration. Choose annular coordinates
$(x,s)$ around $d$, with $s$ of period one, such that $\sigma=dx\wedge ds$,
$d=\{x=0\}$, and $Q_+$ lies on the negative side. As in the case of $c$, we take
the deck involution to be $(x,s)\mapsto(-x,-s)$.

We seek a Lagrangian disk whose boundary has slope $\theta+d$, where
$\theta$ denotes the positively oriented base boundary circle of the
block. This is the slope required to cap the pants graph constructed
in Section~\ref{sec:pants} below, because the base boundary orientations
are reversed when the block is attached to the pants.
In the product region we have
\[
 \omega_\epsilon=dx\wedge ds+dJ\wedge d\theta .
\]
There are two particularly simple Lagrangian annuli in these
coordinates, given by
\begin{equation}\label{eq:cap-ends}
 \begin{array}{lll}
 J=-x,&s=\theta+s_0, & x<0,\\
 J=0,&s=s_1, & x>0.
 \end{array}
\end{equation}
The first meets the boundary $J=\epsilon$ at $x=-\epsilon$
with the desired slope $\theta+d$.
The second can be continued to a section disk $D_\gamma$.
We would like to join them across $x=0$. This is impossible in
the product alone, since the two loops have different winding
numbers in $s$. We will use the vanishing thimble of $d$ to change
this winding number.

We will construct the desired interpolating annulus as a family of
loops, one in each level set of $x$ as $x$ varies over an interval.
For each $x$ we draw a loop in the quotient of the level set by
the circle action generated by $x$. To obtain a Lagrangian annulus
it will suffice to lift these loops with constant action, i.e.,
with the same integral of a primitive of the symplectic form.
Indeed, we can then adjust the lifts along the circle orbits as
follows.

\begin{lemma}\label{lem:lift}
Let $x$ generate a Hamiltonian circle action on an exact symplectic
manifold $(W,d\lambda)$, with $\iota_{X_x}d\lambda=-dx$.
For each $x$ in an interval let $\gamma_x$ be an embedded loop
in the free part of the reduced space. Suppose these loops admit
a smooth family of lifts with $\int\lambda$ independent of $x$. Then one can
modify the lifts along the orbits to obtain an embedded Lagrangian
annulus, keeping the lifts unchanged near either end where they
already form a Lagrangian annulus.
\end{lemma}

\begin{proof}
Write $F(x,v)$ for the given lifts, $v\in\mathbb R/\mathbb Z$.
If $\phi$ denotes the circle action, the map
$(x,v)\mapsto\phi^{u(x,v)}F(x,v)$ is Lagrangian provided
\[
 \partial_v u=-d\lambda(\partial_x F,\partial_v F).
\]
The right hand side has integral zero in $v$, since
\[
 \int_0^1 d\lambda(\partial_x F,\partial_v F)\,dv
 =\frac{d}{dx}\int_{F(x,\cdot)}\lambda .
\]
Take the periodic solution with $u(x,0)=0$. This gives the required
agreement at the ends. Embeddedness follows since distinct loops
lie at distinct levels of $x$ and each projects to an embedded loop.
\end{proof}

\subsection*{The vanishing thimble}
We now describe the neighborhood in which we will apply
Lemma~\ref{lem:lift}. This neighborhood will be disjoint from $R_0$,
so we can first work with $\omega_0$ in order to fix its size
independently of $\epsilon$.

Choose an embedded vanishing path in the base of the block joining
a critical value to the boundary, with vanishing cycle at the boundary
isotopic to $d$ ($=a$ or $b$). We take its portion in the disk of
regular values $|\tau|\le 2$ to be a single radial segment.
(Recall from Section~\ref{sec:forms} that radial rescaling in this
disk and truncation at $J=\epsilon$ give the product neighborhood
of the boundary.) Take this ray as the origin of $\theta$ in this
block. The vanishing cycle is invariant under the deck involution
since parallel transport commutes with it.
The thimble stays away from $R_0$, since in the flat chart parallel
transport preserves $\rho$.

We will truncate the thimble inside the block at a level
$J=J_*<0$ chosen close to zero but independently of $\epsilon$.
Recall that in the radial trivialization
\[
 J=2\epsilon-H=\frac{2\epsilon}{1+r^2}-H_0,
 \qquad \omega_\epsilon=\sigma+dJ\wedge d\theta,
\]
where $r=|\tau|$ and $H_0$ denotes the function $H$ associated to
$\omega_0$. Thus for now, working with $\omega_0$, we have $J=-H_0$.
Over any compact subset of $\Sigma$ disjoint from $p_\infty$,
the radial product chart extends further into the block than the
collar $-\epsilon\le J\le\epsilon$ used for the section disk.
Indeed, the lower bound for $H_0/r^2$ gives us the full circle of
angles $\theta$ down to a fixed negative value of $J$ for all
sufficiently small $\epsilon$.

We want the fiber circle to be exactly $d$ by the time we reach
the truncation level. The transported circle and $d$ lift isotopic
branch arcs, so there is a deck-equivariant isotopy between them
which stays away from $p_\infty$. At each time the contraction of
$\sigma$ with the velocity of the isotopy integrates to zero on the
moving circle, since the involution preserves this one-form and
reverses the circle. Thus the isotopy of circles is generated by a
Hamiltonian $K_t$ on $\Sigma$ supported away from $p_\infty$.

Choose $J_*$ close enough to zero that the radial product chart
contains $2J_*\le J\le J_*$ over the moving circles and the support
of $K_t$. Truncate the thimble at $J=J_*$, retaining the part towards
the critical point. On the interval $2J_*\le J\le J_*$ apply the
Hamiltonian flow of $\chi(J)K_t(p)$, where $\chi$ increases from
zero to one and is constant near both ends. Along this flow
\[
 \dot J=0,\qquad \dot\theta=+\chi'(J)K_t(p).
\]
Thus the thimble can wind in the $\theta$ direction only where
$\chi$ varies, strictly between $2J_*$ and $J_*$. There is no
restriction on this winding since the full circle is available.
Near $J_*$ the flow is purely fiberwise, so the corrected thimble
has a radial collar $\theta=0$, $p\in d$.
This construction stays away from $R_0$
and takes place entirely in $J<-\epsilon$ for sufficiently small
$\epsilon$. We check disjointness from the section disk at the end
of the proof of Proposition~\ref{prop:realization}.

The truncated thimble meets the Lagrangian torus $J=J_*$, $x=0$
cleanly along its boundary and otherwise misses both the torus and
the part of the radial product towards the boundary of the block.

We use the standard torus--thimble model described in \cite[\S4.5]{PT}.
On $\mathbb C^2$ with its standard symplectic form, consider the circle
action $(z_1,z_2)\mapsto(e^{2\pi i\alpha}z_1,e^{-2\pi i\alpha}z_2)$.
In this model put
\[
 x=\pi(|z_1|^2-|z_2|^2),\qquad y=\pi|z_2|^2,\qquad q=z_1z_2.
\]
Here $x$ is the moment coordinate for the circle action and $q$ is
invariant under this action. The torus is given by $x=0$, $y=y_0$
for some $y_0>0$, and the thimble by $z_2=\overline z_1$, $y\le y_0$.

Near $J=J_*$, where the thimble is radial, we identify the moment
coordinate $x$ of the model with the transverse action coordinate
in the product chart, hence the common notation. To complete the
identification near the torus, set
\[
 s=\arg z_1,\qquad \theta=\arg q,\qquad y=y_*+J,
\]
where $y_*=y_0-J_*$ is a constant.
Indeed, the standard primitive is $x\,ds+y\,d\theta$, and the
thimble collar on both sides has $x=\theta=0$ and $y\le y_0$.

This identification extends to neighborhoods of the entire
torus and thimble, unchanged on a smaller torus chart. As in the
proof of \cite[Lemma~4.11]{PT}, extend the identification over
the disks, first as a diffeomorphism and then with symplectic
differential along the disks, using the identification of their
normal and cotangent bundles. Relative Moser gives the extension,
with the correction fixed on the disk and near the torus.

To pass to $\omega_\epsilon$, observe that off $F_0$ the added
term in \eqref{eq:aux} has primitive
$2\epsilon\,d\theta/(1+r^2)$, where again $r=|\tau|$.
This primitive is smooth also at $\tau=\infty$.
For sufficiently small $\epsilon$ the Moser flow $\Phi_\epsilon$
for this primitive is defined on a fixed smaller neighborhood of
the torus and truncated thimble, since its closure misses
$F_0\cup R_0$. We have $\Phi_\epsilon^*\omega_\epsilon=\omega_0$,
and in the radial product $\Phi_\epsilon$ keeps $p$ and $\theta$
fixed and satisfies $J\circ\Phi_\epsilon=-H_0$.
Indeed, contraction of the form with the Moser vector field is
$-2\,d\theta/(1+r^2)$, so the change of $J$ due to the vector field
cancels its explicit derivative $2/(1+r^2)$ with respect to $\epsilon$.
Thus the image of this neighborhood has the same standard model
for $\omega_\epsilon$, with $y=y_*+J$ near the torus and the same
truncation value $J_*$.

Extend this chart over the radial product region from $J=J_*$ up to the
boundary $J=\epsilon$. The part outside the product region stays in a
fixed compact set disjoint from $R_0\cup F_0$. By shrinking the
neighborhood we may assume that the two parts meet only in the
prescribed overlap, by disjointness of the truncated thimble from
the product region away from its collar.

We now return to the idea of constructing the interpolating annulus
by slicing it into loops at constant values of $x$. The truncated
thimble lies entirely in the slice $x=0$, where it projects under
$q$ to the segment $[0,y_0/\pi]$. Since $(x,q)$ is proper on
$\mathbb C^2$, the full inverse image of a sufficiently small
neighborhood of $\{0\}\times[0,y_0/\pi]$ lies in our chart.
In the product region the radial collar of the thimble extends
to $J=\epsilon$, continuing the segment along the positive real
axis to $(y_*+\epsilon)/\pi$. Thus for small $|x|$ we have room
for a thin excursion from a circle near $J=0$ along the segment
and slightly past the origin.

\subsection*{The two caps}
\begin{proposition}\label{prop:realization}
For $\epsilon>0$ sufficiently small each of $A_1$ and $A_2$
contains an embedded Lagrangian disk with boundary on the torus
$x=-\epsilon$ in the boundary of the block. Its collar is given by
$J=-x$, $s=\theta+s_0$, with $s_0$ arbitrary, in the annulus about
$d=a$ or $b$, respectively.
\end{proposition}

\begin{proof}
We construct a Lagrangian annulus joining the two collars in
\eqref{eq:cap-ends} for $-\epsilon\le x\le\epsilon$.
The action generated by $x$ rotates $z_1$ and $z_2$ in opposite
directions, so the reduced space at fixed $x$ has coordinate $q$.
Only the point $x=q=0$ corresponds to a fixed point.

Consider first a circle of constant $y$ in the reduced plane,
oriented counterclockwise. It has radius
$\sqrt{y(y+x)}/\pi$. Keeping $\arg z_2$ constant gives a lift
with $s=\theta+s_0$, of action $x+y$ with respect to the primitive
$x\,ds+y\,d\theta$, whereas keeping $\arg z_1$ constant gives a lift
with $s=s_1$, of action $y$. Thus both prescribed ends (the annuli
in \eqref{eq:cap-ends}) have the same action $y_*$. The two lifts
have different slopes precisely because $q$ winds once about zero.
Indeed, $s$ makes one full turn with $\theta=\arg q$ on the first
lift and remains constant on the second.

\smallskip
\noindent\textit{Changing the winding number.}
We now deform the circles in the $q$-plane so that for $x$
near zero they have winding number zero about the origin, allowing
us to interpolate between the two lifts.
Start with the circles
\[
 y=y_*-x\ell(x),
\]
where $\ell$ is smooth, takes values in $[0,1]$, is one for $x\le-\epsilon/8$
and zero for $x\ge\epsilon/8$. For $|x|<\epsilon/8$, push a short
arc of each circle inwards along the positive real axis, so that
for $x$ near zero the tip has passed the origin and the circle
no longer encloses it (Figure~\ref{fig:excursion}). We perform this motion
by a smooth isotopy of simple closed curves, first pushing the arc
inwards and then drawing it back out as $x$ increases. We can confine
the change to an arbitrarily narrow sector together with an
arbitrarily small disk about zero. The two passages through $q=0$
occur at nonzero $x$, where the action is free. We will later push
an arc outwards on the opposite side of each curve to ensure the
enclosed area remains equal to $y_*$ as $x$ varies.

\begin{figure}[htbp]
\centering
\begin{tikzpicture}[x=1cm,y=1cm,font=\small,
 loop/.style={line width=.85pt,line cap=round,line join=round},
 old/.style={draw=black!56,densely dashed,line width=.5pt},
 tip/.style={loop,draw=blue!60!black},
 gain/.style={loop,draw=red!65!black}]
\foreach \i/\lab in {0/{-\epsilon},1/{x_{-}},2/{0},3/{x_{+}},4/{\epsilon}}{
 \begin{scope}[shift={(\i*3.12,0)}]
 \ifnum\i=0
   \draw[loop] (0,0) circle (1.16);
 \else\ifnum\i=4
   \draw[loop] (0,0) circle (1.16);
 \else
   \draw[old] (0,0) circle (1.16);
   \draw[loop] (14:1.16) arc (14:106:1.16);
   \draw[loop] (254:1.16) arc (254:346:1.16);
   \draw[gain] (106:1.16) .. controls (-.83,.968) and (-1.45,.76) .. (-1.45,0)
                  .. controls (-1.45,-.76) and (-.83,-.968) .. (254:1.16);
   \pgfmathsetmacro{\tippos}{\i==2 ? -.36 : 0}
   \draw[tip] (14:1.16)
      .. controls (1.17,.12) and (1.03,.125) .. (.87,.125)
      -- ({\tippos+.14},.125)
      .. controls (\tippos,.125) and (\tippos,.062) .. (\tippos,0)
      .. controls (\tippos,-.062) and (\tippos,-.125) .. ({\tippos+.14},-.125)
      -- (.87,-.125)
      .. controls (1.03,-.125) and (1.17,-.12) .. (346:1.16);
 \fi\fi
 \fill (0,0) circle (1.3pt);
 \node at (0,-1.52) {$x=\lab$};
 \end{scope}
}
\draw[-{Stealth[length=4pt]},thin] (0,-2.02) -- (12.48,-2.02);
\node[fill=white,inner xsep=6pt] at (6.24,-2.02) {increasing $x$};
\node at (1.56,-2.52) {$\arg z_2$ constant};
\node at (6.24,-2.52) {interpolate};
\node at (10.92,-2.52) {$\arg z_1$ constant};
\end{tikzpicture}
\caption{The reduced curves in the $q$-plane. The tip passes
through the origin at $x_-<0$ and $x_+>0$. At $x=0$ the curve
has winding number zero. The outward displacement on the left
brings the area back to $y_*$. Dashed circles indicate the
original curves.}
\label{fig:excursion}
\end{figure}
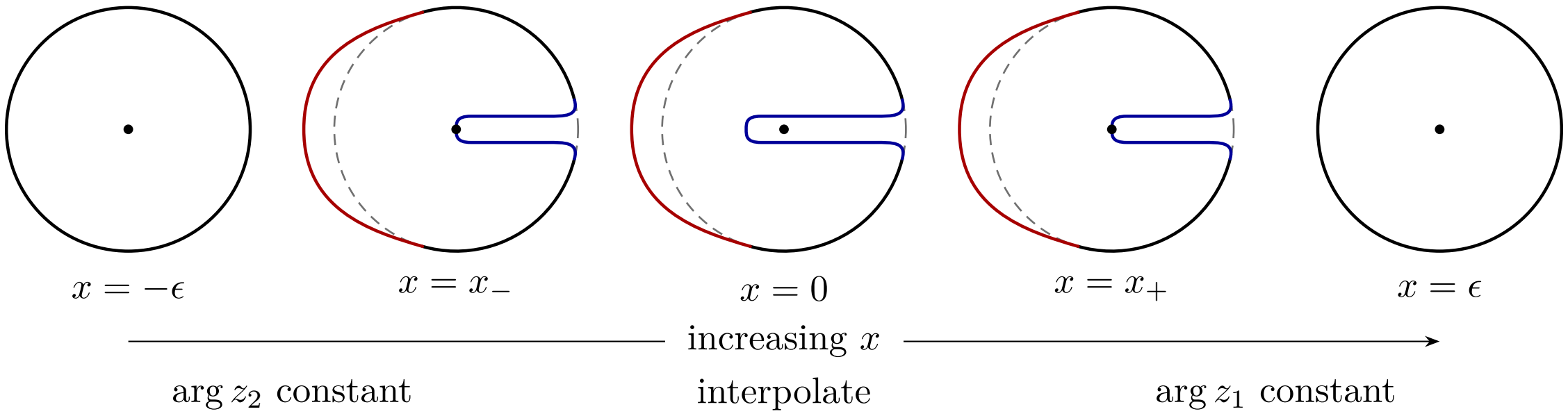

For $x<0$ lift by keeping $\arg z_2$ constant, which is possible
even at $q=0$ since $z_2\ne0$. For $x>0$ keep $\arg z_1$ constant.
On an interval about $x=0$ the curves miss the origin and have
winding number zero. Thus $\arg q$ has a smooth real-valued
determination on this family of curves, and we can interpolate
between $\arg z_1=\arg q+s_0$ and $\arg z_1=s_1$ there.
This gives a smooth family of lifts with the desired ends.

\smallskip
\noindent\textit{Restoring the area.}
The action of each lift is the area enclosed by the reduced curve,
computed in the standard model. Indeed, on the constant-$\arg z_2$
slice for $x<0$ the primitive is $(x+y)\,d\arg q$, smooth even at
the origin. On the constant-$\arg z_1$ slice for $x>0$ it is
$y\,d\arg q$. Where we interpolate, the lifts are homotopic
in the Lagrangian torus over the same loop, so their actions agree.
In this computation we use the whole reduced plane of $\mathbb C^2$,
although only a neighborhood of the loop itself needs to lie in
our chart.

Before the excursion the enclosed area is
$y_*-x\ell(x)+\min(x,0)$, between $y_*-\epsilon/8$ and $y_*$.
The excursion can be chosen to decrease it by less than
$\epsilon/8$, uniformly in $x$. Indeed, writing $r=|q|$, we have
\[
 y=\frac{\sqrt{x^2+4\pi^2r^2}-x}{2},\qquad
 0\le\partial_r y\le\pi .
\]
Thus for the reduced area form $dy\wedge d\arg q$ both a thin
sector of bounded radius and a small disk about zero have
arbitrarily small area.

Write $\mathcal A(x)$ for the action after the excursion. It is
smooth even at $x=0$, being the integral of the standard primitive
along a smooth family of lifts. On the opposite side of the circle
choose a smooth function $0\le\psi(\theta)\le1$ supported on the
unchanged arc, with $\int_0^1\psi\,d\theta\ge1/2$. Push this arc
outwards by increasing $y$ by
\[
 \frac{y_*-\mathcal A(x)}{\int_0^1\psi\,d\theta}\,\psi(\theta),
\]
keeping the angles fixed. This restores the action to $y_*$ and
preserves embeddedness. The increase is at most $\epsilon/2$ and
is supported where $|x|<\epsilon/8$. Thus on the modified arc
$J=y-y_*\le\epsilon/8+\epsilon/2<\epsilon$, leaving room before
the boundary of the block. Lemma~\ref{lem:lift} now gives the
desired embedded Lagrangian annulus.

\smallskip
\noindent\textit{Closing the disk.}
At the positive end we have $J=0$, $s=s_1$. Continue the segment
$s=s_1$ in the direction of increasing $x$, and then along an
embedded arc in $\Sigma$ to $p_\infty$, radial near its endpoint.
We can take the continuation disjoint from the closed annulus
$|x|\le\epsilon$ except at the joining point, since $d$ is
nonseparating. Lifting this arc at $J=0$ gives the section disk
constructed above, with precisely the required collar.

In the radial product region the two pieces are disjoint away from
their join by the choice of the arc. The part of the annulus outside
the product region stays in a fixed compact subset of $M$ disjoint
from $R_0\cup F_0$. Choose a tube about $R_0$ disjoint from this
compact set. Outside the tube the section disk is contained in the
collar of $\partial A$ where $r=O(\sqrt\epsilon)$, so for sufficiently
small $\epsilon$ it too misses the compact set containing this part
of the annulus. Thus the entire disk is embedded. After radial
normalization we lift the disk to the appropriate copy of the block
to obtain the desired Lagrangian disk in $A_1$ or $A_2$.
\end{proof}

\section{The diagonal disk and its neighborhood}\label{sec:pants}

In this section, we join the two Lagrangian disks constructed in
Section~\ref{sec:inner} to a Lagrangian pair of pants,
obtained as the graph of an orientation-reversing
area-preserving map between suitable truncations of $P$
and $Q_+$. Capping its two inner boundary components, we will
produce an embedded Lagrangian disk in $B$, whose boundary
has slope $\theta_B-c$ on a shifted copy of
$T=c\times S^1$.

Near $T$ in the outer collar of $B$, choose coordinates
$(x,s)$ on an annular neighborhood of $c$ in $\Sigma$,
with $x=0$ on $c$, and base coordinates $(u,\theta_B)$,
so that
\begin{equation}\label{eq:split}
     \omega=dx\wedge ds+du\wedge d\theta_B,\qquad
     u=0\text{ on the gluing hypersurface},\qquad u<0\text{ inward}.
\end{equation}
Here $s$ is the period-one angular coordinate along $c$,
oriented as the boundary of $Q_+$, and $Q_+$ lies locally
on the side $x\le0$. The outer boundary collar of the graph
will satisfy $s=-\theta_B$, giving the required slope
$\theta_B-c$.

\begin{proposition}\label{prop:outer}
For the symplectic form of Section~\ref{sec:forms} and \(h_0>0\) sufficiently small there is an embedded Lagrangian disk \(D_0\) with boundary of slope \(\theta_B-c\) on
\[
                    T'=\{u=-h_0,\ x=-h_0-\epsilon\}.
\]
Its relative framing is \(-1\), and its collar near \(T'\) is a straight conormal in the split product.
\end{proposition}

\begin{proof}
Use the caps given by Proposition~\ref{prop:realization}, with their graph collars. Truncate \(P\) at \(u=-h_0\) along its outer collar. Shrink \(Q_+\) at the two inner cuffs by \(\epsilon\) each and at the outer cuff by \(h_0+\epsilon\), in disjoint annuli within the fiber. Write \(P'\) and \(Q'\) for the resulting pants. Their areas satisfy
\[
       \int_{P'}\nu=\int_P\nu-h_0
          =1-3\epsilon-h_0
          =\int_{Q'}\sigma.
\]
At the outer cuff the graph of \(s=-\theta_B,\ x=u-\epsilon\) pulls \eqref{eq:split} back to zero. 
At each inner cuff use the boundary angle $\theta$ of the adjacent
block, opposite to the boundary orientation of $P$. The area form
on $P$ near this cuff is $-dH\wedge d\theta$. Recalling that
$J=2\epsilon-H$, we see that the collar $J=-x$, $s=\theta+s_0$
of Proposition~\ref{prop:realization} continues across the cuff
as the graph $x=H-2\epsilon$, $s=\theta+s_0$. This graph pulls
$dx\wedge ds$ back to
$dH\wedge d\theta$, and decreasing $H$ from $\epsilon$ moves into
the truncated fiber pair of pants $Q'$.
All three collar maps reverse the boundary orientations, so they extend to an orientation-reversing diffeomorphism \(f_0:P'\to Q'\). The positive forms \(\mu=-f_0^*\sigma\) and \(\nu\) agree near the cuffs and have equal total area. Their difference has a compactly supported primitive in the interior. 
Relative Moser gives a diffeomorphism $j:P'\to P'$,
equal to the identity near the boundary, with $j^*\mu=\nu$. 
The Lagrangian graph of \(f_0j\) joins the caps to form \(D_0\).

Returning to the outer cuff, with the coordinates $(x,s)$
near $c$, set \(\zeta=s+\theta_B,\ I=u-x-\epsilon\). Then
\[
                  \omega=dx\wedge d\zeta+dI\wedge d\theta_B .
\]
Put $x_0=-h_0-\epsilon$. The equations for our Lagrangian disk
near its outer cuff are $\zeta=0$, $I=0$, with $x\le x_0$,
while those for $T'$ are $x=x_0$, $I=0$. Thus the disk and $T'$
intersect cleanly along the boundary of the disk. Along the
attaching circle the disk is tangent to
$\langle\partial_x,\partial_{\theta_B}\rangle$ and the torus to
$\langle\partial_\zeta,\partial_{\theta_B}\rangle$.
Choose the compatible complex structure on the collar given by
$J\partial_x=\partial_\zeta$ and
$J\partial_I=\partial_{\theta_B}$, and extend it over
the disk. The torus framing vector $\partial_\zeta$ is then the
image under $J$ of the outward disk tangent $\partial_x$.
The relative Euler number of $TD_0$ with this outward boundary
field is $\chi(D_0)$. The map $J:TD_0\to\nu D_0$ reverses
orientation for the normal orientation induced from the ambient
symplectic orientation. Hence the torus-relative framing is
$-\chi(D_0)=-1$.
\end{proof}

We will extend a torus fibration near $T'\cup D_0$ to the gluing
hypersurface, leaving the disk itself unchanged.

\begin{proposition}\label{prop:Bsupport}
The disk $D_0$ of Proposition~\ref{prop:outer} admits a neighborhood
in $B$ carrying a proper Lagrangian torus fibration over a disk
with one simple focus--focus point. The torus $T'$ is a regular
fiber. The fibration extends to a neighborhood of $T$ in the gluing
collar, where its fibers are the tori of constant $x$ and $u$ in
the coordinates of \eqref{eq:split}. On this collar the action
coordinate of the vanishing cycle $\theta_B-c$ is $I=u-x-\epsilon$.
\end{proposition}

\begin{proof}
As in Section~\ref{sec:inner}, identify a neighborhood of
$T'\cup D_0$ with the standard torus and thimble neighborhood
\cite[Lemma~4.11]{PT}. Near $T'$ use
\[
 \pi(|z_1|^2-|z_2|^2)=I,\qquad
 y=y_0+x-x_0,\qquad \arg z_1=\theta_B,\qquad \arg q=\zeta.
\]
This gives precisely the symplectic form and the disk collar
above, so the same relative extension argument applies.

Reduce by the circle action generated by $I$. At $I=0$ the torus
$T'$ projects to a circle in the $q$-plane and $D_0$ to a radius
joining it to the origin. Thicken their union to an annulus
containing the origin in its interior, foliated by circles which
agree with the concentric circles near the outer boundary.
Taking the inverse images of these circles for all sufficiently
small $|I|$ gives a Lagrangian torus fibration with one node.
Indeed, $(I,q)$ is proper, and at the origin the quadratic model
is the same as in Proposition~\ref{prop:Asupport}. Thus by taking
the annulus thin enough and then restricting $|I|$, we can
construct this fibration inside any given neighborhood of $T'\cup D_0$.
Cut it along the tori $x=x_0$ near $T'$, retaining the side
$x\le x_0$ containing the node.

To continue to the gluing hypersurface we join $(x,u)=(x_0,-h_0)$
to $(0,0)$ by a path of split tori
\begin{equation}\label{eq:rail}
 I=f(x),\qquad\text{i.e.,}\qquad u=x+\epsilon+f(x),\qquad x_0\le x\le0,
\end{equation}
where $f=0$ near $x_0$, $f=-\epsilon$ near zero and $f'>-1$.
Such a function exists since $-x_0=h_0+\epsilon>\epsilon$.
Thus $u$ increases strictly along the path. In particular these
tori miss $D_0$ after leaving $T'$, since the graph lies over the
truncated pair of pants and meets the outer collar only where
$u\le-h_0$.

Thicken the path to a narrow band $|I-f(x)|\le w$. At $x=x_0$
the fibrations on the two sides agree in the product coordinates.
Away from this overlap we can take the band and the neighborhood
of $T'\cup D_0$ sufficiently small that their total spaces are
disjoint. Extend $f$ by $-\epsilon$ slightly past zero and cut the
band at $u=0$. This keeps whole tori and gives exactly the edge
$|x|\le w$ on the gluing hypersurface. The base is still a disk
after rounding the corners away from this edge.

The action of $\theta_B-c$ vanishes at $T'$ by Stokes' theorem
applied to $D_0$. Since $I$ generates this circle action and
vanishes at $T'$, the action on the split collar is $I=u-x-\epsilon$.
\end{proof}

The neighborhood construction uses only the embedded
Lagrangian torus--disk pair, its prescribed outer collar,
and the fact that the disk meets the outer collar region
only where $u\le-h_0$. The number of inner caps used to
construct the disk does not enter this argument. Thus the same
construction can be reused in Section~\ref{sec:higher}, where we attach
$r-1$ caps to a planar surface.

\section{Extending the boundary twists}\label{sec:shears}

\begin{lemma}\label{lem:translation}
Let \(V\) be an embedded neighborhood in a block, carrying a proper Lagrangian torus fibration over a disk $D$. 
Assume it has a single simple focus--focus point over an interior value, with primitive vanishing cycle \(\alpha\), 
and complete regular tori over every other value, including at the boundary. 
Let $E\subset\partial D$ be the boundary edge whose
inverse image lies in the gluing hypersurface. Near $E$, assume that the fibration agrees with a
prescribed marked split product.
Choose a cut from the nodal value to a point of
$\partial D\setminus E$. On a collar of $\partial D$
opened along this cut, choose a smooth real-valued step
function whose values near the two sides of the cut are $0$ and $1$.
We assume that the transition from $0$ to $1$ occurs in the prescribed split collar of $E$,
where the function equals the surgery profile function $\chi(x)$ chosen in the introduction, and that it is locally constant with values $0$ or $1$ 
near the remaining boundary~edges.

Let $I_\alpha$ be the action of the vanishing cycle $\alpha$,
normalized to vanish at the node. On the cut base, choose
a complementary cycle $\beta$ so that $(\alpha,\beta)$ is
an integral basis of the first homology of each regular
torus, and denote its action by $I_\beta$.
Choose the monodromy convention in which continuation
around the node sends $I_\alpha\mapsto I_\alpha$, 
$I_\beta\mapsto I_\beta+I_\alpha$.
Then there is a symplectomorphism of the block which,
throughout a smaller prescribed split collar, agrees with
the time-one Hamiltonian map generated by
$\chi(x)I_\alpha$. Equivalently, in action--angle coordinates
it translates the angular variables by the covector
$d(\chi(x)I_\alpha)$.
The inverse symplectomorphism realizes the opposite twist.
\end{lemma}

The action $I_\alpha$ need not vanish anywhere on the
gluing edge $E$. In Proposition~\ref{prop:Asupport}, for instance,
the action of $\theta_A$ is equal to $\epsilon$ along this edge.
The prescribed collar map includes the full translation
$d(\chi I_\alpha)=\chi\,dI_\alpha+I_\alpha\,d\chi$.
The proof uses monodromy to interpolate this translation
to an integral-period translation, hence the identity,
near the nodal fiber; it does not require a Lagrangian
thimble extending to $E$.

\begin{proof}
Contracting the base to a vanishing path and using the nodal model gives \(V\) the homotopy type of a regular torus with one thimble attached. Since the attaching circle is nonzero in first homology, \(H_2(V;\mathbb R)\) is generated by the regular Lagrangian torus. 
Hence the symplectic form is exact, and the period functions of a primitive have linear monodromy.
(The action $I_\alpha$ is independent of the choice of primitive, while
changing the primitive only changes $I_\beta$ by an overall additive constant.) 
Remove a smaller disk around the nodal value and restrict
the chosen cut to the remaining annulus. 
Extend the step function specified in the statement of the lemma over
the cut annulus, preserving its prescribed values near
the outer boundary and with a jump of $1$ across the cut.
Denoting this extension by $\chi$ again, 
the function \(Q=I_\beta-\chi I_\alpha\) descends to a single-valued smooth
function on the uncut annulus, since the jumps across the cut cancel. 
Let \(s_0\) be zero on full outer collars and one near the inner edge of the annulus. The formula
\[
                         d(\chi I_\alpha)+d(s_0 Q)
\]
defines a closed covector modulo the integral period lattice. In action-angle coordinates its translation is symplectic. Near the inner edge the covector is \(dI_\beta\), so the time-one map is the identity and extends through the node. 
On a full collar of every boundary face lying over $\partial D\setminus E$, \(s_0=0\) and \(\chi\) is locally integral, so the time-one map is again the identity. On the marked collar it agrees with \(d(\chi(x)I_\alpha)\) in both the tangential and the normal direction. 
Extending the time-one map by the identity outside \(V\) now gives the desired symplectomorphism.
\end{proof}

We apply Lemma~\ref{lem:translation} to the two neighborhoods
constructed in Propositions~\ref{prop:Asupport} and~\ref{prop:Bsupport}.
In the common marking on the gluing collar, $\theta_A=-\theta_B$
and $u=H-\epsilon$ on the $A$ side. Thus the action of $\theta_B$
on this side is $-J=H-2\epsilon=u-\epsilon$. The two actions, for
$\theta_B$ and $\theta_B-c$ respectively, are therefore
\[
 I_A=u-\epsilon,\qquad I_B=u-x-\epsilon.
\]
Choose the transition of $\chi$ in the common part of the two
split collars. We take the inverses of the maps supplied by the
lemma on both sides.

\begin{proposition}\label{prop:matching}
After a Hamiltonian collar correction, the quotient of the boundary restrictions of the
two symplectomorphisms, expressed in the common marking,
is the centered unit Luttinger shear in direction $c$.
\end{proposition}

\begin{proof}
Choose $\chi$ so that \(\chi(-x)=1-\chi(x)\). 
The two maps are cotangent translations
near the rim torus $T$, so the quotient of their boundary restrictions,
in the order $B$ composed with the inverse of $A$,
is generated by the difference of their generating functions, namely
\[
-\chi(x)I_B+\chi(x)I_A=x\chi(x).
\]
Thus $\theta_B$ is fixed and $s$ changes by
$\chi(x)+x\chi'(x)$.
The correction \(x\chi'(x)\) has integral zero because \(\chi'\) is even. 
There is therefore a function $G(x)$, vanishing near both
ends of the annulus, such that $G'(x)=-x\chi'(x)$.
Multiply $G$ by a cutoff in the normal coordinate which
equals one near the gluing hypersurface.
The resulting Hamiltonian correction extends over the block $B$
and changes the quotient boundary map to
$s\mapsto s+\chi(x)$, with $\theta_B$ fixed.
\end{proof}

\medskip
\noindent\emph{Remark.}
The same construction works for centered Luttinger surgery along $T$
in the direction $c$ with any integral coefficient $k$. Indeed, in the
common collar coordinates the two block symplectomorphisms after
correction commute, since both fix $(x,u)$ and translate the angular
coordinates by functions of $(x,u)$. Their $k$-th powers therefore
glue to give a symplectomorphism from $\Xsp$ to the manifold obtained
by the shear $s\mapsto s+k\chi(x)$.

\section{Comparison with the branched cover}\label{sec:comparison}

The block symplectomorphisms constructed in
Section~\ref{sec:shears} identify $\Xsp$ (with the canonical symplectic form
constructed in Section~\ref{sec:forms})
with the manifold obtained by changing the gluing of the blocks $A$ and $B$
by the shear $s\mapsto s+\chi(x)$.
It remains to identify the resulting symplectic manifold
with $\Xgen$ equipped with its canonical form.

We first check that this change of gluing is the centered
unit Luttinger surgery of \cite{ADK}.
We then deform the form of Section~\ref{sec:forms} to a
representative adapted to the branched-cover description,
keeping track of the Lagrangian surgery torus and its
marking. We show that surgery along this family gives
symplectomorphic results. At the branched-cover endpoint,
the surgery corresponds to braiding two branch sheets;
we identify the resulting double cover and its symplectic
form with the general Horikawa surface and its canonical
form.

\subsection*{The square-tube clutching map}
Return to the split coordinates $(x,s,u,\theta_B)$ near
the rim torus $T=c\times S^1$ used in
Section~\ref{sec:shears}, with
\[
\omega=dx\wedge ds+du\wedge d\theta_B.
\]
The gluing hypersurface is $u=0$, with $u<0$ on the
$B$ side and $u>0$ on the $A$ side.
Write $s_A$ and $s_B$ for the angular coordinate $s$
on the two sides.
The gluing from \(A\) to \(B\) is \(s_B=s_A+\chi(x)\). On the newly glued product tube use the angle \(\widehat{s}=s_A+\chi(x)\) on the \(A\) half and \(\widehat{s}=s_B\) on the \(B\) half. Both coordinate changes preserve the split form. On the \(u>0\) face of a square normal tube the map from the filling coordinates to the old exterior has \(s=\widehat{s}-\chi(x)\). It is the identity on the \(u<0\) face. On the two \(x\)-end faces the difference is an integer translation, hence is also the identity. In cotangent coordinates \((q_1,q_2,p_1,p_2)=(s,-\theta_B,-x,u)\) the form is \(\sum dq_i\wedge dp_i\). The transition on the face \(p_2>0\) adds \(\chi(p_1)\) to \(q_1\) modulo one, because \(\chi(-x)=1-\chi(x)\). This is the centered coefficient \(+1\) map in the square-tube convention of \cite[Definition 2.1]{ADK}. 
Orient the meridians of the original and replacement tubes
clockwise in the $(p_1,p_2)$-plane, and denote
the original meridian class by $\mu$.
The gluing map from the boundary of the replacement tube
to the boundary of the surgery exterior sends its meridian
to $\mu+c$ and fixes both longitude classes.

\begin{lemma}\label{lem:deform}
Suppose \(\omega_t\) is a fixed-class path of symplectic forms invariant
under the deck involution on the special surface, with a smoothly marked
involution-invariant Lagrangian torus \(T_t\) for every \(t\). Suppose the deck involution reverses \(c\) and fixes the \(\theta_B\) direction. Under the natural smooth identification, centered Luttinger surgery in the \(c\)-direction gives a 
fixed-class path of symplectic forms.
\end{lemma}

\begin{proof}
By equivariant isotopy extension and the parametric cotangent neighborhood theorem, 
we may identify the moving torus neighborhoods with a fixed neighborhood,
preserving the markings and the deck involution, so that
the pulled-back forms $\omega_t$ agree on this neighborhood.
Choose \(\alpha_t\) with \(d\alpha_t=\dot\omega_t\) and average over the involution. On the tube \(\alpha_t\) is closed, and its period on \(c\) vanishes because the involution reverses \(c\). An exact adjustment with a cutoff makes it a multiple of \(d\theta_B\) on the tube. 
The surgery gluing preserves $\theta_B$, so the adjusted
primitive extends over the replacement tube as a multiple of
$d\theta_B$. Writing $\widetilde\omega_t$ for the
forms after surgery and $\widetilde\alpha_t$ for these
extended primitives, we have 
$\frac{d}{dt}\widetilde\omega_t=d\widetilde\alpha_t$.
Thus the surgered forms have constant cohomology class,
and Moser's theorem gives symplectomorphisms between them.
\end{proof}

\subsection*{A form from the branched cover}
Start downstairs on \(\F_2\) with a K\"ahler form in the class \(S+(2+2\epsilon)f\). 
Keep the double covering map fixed. 
Working in local holomorphic coordinates $b$ over a disk in the base
direction, and $y$
in the fiber direction, we can write the six branch sheets locally as graphs
\(y=h_j(b)\).
We straighten the branch sheets by a fiberwise change of
trivialization. Near the $j$th sheet, replace $y$ by
$\widetilde y=y-h_j(b)+h_j(0)$, so that this sheet becomes
the constant section $\widetilde y=h_j(0)$.
Cut off these translations in disjoint fiber neighborhoods
of the six sheets. After shrinking the base disk, they
define a smooth change of trivialization, equal to the
identity on the central fiber and holomorphic in the fiber
direction near each sheet.
A local transverse coordinate there is
$\xi=\widetilde y-h_j(0)=y-h_j(b)$.
Upstairs, we choose a holomorphic coordinate $w$ transverse
to the ramification divisor, so that the double covering
map is $(w,b)\mapsto(\xi=w^2,b)$.

In this straightened trivialization, choose a product form
$\kappa_{\mathrm{prod}}=\sigma_0+\nu_0$, where $\sigma_0$
is the restriction of the original downstairs form $\kappa$
to the central ruling fiber and $\nu_0$ is a positive base
area form. We want to replace $\kappa$ by this product form
over a smaller base disk, leaving it unchanged outside
the original disk.
Since the two forms agree on the central fiber, their difference is exact
and contraction along the base disk gives a 1-form $\gamma$ satisfying
$d\gamma=\kappa_{\mathrm{prod}}-\kappa$.
Choose a base cutoff $\eta$ equal to one on a smaller disk
and zero near the boundary of the original disk, and put
\[
\kappa_t=\kappa+t\,d(\eta\gamma),\qquad 0\le t\le1.
\]
These forms are closed and remain in the original cohomology
class; $\kappa_1$ is product over the smaller disk.
To ensure positivity, note that on a base disk of radius
$r_b$ the primitive $\gamma$ has size $O(r_b)$, while
$d\eta$ has size $O(r_b^{-1})$. Thus the mixed and horizontal
errors introduced by the cutoff are bounded.
At each point in the base, the vertical restriction of
$\kappa_t$ is a convex combination of positive area forms.
Add a positive base form throughout the cutoff region to retain positivity 
of the four-dimensional form and of its restrictions to the branch sections. 
Its integral is \(O(r_b^2)\). To compensate for the added area, subtract the
same amount of base area in a fixed disk of regular values away from the modification, 
after choosing \(r_b\) small enough that this subtraction preserves
positivity. The resulting deformation fixes the class and keeps the branch sections symplectic. 

In Lemma~\ref{lem:marked-path} below, we make the pulled-back form
symplectic by adding a small exact correction near the
ramification divisor, following \cite[\S3]{ADK}. Over the smaller product disk,
we will choose this correction to be pulled back from the covering
fiber, so that the corrected form upstairs is also a product.

\subsection*{The marked family}
\begin{lemma}\label{lem:marked-path}
There is a path of involution-invariant symplectic forms in the canonical class on \(\Xsp\), with a smoothly marked Lagrangian torus at every parameter. At one end the torus is the lift of the product branch annulus; at the other it is the gluing torus for the representative of Section~\ref{sec:forms}. The surgery direction throughout is the fiberwise circle \(c\), the double lift of the chosen branch arc.
\end{lemma}

\begin{proof}
Let \(g:M\to\F_2\) be the auxiliary double cover, \(R_g\) its ramification divisor, and \(\kappa_v\), \(0\le v\le1\), the preceding path of downstairs forms, from the product near the cap to the original K\"ahler form
(i.e., backwards from the above construction). The branch divisor stays symplectic throughout. Following \cite[\S3]{ADK}, we perturb the pullback by an exact form.

On the complex surface \(M\) let \(h\) be a smooth invariant Hermitian metric on \(\mathcal O(R_g)\) and let \(r\) be the squared norm of the defining section of $R_g$.
The exact form \(dd^c r\) is positive on \(\ker dg\) along \(R_g\): in a holomorphic normal coordinate \(w\), \(r=h_0|w|^2\) with \(h_0>0\). Choose a cutoff equal to one near zero and use \(a_K=d^c(\chi(r)r)\). Its differential has type \((1,1)\) and the same normal positivity along $R_g$.

Over a small closed product disk the six sheets are constant in the straightened trivialization. The double cover is a product in that region, with local covering map \((w,b)\mapsto(w^2,b)\). 
Choose disjoint coordinate disks in the fiber, one around each ramification point. On each take the fiberwise one-form \(\chi_0(|w|^2)(\Re w\,d\Im w-\Im w\,d\Re w)\) with \(\chi_0=1\) near zero and compact support in the disk. Extend their sum by zero on the rest of the fiber and pull it back to the product, obtaining \(a_P\). 
Take a cutoff on the base which is $1$ on a smaller disk and zero before the product charts end. Use it to interpolate between \(a_P\) there and \(a_K\) outside, and call the result \(a_0\). 
All choices are invariant under the deck involution. The differential of the cutoff function lifted from the base vanishes on $\ker\,dg$, so \(da_0\) is positive on each oriented kernel plane along \(R_g\).

With the cap radius \(r_b\) and the downstairs family now fixed, put \(a_v=(1-v)a_0+v a_K\), \(A_v=g^*\kappa_v\), and \(\Omega_v=A_v+\delta\,da_v\), 
for $\delta>0$ to be chosen sufficiently small. The 2-form \(A_v\) has rank two along $R_g$, is positive in the branch direction, and \(da_v\) is positive on its kernel. Thus \(A_v\wedge da_v\) has a uniform positive lower bound, relative to a fixed volume form, on a neighborhood of \(R_g\) for all \(v\). There \(A_v^2\ge0\) and the term \(2\delta A_v\wedge da_v\) dominates the bounded quadratic error in \(\Omega_v^2\). 
On the compact complement \(A_v^2\) itself has a positive lower bound. Hence a single \(\delta>0\) makes every \(\Omega_v\) symplectic. 
Over the regular cap where we straightened the branch locus, positivity of $\Omega_v$ on the fibers follows by the same compactness argument on vertical tangent planes: the pulled-back fiberwise form is positive away from the ramification points, where it vanishes, and the correction $\delta\,da_v$
is positive on the vertical tangent planes at those points.
Exactness gives \([\Omega_v]=g^*[\kappa_v]\). At \(v=0\) the form is a product on the smaller disk. At \(v=1\) the form has type \((1,1)\). Its Hermitian determinant is positive by the square estimate, and at an unbranched point it is positive definite for small \(\delta\). Its signature is constant on \(M\), so \(\Omega_1\) is K\"ahler. Join this endpoint to \(\omega_\epsilon\) by 
straight-line interpolation, giving a path of involution-invariant K\"ahler forms in the same cohomology class \eqref{eq:aux}.

To perform the cyclic base change for the entire family of symplectic forms,
we first put all of them into split product form over
a common smaller cap. Apply the radial parallel transport
and radial rescaling construction of
Section~\ref{sec:forms} to the family just constructed,
including its final K\"ahler interpolation.
Positivity on the fibers and the symplectic orientation
ensure that the radial rescaling is defined. By compactness
of the parameter interval, we may shrink the base disk
so that these coordinate changes and their inverses are
defined throughout the family and depend smoothly on
the parameter. In the resulting identifications, the
symplectic forms are all expressed as split product forms over one common smaller cap, although
their fiber area forms may vary.
At the $\omega_\epsilon$ endpoint we may keep the normalization
of Section~\ref{sec:forms}. Indeed, any two such radial changes
agree near the center, and interpolation of their increasing
radial functions joins one to the other, preserving the product
over a smaller disk. At the $\Omega_0$ endpoint the radial change
is a base map on the product disk and can be cut off within
that disk, so it descends through the double cover.

The common product disk obtained in this way may be smaller than
the disk $\Delta=\{H\le\epsilon\}$ chosen in Section~\ref{sec:forms}.
We will therefore first carry out the deformation with the marked
torus lying over a smaller circle, and move it out to the gluing
hypersurface only at the $\omega_\epsilon$ endpoint.

Choose a circle centered at zero inside the common product disk and inside
$\Delta$, and place the two cyclic branch values and the projection
of the support of $\beta$ strictly inside this circle, as allowed
in Section~\ref{sec:forms}. Pull back under the cyclic base change
and add the same $\beta$ throughout the family. The computation
in Section~\ref{sec:forms} gives a symplectic path in the canonical
class. Let $\gamma$ be the lift of the chosen circle on the side
of $A$. In the product trivializations the tori $c\times\gamma$
are Lagrangian, with the deck involution reversing $c$ and preserving
$\gamma$. At the $\Omega_0$ endpoint this torus is the full inverse
image of the chosen branch arc times $\gamma$ downstairs.

At the $\omega_\epsilon$ endpoint we still have to move the
torus out to the original gluing hypersurface. Keeping the form
fixed, enlarge the circle to $\partial\Delta$ through concentric
circles. Their lifts on the side of $A$ sweep out an annulus in
$P$, since both branch values are inside the initial circle.
Taking the product with $c$ completes the path of marked Lagrangian
tori. Lemma~\ref{lem:deform} allows this motion even though the area
swept out by the base circle is nonzero.

At the $\Omega_0$ endpoint, denote by $G:\Xsp\to\F_6$ the double
cover obtained by cyclic base change, and by $\pi:\Xsp\to M$ and
$\bar\pi:\F_6\to\F_2$ the cyclic covering maps, so that
$g\circ\pi=\bar\pi\circ G$. We keep the same notation for
$\Omega_0$, $\kappa_0$ and $a_0$ after radial normalization and
write $\beta$ also for its pullback to $\F_6$. The resulting
symplectic form on $\Xsp$ is
\[
 \pi^*\Omega_0+\beta
 =G^*(\bar\pi^*\kappa_0+\beta)+\delta\,d(\pi^*a_0).
\]
At a point common to the two ramification loci, the cyclic map in product charts is \(\pi(w,b)=(w,b^3)\). Its differential identifies the \(w\)-plane \(\ker dG\) with \(\ker dg\), so the exact correction is positive on that plane. Away from the cyclic ramification the same positivity follows by local pullback. Thus the form over the marked branch annulus is the regularized branched-cover form used in \cite[Proposition~3.1]{ADK}.
\end{proof}

\subsection*{Identification after surgery}
At the $\Omega_0$ endpoint let \(e\) be the branch arc in the quotient fiber and choose a thin disk \(U_e\) about it containing no other branch points. 
Denoting by \(N_\gamma\) a small annular collar neighborhood of \(\gamma\) in the base of the genus-two fibration, 
inside the split product neighborhood the fibers of the projection 
\(U_e\times N_\gamma\to U_e\) are symplectic annuli (identified with $N_\gamma$ in the base of the genus-two fibration). 
The downstairs form splits on this product, so parallel transport along \(e\) fixes the \(N_\gamma\)-coordinate. The circle \(\gamma\) therefore sweeps out \(e\times\gamma\), a Lagrangian annulus meeting the branch curve exactly in its two boundary circles. Its interior has two lifts which join at the ramification circles to give the marked torus \(c\times\gamma\). These are the parallel transport and lift hypotheses of \cite[\S3]{ADK}.

Choose the transverse orientation to $c$ within the lifted
torus to point in the direction of decreasing $\theta_B$,
equivalently increasing $q_2=-\theta_B$.
With this convention, the unit Luttinger surgery whose
gluing sends $\mu$ to $\mu+c$ corresponds downstairs to
one half-twist exchanging the section sheet and the other
branch sheet along the branch annulus \cite[Proposition~3.1]{ADK}.
Reversing the coorientation changes the sign of the half-twist. 
In either convention the sheets are interchanged. The auxiliary five-section is connected,
since its vanishing arcs in the standard factorization contain the four consecutive half-twists on five points \cite[\S4.1]{Auroux}. 
Removing the five disks lying over the regular cap leaves
the five-section connected. Removing also the inverse
images of the critical values of the base projection gives a connected unbranched
five-sheeted covering of the punctured base disk.
Thus the covering monodromy in this block is transitive. 
Each side of the gluing circle contains a whole copy of this block, so on each side the five branch sheets 
other than the exceptional section $S$ belong to a single component. Four unchanged collars join the two finite pieces. The transposed collars join both pieces of the exceptional section to them. Thus the braided branch curve is connected and has class
\[
                   S+5(S+6f)=6(S+3f)+12f.
\]
The base form is in class \(S+7f\) and is isotopic to its K\"ahler representative by the downstairs deformation and cyclic base-area correction. 
Under the identification of ruled surfaces described in
\cite[\S4.1]{Auroux}, the form has class \((1,4)\) and the branch curve has bidegree \((6,12)\). Its intersection with a ruling fiber is six, so the isotopy theorem of Siebert and Tian applies \cite{ST,Auroux}. The resulting double cover carries the canonical form on \(\Xgen\) \cite[Proposition 4.1 and Theorems 4.2--4.3]{Auroux}. Lemma~\ref{lem:deform} transports this identification along the marked family.

\begin{proof}[Proof of Theorem A]
Capping the graph in Proposition~\ref{prop:outer} with the two disks
of Proposition~\ref{prop:realization} gives the disk $D_0$ in $B$.
Its neighborhood and that of the section disk in $A$ both reach
the original gluing torus by Propositions~\ref{prop:Bsupport}
and~\ref{prop:Asupport}. In the common collar coordinates their vanishing actions are \(u-x-\epsilon\) and \(u-\epsilon\), respectively.

The construction in Section~\ref{sec:shears}, culminating
in Proposition~\ref{prop:matching}, gives symplectomorphisms
of the two blocks whose boundary restrictions differ by
the centered unit Luttinger shear. They therefore glue
to a symplectomorphism from $\Xsp$ to its Luttinger surgery.

Apply Lemma~\ref{lem:deform} to the path of Lemma~\ref{lem:marked-path}. The surgered surfaces at its two ends are symplectomorphic. At the branched-cover end the surgery torus is the double lift of the branch annulus. Braiding the branch curve and applying the degree-six isotopy above identify the resulting cover with \((\Xgen,\omega_{\mathrm{gen}})\). Composing the two identifications proves the theorem.
\end{proof}

\section{The higher Horikawa pairs}\label{sec:higher}

We prove Theorem B by adapting the constructions of
Sections~\ref{sec:forms}, \ref{sec:pants}, and
\ref{sec:comparison}. The auxiliary blocks and the local results of
Section~\ref{sec:inner} remain unchanged. Throughout this section
$r=2m+1\ge3$ is fixed and $\epsilon$ may depend on $r$.

\subsection*{The surfaces, canonical form, and block decomposition}
On the Hirzebruch surface $\F_{2r}$ let $S$ be the exceptional section, $f$ a ruling
fiber, and $S_+=S+2rf$ the positive section class. The special surface $\Xsp(r)$ is the double cover branched along
$S\sqcup C_r$, where $C_r$ is a smooth member of
$|5S_+|$ disjoint from $S$. The general surface $\Xgen(r)$ is
the double cover of $\F_0=\PP^1\times\PP^1$ branched along a
smooth curve of bidegree $(6,4r)$. Their genus-two fibrations are
induced by the rulings. Write $\pi:\Xsp(r)\to\F_{2r}$ for
the covering map, $R$ for its ramification section, and $F$
for a regular genus-two fiber. The
double-cover formula gives
\begin{equation}\label{eq:higher-canonical}
 K_{\Xsp(r)}=\pi^*(S+(3r-2)f)
 =\PD(2[R]+(3r-2)[F]),\qquad K^2=8r-8.
\end{equation}
Since $R^2=-r$, $R\cdot F=1$, and $F^2=0$, the canonical
areas are $\omega(R)=r-2$ and $\omega(F)=2$.
The quotient class $S+(3r-2)f$ is ample for $r\ge3$.
On $\F_0$, with square-zero classes $H,f$ satisfying
$H\cdot f=1$, the corresponding quotient class is
$H+(2r-2)f$, also ample.

Use the auxiliary double cover of $\F_2$ and the invariant
form $\omega_\epsilon$ constructed in Section~\ref{sec:forms},
in class $2\PD[R_0]+(2+2\epsilon)\PD[F_0]$.
Choose a degree-$r$ cyclic covering of the base spheres whose
two branch values lie in the interior of $\Delta$.
The inverse image of the complementary disk consists of $r$
disks, each mapped diffeomorphically onto it. The inverse image
$P_r$ of $\Delta$ is connected and has $r$ boundary components;
Riemann--Hurwitz gives
\[
 \chi(P_r)=r-2(r-1)=2-r.
\]
Thus $P_r$ is a sphere with $r$ holes, and every boundary
component maps with degree one to $\partial \Delta$.
The base change of the auxiliary cover is a special surface
$\Xsp(r)$ as above.

Pull back the normalized auxiliary form and add a nonnegative
base form $\beta_r$ supported in the interior of $P_r$, positive
at the two cyclic ramification points, with
\begin{equation}\label{eq:higher-beta}
 \int\beta_r=(3r-2)-r(2+2\epsilon)=r-2-2r\epsilon.
\end{equation}
This is positive for $0<\epsilon<1/6$. The pullback represents
$2\PD[R]+r(2+2\epsilon)\PD[F]$, so the resulting form has
class~\eqref{eq:higher-canonical}. The positivity and isotopy
arguments of Section~\ref{sec:forms} apply with degree $r$
in place of three: the base correction supplies positivity at
cyclic ramification, and before radial normalization the form
is K\"ahler. We obtain a canonical representative split as
$\sigma+\nu_r$ over $\Sigma\times P_r$.

Separating one auxiliary block gives
\begin{equation}\label{eq:higher-blocks}
 \Xsp(r)=A_0\cup B_{r-1},\qquad
 B_{r-1}=(\Sigma\times P_r)\cup(A_1\sqcup\cdots\sqcup A_{r-1}).
\end{equation}
Here $A_0$ is a copy of the block $A$, and $B_{r-1}$ is the
piece containing $r-1$ auxiliary blocks, as in \cite{smooth}.
The cuff adjoining $A_0$ is called the outer cuff; the other
cuffs are inner. The product trivialization identifies the
fiber markings with the same curves $a,b,c\subset\Sigma$
used earlier. The involution exchanges the fiber pairs of
pants $Q_+,Q_-$, each of $\sigma$-area one.
The part of the ramification section in each $A_j$ has area
$\epsilon$, so
\begin{equation}\label{eq:higher-budget}
 \int_{P_r}\nu_r+r\epsilon=r-2.
\end{equation}
Each marked block carries exactly the auxiliary form used in
Section~\ref{sec:inner}. Increasing $r$ changes the topology and area
of the planar base, but leaves the local cap construction unchanged.

\subsection*{The planar graph and its Lagrangian caps}
We replace the single fiber pair of pants of
Section~\ref{sec:pants} by an immersed planar surface.
Take $r-2=2m-1$ copies of the fiber pants in the order
\[
 Q_+,Q_-,Q_+,\ldots,Q_-,Q_+.
\]
Join copies $2j-1$ and $2j$ along their $a$-boundaries,
and copies $2j$ and $2j+1$ along their $c$-boundaries,
using the identifications inherited from $\Sigma$.
The first free $c$-boundary is outer; the final free
$a$-boundary and all $b$-boundaries are inner.
Orient each source pair of pants oppositely to its image in
$\Sigma$. Since the two incident collars map to opposite
sides of each joining curve, their maps extend smoothly
across the seams to an orientation-reversing immersion
\[
 \iota_r:\widehat P_r\longrightarrow\Sigma.
\]
The chain has no cycles, so $\widehat P_r$ is planar,
with $r$ boundary components and Euler characteristic $2-r$.
Moreover,
\begin{equation}\label{eq:higher-source-area}
 \int_{\widehat P_r}-\iota_r^*\sigma=r-2.
\end{equation}

\begin{figure}[b]
\begin{tikzpicture}[x=1cm,y=1cm,
  line cap=round,line join=round,font=\small,
  surface/.style={draw=black,line width=.65pt},
  cuff/.style={draw=black,line width=.7pt},
  seam/.style={draw=black,line width=.45pt},
  hidden/.style={seam,dash pattern=on 1.5pt off 1.5pt}]

\foreach \j in {0,...,4}{
  \begin{scope}[xshift=2.5*\j cm]
    \draw[surface]
      (0,.46)
      .. controls (.36,.46) and (.66,.46) .. (.83,.69)
      .. controls (.96,.87) and (.96,1.10) .. (.96,1.38);
    \draw[surface]
      (1.54,1.38)
      .. controls (1.54,1.10) and (1.54,.87) .. (1.67,.69)
      .. controls (1.84,.46) and (2.14,.46) .. (2.5,.46);
    \draw[cuff] (1.25,1.38) ellipse [x radius=.29,y radius=.105];
  \end{scope}
}
\draw[surface] (0,-.46) -- (12.5,-.46);

\draw[cuff] (0,0) ellipse [x radius=.14,y radius=.46];
\draw[cuff] (12.5,0) ellipse [x radius=.14,y radius=.46];

\foreach \x/\curve in {2.5/a,5/c,7.5/a,10/c}{
  \draw[hidden] (\x,.46)
    arc[start angle=90,end angle=270,x radius=.14,y radius=.46];
  \draw[seam] (\x,.46)
    arc[start angle=90,end angle=-90,x radius=.14,y radius=.46];
  \node[below=5pt] at (\x,-.46) {$\curve$};
}
\node[below=5pt] at (0,-.46) {$c$};
\node[below=5pt] at (12.5,-.46) {$a$};

\foreach \x in {1.25,6.25,11.25}{
  \node at (\x,-.025) {$Q_+$};
  \node[above=5pt] at (\x,1.485) {$+b$};
}
\foreach \x in {3.75,8.75}{
  \node at (\x,-.025) {$Q_-$};
  \node[above=5pt] at (\x,1.485) {$-b$};
}
\end{tikzpicture}
\caption{
The domain $\widehat{P}_r$ of the immersion $\iota_r$ for $r=7$:
five pairs of pants joined along their $a$- and $c$-cuffs.
The six cuffs at the top and right are inner; the free $c$-cuff
on the left is outer.}
\end{figure}
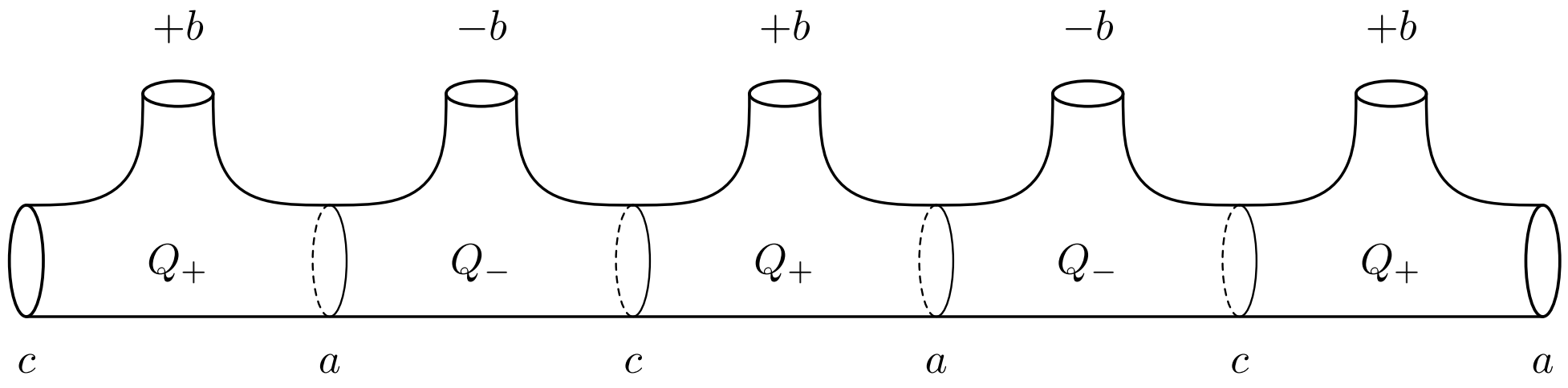

Label the inner cuffs of $P_r$ by the free boundaries of
$\widehat P_r$. In the inner-block marking the required
cap slopes are
\begin{equation}\label{eq:higher-cap-slopes}
 \theta+a;\qquad
 \underbrace{\theta+b,\ldots,\theta+b}_{m};\qquad
 \underbrace{\theta-b,\ldots,\theta-b}_{m-1}.
\end{equation}
The first two types are provided by
Proposition~\ref{prop:realization}.
For the third, apply the invariant deck involution to a
$b$-cap. On its fiber collar the involution is
$(s,x)\mapsto(-s,-x)$ and fixes the base coordinates.
It sends the collar
\[
 x=H-2\epsilon,\qquad s=\theta+s_0
\]
to
\[
 x=2\epsilon-H,\qquad s=-\theta-s_0.
\]
Both pull $dx\wedge ds$ back to $dH\wedge d\theta$.
The reflected cap lies on the opposite side of $b$ and has
slope $\theta-b$, as required by a $Q_-$ boundary.
At $H=\epsilon$ its collar has $x=\epsilon$, and continuing
the graph across the cuff by decreasing $H$ moves further
into $Q_-$.
Only one cap is needed in each block, so their interiors
are disjoint. Their boundary phases can be chosen separately.

\begin{proposition}\label{prop:higher-disk}
For sufficiently small values of the parameters $\epsilon$ and $h_0$, there is an embedded
Lagrangian disk $D_r\subset B_{r-1}$ with boundary on
\[
 T'=\{u=-h_0,\ x=-h_0-\epsilon\}
\]
and outer collar $s=-\theta_B$, $x=u-\epsilon$ in the split
coordinates of~\eqref{eq:split}. Its boundary has slope
$\theta_B-c$ and its torus-relative framing is $-1$.
\end{proposition}

\begin{proof}
Trim the outer collar of the base planar surface $P_r$ by area $h_0$.
In the abstract fiberwise planar surface $\widehat P_r$, trim the outer collar by $h_0+\epsilon$
and the inner collars by $\epsilon$ each.
Choose the parameters small enough that these trims lie
in disjoint source collars, and denote the resulting
surfaces by $P_r'$ and $\widehat P_r'$.
Equations~\eqref{eq:higher-budget} and
\eqref{eq:higher-source-area} give
\[
 \int_{P_r'}\nu_r
 =r-2-r\epsilon-h_0
 =\int_{\widehat P_r'}-\iota_r^*\sigma.
\]
The outer graph collar and the signed inner cap collars
prescribe orientation-preserving identifications between
the corresponding collars of these two oriented planar
surfaces. Extend them to a diffeomorphism
$f_0:P_r'\to\widehat P_r'$.
The positive forms $\nu_r$ and $-f_0^*\iota_r^*\sigma$
agree near the boundary and have equal total area.
Their difference therefore has a compactly supported
primitive. Relative Moser, as in
Proposition~\ref{prop:outer}, gives a diffeomorphism $j$
fixed near every boundary component such that
\[
 j^*(-f_0^*\iota_r^*\sigma)=\nu_r.
\]
The graph of $\iota_r f_0j$ in $\Sigma\times P_r'$
is Lagrangian and embedded, even though $\iota_r f_0j$ need
not be injective.
Its collars match the caps in the separate
inner blocks. Attaching these caps gives a connected
embedded surface with one boundary component and
\[
 \chi(D_r)=(2-r)+(r-1)=1,
\]
so it is a disk. Its outer collar is the same as that of
Proposition~\ref{prop:outer}.
The framing computation in that proposition applies
without change and gives $-\chi(D_r)=-1$.
\end{proof}

The proof of Proposition~\ref{prop:Bsupport} now applies
to $T'\cup D_r$. The graph lies over the truncated planar
base and the caps lie in the inner blocks; hence the disk
meets the outer collar only where $u\le-h_0$, exactly
as required for the neighborhood extension there.
We obtain an embedded one-node neighborhood reaching the
gluing hypersurface, with action
\[
 I_B=u-x-\epsilon
\]
for the vanishing cycle $\theta_B-c$.
Proposition~\ref{prop:Asupport} gives the section neighborhood
in $A_0$, with action $I_A=u-\epsilon$ for $\theta_B$ in the common
marking.
Lemma~\ref{lem:translation} and
Proposition~\ref{prop:matching} therefore give the same
corrected quotient $s\mapsto s+\chi(x)$.
The separate block maps glue to a symplectomorphism from
$\Xsp(r)$, with the canonical representative constructed
above, to its centered unit Luttinger surgery.

\subsection*{Comparison with the general surface}
We adapt Section~\ref{sec:comparison} to identify the
surgered form. In Lemma~\ref{lem:marked-path}, use the
same compact family on the auxiliary double cover of
$\F_2$, normalize it on a common product cap, and take
degree-$r$ cyclic pullback with the fixed correction
$\beta_r$ of~\eqref{eq:higher-beta}.
The resulting path of involution-invariant symplectic forms stays in
the cohomology class~\eqref{eq:higher-canonical} and carries the marked
Lagrangian torus $c\times\gamma$. As in
Lemma~\ref{lem:marked-path}, at the $\omega_\epsilon$ endpoint
we move $\gamma$ out through an annulus to the outer cuff of $P_r$. The positivity checks are unchanged:
away from cyclic ramification they follow from pullback
and fiber positivity, and at ramification the positive
base correction supplies the missing normal directions.
At a common double and cyclic ramification point the
covering map is $(w,z)\mapsto(w,z^r)$, which preserves
the normal $w$-plane to the double branch. Thus the exact
regularization of the double cover still has the required
normal positivity. 
By Lemma~\ref{lem:deform}, performing the same centered
unit Luttinger surgery along the marked torus at each
parameter gives a family of symplectic forms in a fixed
cohomology class on the surgered manifold. Moser's theorem
therefore identifies the two endpoints by a symplectomorphism.

At the endpoint constructed from $\Omega_0$, the torus is the double lift of
the branch arc defining $c$ times $\gamma$.
The argument of Section~\ref{sec:comparison} and
\cite[Proposition~3.1]{ADK} identify the unit surgery
with braiding the section sheet and one of the other
five sheets. On either side of $\gamma$, those five
sheets form a connected covering: each side contains an
auxiliary block whose vanishing arcs include the four
consecutive transpositions on the five sheets.
Four unchanged collars connect the two five-sheet pieces,
and the two exchanged collars attach both section pieces
to them. Consequently the braided branch curve is connected.

The quotient form at this endpoint has class
$S+(3r-2)f$. We now explain why it is isotopic in this
class to a K\"ahler form.
Recall that this form is obtained from a form on the
auxiliary ruled surface $\F_2$ by degree-$r$ cyclic
pullback and addition of $\beta_r$.
At the endpoint constructed from $\Omega_0$, the form
upstairs is already a product near the chosen cap before
radial normalization. The radial coordinate change
therefore depends only on the base coordinate.
The same change of base coordinate can be made downstairs
on $\F_2$, compatibly with the double covering map,
and extended by the identity outside a slightly larger disk.
First undo this normalization downstairs, and then follow
the path $\kappa_v$ of Section~\ref{sec:comparison} back
to the original K\"ahler form on $\F_2$.
At every stage, pull back by the fixed degree-$r$ cyclic
map and add the same base form $\beta_r$.
This gives a path in the class $S+(3r-2)f$.
The forms remain symplectic: away from cyclic ramification
this follows from pullback and positivity on the ruling
fibers, while at ramification $\beta_r$ supplies the
missing positivity in the base direction.
At the final endpoint, the auxiliary form is K\"ahler
and the cyclic map is holomorphic, so the corrected
pullback is K\"ahler as well.
 
Put $H=S+rf$. In the square-zero basis $H,f$, the branch
class and canonical quotient class are
\begin{equation}\label{eq:higher-branch-classes}
 B=6H+4rf,\qquad \kappa=H+(2r-2)f.
\end{equation}
By the classification of symplectic forms on ruled surfaces, 
the quotient is therefore symplectomorphic to $\mathbb F_0$, equipped
with a product K\"ahler form in the class $H+(2r-2)f$, and
the branch curve is a connected symplectic submanifold of $\mathbb F_0$ representing the
class $6H+4rf$. Siebert and Tian's isotopy theorem 
\cite[Theorem~B]{ST} applies, and proves that the branch curve is
symplectically isotopic to a smooth holomorphic curve for the standard integrable complex
structure of $\mathbb F_0$ \cite[p.~1018]{ST}.
Regularized pullback and Moser then identify
the surgery form with a canonical K\"ahler form on the
holomorphic double cover.

Finally, the smooth branch members in each original
linear system form a connected Zariski-open locus,
with disjointness from $S$ also imposed on the special
side. Their canonical classes are ample throughout.
The deformation argument of Section~\ref{sec:setup}
therefore identifies the canonical structures for all
members of either family; on a fixed surface any two
K\"ahler representatives of the canonical class are
joined by convex interpolation. This proves Theorem~B.

\section{Homology classes of Lagrangian spheres}\label{sec:sphere-span}

We prove Corollary~C by combining the algebraic vanishing cycles of
the two branched-cover models. The first ingredient is the following
integral version of the vanishing-cycle generation statement. On the
general surface of the first pair, its proof is the pencil argument in
the proof of
\cite[Proposition~9.3]{smooth}. We repeat that argument and
include the modification needed for the fixed branch section on the
special surface. All homology groups in this section have coefficients
in $\mathbb Z$.

\begin{lemma}\label{lem:vanishing-span}
Let $\pi:X\to Y$ be either of the double covers
$\Xgen(r)\to\F_0$ or $\Xsp(r)\to\F_{2r}$, for odd $r\ge3$.
For any canonical K\"ahler form on $X$, the subgroup
\[
 V_X=\ker\bigl(\pi_*:H_2(X)\longrightarrow H_2(Y)\bigr)
\]
is generated by classes of embedded Lagrangian spheres obtained as
vanishing cycles of nodal degenerations of the branch curve.
Equivalently, $V_X$ is the orthogonal complement to $\pi^*H^2(Y)$.
\end{lemma}

\begin{proof}
First consider $Y=\F_0$. Put $L=\mathcal O(3,2r)$ and choose a
generic affine pencil $s_0+ts_1$ of sections of $L^{\otimes2}$.
Its double covers form the family
\[
 Z=\{(y,w,t):w\in L_y,\ w^2=s_0(y)+ts_1(y)\},
 \qquad q:Z\longrightarrow Y.
\]
The pencil has transverse base points and
meets the discriminant only at curves with a single ordinary node;
thus $Z$ is smooth and the projection to the $t$ coordinate defines
a proper Lefschetz fibration $Z\to\mathbb C$.
Up to homotopy, the total
space $Z$ is obtained from a regular fiber $X$ by attaching
one real three-dimensional Lefschetz thimble for each critical point.
Consequently the vanishing spheres generate
\[
 \ker\bigl(i_*:H_2(X)\longrightarrow H_2(Z)\bigr),
\]
where $i$ is the inclusion of the regular fiber.

We show that the projection to $Y$ induces an isomorphism $q_*:H_2(Z)\to H_2(Y)$.
Let $D=\{s_1=0\}$ and $E=q^{-1}(D)$. Off $D$, the coordinates
$(y,w)$ uniquely determine $t$, so $Z\setminus E$ is the total
space of $L|_{Y\setminus D}$ and $q$ is a homotopy equivalence
on these complements. Moreover,
\[
 E=\widetilde D\times\mathbb C,
 \qquad \widetilde D=\{w^2=s_0|_D\}\longrightarrow D.
\]
This is a connected double cover of a smooth connected curve,
branched at the nonempty transverse intersection $\{s_0=s_1=0\}$.
The induced map $H_1(E)\to H_1(D)$ is surjective: represent a
class by a loop away from the branch points and, if its lift changes
sheets, insert a based meridian about one branch point. The modified
loop has a closed lift and represents the same homology class on $D$.

The map $q$ induces an isomorphism of normal bundles
$N_{E/Z}\to (q|_E)^* N_{D/Y}$. Indeed, the assertion is immediate away
from the base points. Near a base point, use
$a=s_0$, $b=s_1$ as local coordinates after trivializing $L$;
the equation of $Z$ is $a=w^2-tb$, and $b$ is the common normal
coordinate to $E$ and $D$. 
The Thom isomorphisms therefore give a
commutative diagram between the exact sequences
\[
 H_1(E)\longrightarrow H_2(Z\setminus E)\longrightarrow H_2(Z)
 \longrightarrow H_0(E)\longrightarrow H_1(Z\setminus E)
\]
and
\[
 H_1(D)\longrightarrow H_2(Y\setminus D)\longrightarrow H_2(Y)
 \longrightarrow H_0(D)\longrightarrow H_1(Y\setminus D).
\]
The vertical maps are surjective on the first term and isomorphisms
on the second, fourth, and fifth terms. Exactness proves that the
middle map $q_*$ is an isomorphism as claimed above. 
Since $\pi=q\circ i$, it now follows that the vanishing spheres generate $\ker\pi_*$ integrally.

For the special surface, take $Y=\F_{2r}$ and
$L=\mathcal O(3S+5rf)$, so that the branch class is $2L$.
Let $s_S$ define $S$, and choose generic sections
\[
 c_0\in H^0\bigl(Y,\mathcal O(5S+10rf)\bigr),\qquad
 d_1\in H^0\bigl(Y,\mathcal O(4S+10rf)\bigr),
\]
with $\{c_0=0\}$ smooth and disjoint from $S$.
Use the family
\[
 Z=\{w^2=s_S(c_0+t s_Sd_1)\},\qquad q:Z\longrightarrow Y.
\]
Since $c_0+t s_Sd_1$ restricts to $c_0|_S$ on $S$, the moving
component of the branch divisor remains disjoint from $S$ for all
finite $t$.
The linear system $|4S+10rf|$ separates first jets at two distinct
points and second jets at one point. Away from $S$, multiplication
by $s_S^2$ preserves this property, so a generic pencil has only
ordinary nodal degenerations there.
Thus this is again a proper Lefschetz family with smooth total space,
and its vanishing spheres generate $\ker i_*$.

Put $U=Y\setminus S$ and $Z^\circ=q^{-1}(U)$.
On $U$, the coefficient of $t$ vanishes along the smooth connected
curve $D^\circ=\{d_1=0\}\setminus S$.
Off $D^\circ$, solving for $t$ again identifies the total space
with a line bundle. Its inverse image is a product with $\mathbb C$
of a double cover of $D^\circ$, branched along
$\{c_0=d_1=0\}$. These intersections are transverse, nonempty, and lie away from $S$.
The same loop-lifting and
Thom-sequence argument therefore gives
\[
 H_2(Z^\circ)\xrightarrow[\ q_*\ ]{\ \cong\ }H_2(U),
 \qquad H_1(Z^\circ)\cong H_1(U)=0,
\]

It remains to put the section back. The inverse image of $S$ in
$Z$ is $S\times\mathbb C$, and the normal map has degree two,
as in the local equation $w^2=u$ for a branched double cover.
Since $H_1(S)=0$ and $H_1(Z^\circ)=H_1(U)=0$, the Thom sequences give short exact sequences
\[
 \begin{aligned}
 0&\longrightarrow H_2(Z^\circ)\longrightarrow H_2(Z)
 \longrightarrow H_0(S)\longrightarrow0,\\
 0&\longrightarrow H_2(U)\ \longrightarrow H_2(Y)
 \longrightarrow H_0(S)\longrightarrow0.
 \end{aligned}
\]
The map between them is an isomorphism on the left and multiplication
by two on the right. Hence $q_*:H_2(Z)\to H_2(Y)$ is injective
(with image of index two). This again implies
$\ker i_*=\ker\pi_*$, as required.

Finally, we equip these families with K\"ahler forms whose
restrictions to the smooth fibers represent the canonical class,
thereby verifying that the vanishing spheres are Lagrangian for canonical
forms.
In both cases, the canonical classes are pullbacks of
ample classes on the quotient, namely
\[
 H+(2r-2)f\quad\hbox{on }\F_0,
 \qquad S+(3r-2)f\quad\hbox{on }\F_{2r}.
\]
Their pullbacks by $q$ are relatively ample line bundles restricting
to the canonical bundle on each smooth fiber. A relative projective
embedding, with its Fubini--Study form divided by the chosen tensor
power and a sufficiently large positive form added from the parameter
disk, gives a K\"ahler form whose fiber restrictions represent the
canonical class. Symplectic parallel transport makes the vanishing
spheres Lagrangian. Transport in the connected smooth branch locus
and Moser's theorem transfer them to any chosen member with any
canonical K\"ahler form, preserving the pullback lattice.
The equivalence with the stated orthogonal complement follows from
the projection formula and the unimodular pairing on $H_2(Y)$.
\end{proof}

\begin{proof}[Proof of the first part of Corollary~C]
It suffices to work on $X=\Xgen(r)$, since Theorem~B transfers
the assertion to $\Xsp(r)$. Identify homology and cohomology by
Poincar\'e duality, and write $K$ for the canonical class in this
identification. Let $\Phi:\Xsp(r)\to X$ be the symplectomorphism
constructed in Theorem~B, and put
\[
 F=[F_{\mathrm{gen}}],\qquad P=\Phi_*[F_{\mathrm{sp}}],
 \qquad D=\Phi_*[R],
\]
where $R$ is the ramification section on $\Xsp(r)$.
Intersection and canonical-class formulas on $\Xsp(r)$ give
\begin{equation}\label{eq:sphere-lattice}
 D^2=-r,\qquad D\cdot P=1,\qquad P^2=0,
 \qquad K=2D+(3r-2)P.
\end{equation}
We also use the fiber-class calculation of
\cite[Proposition~6.1]{smooth}:
\begin{equation}\label{eq:sphere-rim}
 P=F\pm[T],\qquad F\cdot[T]=[T]^2=K\cdot[T]=0,
\end{equation}
where $[T]$ is a primitive integral rim-torus class.

To check that this calculation applies to our symplectomorphism,
let $F'=\Sigma\times\{\theta_0\}$ in the gluing hypersurface after
surgery. Pushing $F'$ into $B_{r-1}$ and transporting it along a
path of regular values, we obtain a fiber in the interior of $A_2$,
away from the surgery neighborhoods and the region where the branch
curve is braided. The identifications of the underlying manifolds in
Lemma~\ref{lem:deform} can be chosen to be the identity near this
fiber, and the Moser isotopies act trivially on homology. Thus at
the branched-cover end we obtain the full preimage of a ruling
fiber. By \eqref{eq:higher-branch-classes}, $f$ is the unique
primitive class of square zero and area one on the ruled surface.
Its pullback is preserved as the branch curve varies by isotopy.
Thus $[F']$ is identified with $F$.

It remains to compute the image of the original fiber. In the
coordinate $\widehat s=s_B=s_A+\chi(x)$ of Section~\ref{sec:comparison},
the two maps of Proposition~\ref{prop:matching} agree at $u=0$ after
the Hamiltonian correction and are given by
\[
 (x,s,\theta_B)\longmapsto
 (x,s+\chi(x)+\epsilon\chi'(x),\theta_B-\chi(x)).
\]
After reparametrization, the image of the fiber is the graph of
$\theta_0-\chi(x)$ on the annulus about $c$ and of the constant
function $\theta_0$ everywhere else. Since $\chi$ varies from zero to one across
the annulus, this map to $S^1$ represents $\pm\PD_\Sigma[c]$.
By the K\"unneth formula the graph represents
$[F']\pm[c\times S^1]$, as claimed.
Primitivity is also the topological statement in
\cite[Proposition~6.1]{smooth}: a loop in $\Sigma$ meeting $c$
once gives a cylinder across the seam, and its two boundary loops
can be capped by integral chains in the two blocks, whose first
homology groups vanish. The resulting cycle pairs once with $T$.

Set
\[
 V_{\mathrm{sp}}=\langle D,P\rangle^\perp,
 \qquad V_{\mathrm{gen}}=\langle K,F\rangle^\perp
 \quad\subset H_2(X).
\]
These are precisely the two vanishing-cycle subgroups in
Lemma~\ref{lem:vanishing-span}, with the special one transported
by $\Phi$. Indeed the special pullback lattice is generated by
$2D,P$, and the general pullback lattice by $H,F$, where
$K=H+(2r-2)F$. Both subgroups are therefore generated by classes
of embedded Lagrangian spheres.

The surfaces are simply connected, so their integral second
homology is torsion-free and unimodular. The intersection matrix
of $D,P$ has determinant $-1$. Thus $\langle D,P\rangle$ splits
off as a unimodular summand, and $V_{\mathrm{sp}}$ is unimodular
as well. Equations~\eqref{eq:sphere-lattice} and
\eqref{eq:sphere-rim} imply that $[T]\in V_{\mathrm{sp}}$.
Since $[T]$ is primitive, there is $v\in V_{\mathrm{sp}}$ with
$[T]\cdot v=1$. As $P\cdot v=0$ and $P=F\pm[T]$, we have
$F\cdot v=\pm1$; change the sign of $v$ so that $F\cdot v=1$.

For every $z\in K^\perp$, the class
\[
 z-(F\cdot z)v
\]
pairs trivially with both $K$ and $F$, and hence belongs to
$V_{\mathrm{gen}}$. It follows that
\[
 K^\perp=V_{\mathrm{sp}}+V_{\mathrm{gen}}
\]
over $\mathbb Z$. Both summands are generated by Lagrangian sphere
classes. Conversely, every Lagrangian sphere pairs trivially with
$K$, since the symplectic form represents $K$.
\end{proof}

To prove the second part of Corollary~C, we consider the action on
homology of the Dehn twists about these same spheres. We first
show that the vanishing cycles on the special surface form a single
orbit consisting of all the classes of square $-2$ in $V_{\mathrm{sp}}$.
The key observation will be that every vanishing cycle on the general
surface has intersection number one with some class in this orbit.

Recall that a \emph{root} of an even lattice $L$ is a vector $\delta$
of square $-2$. A Lagrangian sphere has self-intersection $-2$, and
the Dehn twist about it acts on homology by the reflection in its
class $\delta$,
\[
 s_\delta(v)=v+(v\cdot\delta)\delta.
\]
We will use the following consequence of Ebeling's theorem on complete
vanishing lattices \cite{Ebeling} (see also
\cite[Definitions~18.1.2 and~18.1.4, Theorem~18.1.9]{PS}) and
Eichler's criterion \cite[Proposition~3.3(i)]{GHS}.

Suppose that a collection of roots spans $L$ over $\mathbb Z$, that
they all belong to a single orbit under the group generated by their
reflections, and that they include the vanishing cycles of a versal
deformation of the $E_{12}$ singularity $w^2=y^3+x^7$.
Then this group acts transitively on the primitive vectors of any
given square and divisibility one in $L$. Here the divisibility
$\operatorname{div}(v)$ of a nonzero vector $v$ is the positive
generator of the additive subgroup $v\cdot L\subset\mathbb Z$.

Indeed, the vanishing cycles of $E_{12}$ contain the configuration
of six roots required in Ebeling's theorem
(see \cite[p.~46, proof of Proposition~3]{Lonne}). These six roots span a copy
of $U\oplus U\oplus A_2(-1)$, where $U$ is the hyperbolic plane.
This sublattice is primitive since its determinant has absolute
value three. Thus, taking the whole orbit of our roots, we obtain
a complete vanishing lattice. This does not enlarge the reflection
group, since $s_{g\delta}=g s_\delta g^{-1}$ for any isometry $g$.
By Ebeling's theorem the reflection
group is the group of isometries preserving the orientation of
maximal positive subspaces and acting trivially on the discriminant
group $L^*/L$. Since $L$ contains two orthogonal hyperbolic planes,
Eichler's criterion asserts that the orbit of a primitive vector $v$
under this group is determined by its square and the class of
$v/\operatorname{div}(v)$ in $L^*/L$. The latter vanishes when
$\operatorname{div}(v)=1$.

\begin{proof}[Proof of the second part of Corollary~C]
We keep the notation of the proof of the first part. The lattice
$K^\perp$ is even since $K$ is characteristic. Our first step is to
verify that the algebraic vanishing cycles of $\Xsp(r)$, transported
to $X$ by $\Phi$, satisfy the hypotheses of the above criterion in
the lattice $V_{\mathrm{sp}}$.

As in Lemma~\ref{lem:vanishing-span}, we keep the exceptional section
$S$ fixed and vary the other component of the branch curve of the
double cover among the curves in $|5S+10rf|$ disjoint from $S$.
In the complement of $S$ in $\F_{2r}$, i.e., the total space of
$\mathcal O_{\PP^1}(2r)$, the equation of the moving component has
degree five in the fiber coordinate $y$. Since this component is
disjoint from $S$, we can normalize the leading coefficient to one,
giving the affine space of equations
\[
 y^5+a_1(x)y^4+\cdots+a_5(x)=0,\qquad \deg a_i\le 2ri.
\]
We allow all choices of paths from a fixed regular value to nodal
degenerations in this family. The resulting vanishing cycles span
$V_{\mathrm{sp}}$, since the family contains the pencil used in
Lemma~\ref{lem:vanishing-span}.

The discriminant is irreducible. Indeed, the condition that the
curve be singular at a given point off $S$ imposes three independent
affine linear conditions, so the incidence variety is an affine
bundle over $\F_{2r}\setminus S$. A general point of the discriminant
corresponds to a curve with a single ordinary node, as in the proof
of Lemma~\ref{lem:vanishing-span}. Thus the meridians about the nodal
locus are conjugate, and they generate the fundamental group of the
complement, since any loop bounds a disk in the parameter space which
can be made transverse to the discriminant and disjoint from the
remaining strata, of complex codimension at least two. By the Picard--Lefschetz formula the corresponding
reflections are therefore conjugate in the group they generate.
It follows that the vanishing cycles form a single orbit, since
each reflection exchanges the two signs of its root.

To obtain the $E_{12}$ singularity, take the branch curve
\[
 y^5+y^3+x^7+\lambda x^{10r}=0
\]
for generic $\lambda$. The double cover has the desired singularity
at the origin, by absorbing the units multiplying $y^3$ and $x^7$
into the coordinates. Differentiating shows that the curve is smooth
everywhere else in this chart, and over $x=\infty$ it meets the fiber in
the five distinct roots of $\eta^5+\lambda=0$, where $\eta=y/x^{2r}$.
The monomials $x^i y^j$ with $0\le i\le5$ and $0\le j\le1$ form a
basis of the local deformation algebra
$\mathbb C\{x,y\}/(x^6,y^2)$. All occur among the allowed variations
of the coefficients, so our family induces a versal deformation
and we obtain all the required local vanishing cycles.

We can now apply the above transitivity result to $V_{\mathrm{sp}}$.
Since this lattice is unimodular, every primitive vector has
divisibility one. In particular, every root of $V_{\mathrm{sp}}$
lies in the orbit of the special vanishing cycles.

We next bring in the vanishing cycles on $\Xgen(r)$. Put
\[
 t=P-F,\qquad u=2D-(r-2)P,\qquad d=K^2=8(r-1).
\]
Since $r$ is odd, \eqref{eq:sphere-lattice} gives the orthogonal
decomposition
\[
 K^\perp=V_{\mathrm{sp}}\oplus\mathbb Zu,\qquad u^2=-d.
\]
Recall that $t\in V_{\mathrm{sp}}$, so $F\cdot u=P\cdot u=2$.
Writing a vanishing cycle on the general surface as $\beta=v+nu$,
with $v\in V_{\mathrm{sp}}$, the conditions $F\cdot\beta=0$ and
$\beta^2=-2$ give
\[
 t\cdot v=2n,\qquad v^2=dn^2-2.
\]
In particular $v$ is primitive. Indeed, if a prime $p$ divides $v$
then $p$ divides $2n$ and $p^2$ divides $dn^2-2$, which is impossible
both for odd $p$ and for $p=2$.

Let $e_i,f_i$ be standard bases of two orthogonal hyperbolic planes
in $V_{\mathrm{sp}}$, with $e_i\cdot f_i=1$. By transitivity we
can carry $v$ to $e_1+(v^2/2)f_1$ by reflections in the special
vanishing cycles. The root $f_1+e_2-f_2$ pairs to one with this
vector. Pulling it back gives a root $\alpha\in V_{\mathrm{sp}}$
with $\alpha\cdot\beta=1$. Hence
\[
 s_\alpha s_\beta(\alpha)=\beta.
\]
Thus the two collections of vanishing cycles belong to a single
orbit under the group generated by their reflections.

By the first part of the proof these vanishing cycles span $K^\perp$
integrally, and they still include the $E_{12}$ configuration.
Thus the hypotheses of the criterion hold for $K^\perp$.

It remains to check that every root of $K^\perp$ has divisibility
one. Its divisibility is at most two, since it pairs to $-2$ with
itself. If a root $v+nu$ had divisibility two, then $v$ would have
even pairing with every element of $V_{\mathrm{sp}}$, since $u$ is
orthogonal to $V_{\mathrm{sp}}$. By unimodularity this would imply
$v\in 2V_{\mathrm{sp}}$, so $(v+nu)^2=v^2-dn^2$ would be divisible
by four, a contradiction.

Applying the criterion to vectors of square $-2$, we conclude that
every root of $K^\perp$ is the image of a fixed vanishing cycle
under a product of Dehn twists about Lagrangian spheres, and in
particular is itself represented by an embedded Lagrangian sphere.
\end{proof}

\medskip
\noindent\emph{Remark.}
It follows from this argument that the only classes in
$H^2(X;\mathbb Z)$ with finite orbit under symplectomorphisms are
the integer multiples of $K$.
Indeed, $K$ is fixed by symplectomorphisms and is primitive since
its pairings with $P$ and $D$ are $2$ and $r-2$. Given a class $v$ outside $\mathbb ZK$, choose a
root $\delta\in K^\perp$ with $v\cdot\delta\ne0$ by the first part
of Corollary~C. In the isotropic plane spanned by the classes
$e_1,e_2$ introduced in the preceding argument, we can find a
nonzero integral class $e$ such that $e\cdot\delta=0$. Then
$\delta+ne$ is a root for every integer $n$, and the reflections
\[
 s_{\delta+ne}(v)=v+\bigl(v\cdot(\delta+ne)\bigr)(\delta+ne)
\]
give infinitely many distinct classes in the orbit of $v$ by the
second part of Corollary~C.

In particular, for either double cover $\pi:X\to Y$ of
Lemma~\ref{lem:vanishing-span}, the plane $\pi^*H^2(Y;\mathbb Q)$
has infinite orbit, generalizing \cite[Corollary~D]{smooth}.
Indeed, its intersection with $K^\perp$ is a line whose primitive
integral generator has infinite orbit even up to sign.

\section{The canonical pencils on Horikawa surfaces}\label{sec:canonical-pencils}

We now give another proof of Theorem~A, using the description of the
canonical pencils of the two Horikawa surfaces with $K^2=16$ given
in \cite{Auroux}. As shown in \cite{Auroux}, one passes from the monodromy
factorization of one pencil to that of the other by conjugating
some of the factors by a single Dehn twist. We shall see that this partial conjugation can be achieved
by changing the choice of paths in the base of the pencil.

\subsection{The monodromy factorizations}\label{subsec:pencil-words}

A generic canonical pencil on either surface has fibers of genus~17,
sixteen base points and 196 critical points. Eight of the singular
fibers each contain two critical points. As in
\cite[Remark~2.7]{Auroux}, we separate their critical values by a
small perturbation of the pencil in the symplectic category. Thus the
two Dehn twists associated to each such fiber can be treated individually.

Recall that Theorem~D asserts that the two factorizations given in
\cite[Theorems~3.2 and~4.4]{Auroux} are Hurwitz equivalent in
$\mathrm{Map}_{17,16}$.
Here $\Xsp$ and $\Xgen$ are the surfaces denoted by $X_2$ and $X_1$
respectively in \cite{Auroux}, and $\mathrm{Map}_{17,16}$ is the mapping class group of a genus~17
surface with sixteen boundary components, with the boundary fixed
pointwise. The boundary circles are obtained by removing small disks
about the base points in a reference fiber. The product of the factors
is the product of the positive twists parallel to these circles.
Since the fibers are Poincar\'e dual to the canonical class, Theorem~D
implies Theorem~A by \cite[Corollary~2.5]{Auroux}, applied with $k=1$.

We recall the notation of \cite[Section~3.4]{Auroux}. The pencil on
$\Xsp$ is the pullback of a pencil of rational curves on $\F_6$.
Its reference fiber $\widetilde\Sigma$, with the base points deleted,
is a double cover of $\Sigma=\PP^1\setminus\{z_1,\ldots,z_8\}$,
branched at 36 points. The sixteen base points lie over the eight
punctures $z_i$. We arrange the branch points and punctures on the real
axis in the order
\[
 \alpha,\ \tilde\alpha_5,\ldots,\tilde\alpha_1,\quad
 (\tilde q_{i,1},\ldots,\tilde q_{i,5},z_i)_{1\le i\le6},
 \quad z_7,\ z_8.
\]
The point $\alpha$ comes from the intersection with the exceptional
section of $\F_6$.

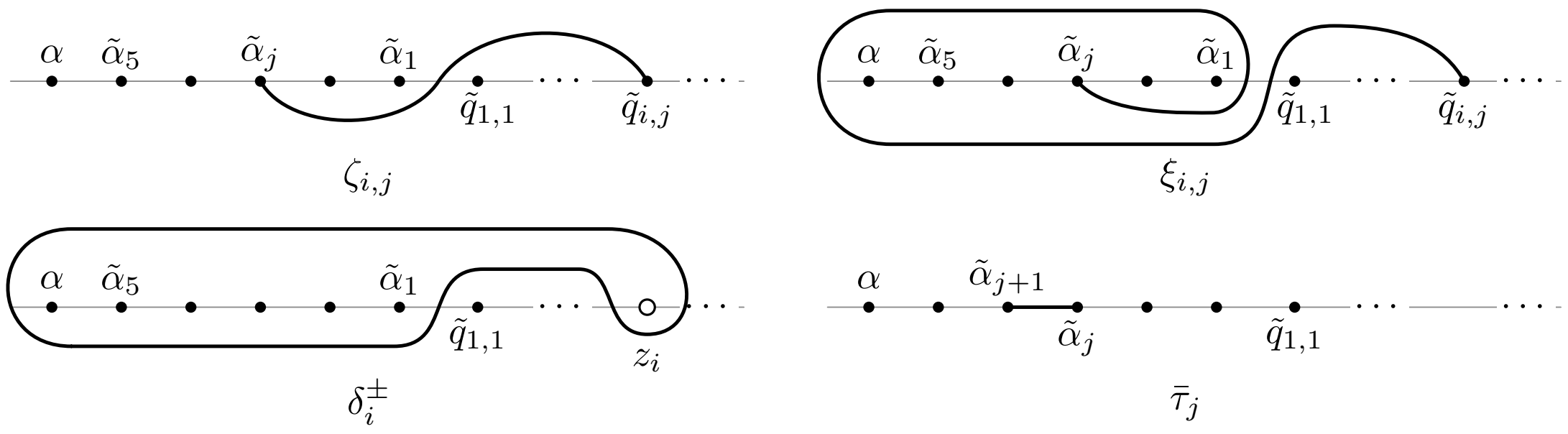
\begin{figure}[!b]
\centering
\begin{tikzpicture}[x=1cm,y=1cm,font=\small,line cap=round,line join=round,
  arcpath/.style={line width=.92pt}, axisline/.style={black!45,line width=.35pt},
  every node/.style={inner sep=1pt}]
\newcommand{\firstsix}{%
  \draw[axisline] (-.38,0)--(6.37,0);
  \foreach \x in {0,.64,1.28,1.92,2.56,3.20}
    \fill (\x,0) circle (1.45pt);
}
\newcommand{\qarcpoints}{%
  \firstsix
  \foreach \x in {3.92,5.48} \fill (\x,0) circle (1.45pt);
  \node[fill=white] at (4.70,0) {$\cdots$};
  \node[fill=white] at (6.05,0) {$\cdots$};
  \node at (0,.25) {$\alpha$};
  \node at (.64,.25) {$\tilde\alpha_5$};
  \node at (1.92,.25) {$\tilde\alpha_j$};
  \node at (3.20,.25) {$\tilde\alpha_1$};
  \node at (4.02,-.27) {$\tilde q_{1,1}$};
  \node at (5.48,-.27) {$\tilde q_{i,j}$};
}
\begin{scope}
  \qarcpoints
  \draw[arcpath] (1.92,0) .. controls (2.19,-.48) and (3.25,-.48) .. (3.56,0)
    .. controls (3.96,.59) and (5.15,.59) .. (5.48,0);
  \node at (2.92,-.88) {$\zeta_{i,j}$};
\end{scope}
\begin{scope}[xshift=7.52cm]
  \qarcpoints
  \draw[arcpath] (1.92,0)
    .. controls (2.18,-.32) and (2.96,-.29) .. (3.16,-.29)
    .. controls (3.60,-.29) and (3.65,.65) .. (3.02,.65)
    -- (.20,.65) .. controls (-.68,.65) and (-.68,-.58) .. (.20,-.58)
    -- (3.18,-.58) .. controls (3.96,-.58) and (3.39,.51) .. (4.28,.51)
    .. controls (4.95,.51) and (5.30,.32) .. (5.48,0);
  \node at (2.92,-.88) {$\xi_{i,j}$};
\end{scope}
\begin{scope}[yshift=-2.08cm]
  \firstsix
  \fill (3.92,0) circle (1.45pt);
  \node[fill=white] at (4.70,0) {$\cdots$};
  \draw[fill=white,line width=.6pt] (5.48,0) circle (2pt);
  \node[fill=white] at (6.05,0) {$\cdots$};
  \node at (0,.25) {$\alpha$};
  \node at (.64,.25) {$\tilde\alpha_5$};
  \node at (3.20,.25) {$\tilde\alpha_1$};
  \node at (3.92,-.27) {$\tilde q_{1,1}$};
  \node at (5.48,-.49) {$z_i$};
  \draw[arcpath] (.18,-.36)--(3.15,-.36)
    .. controls (3.70,-.36) and (3.42,.35) .. (3.97,.35)
    --(4.85,.35) .. controls (5.21,.35) and (5.06,-.25) .. (5.48,-.25)
    .. controls (6.06,-.25) and (5.95,.72) .. (5.12,.72)
    --(.18,.72) .. controls (-.60,.72) and (-.60,-.36) .. (.18,-.36);
  \node at (2.92,-.88) {$\delta_i^\pm$};
\end{scope}
\begin{scope}[xshift=7.52cm,yshift=-2.08cm]
  \firstsix
  \fill (3.92,0) circle (1.45pt);
  \node[fill=white] at (4.70,0) {$\cdots$};
  \node[fill=white] at (6.05,0) {$\cdots$};
  \node at (0,.25) {$\alpha$};
  \node at (1.28,.27) {$\tilde\alpha_{j+1}$};
  \node at (1.92,-.29) {$\tilde\alpha_j$};
  \node at (3.92,-.27) {$\tilde q_{1,1}$};
  \draw[arcpath] (1.28,0)--(1.92,0);
  \node at (2.92,-.88) {$\bar\tau_j$};
\end{scope}
\end{tikzpicture}
\caption{The vanishing cycles of the canonical pencil on $\Xsp$,
redrawn from \cite[Figure~8]{Auroux}. The arcs and the oval are drawn
in $\Sigma$. Solid dots indicate branch points and the open circle
indicates a puncture.}\label{fig:canonical-cycles}
\end{figure}

We denote by $\zeta_{i,j}$, $\xi_{i,j}$ and $\bar\tau_j$ the positive
Dehn twists about the lifts of the arcs in
Figure~\ref{fig:canonical-cycles}. The arc for $\zeta_{i,j}$ goes
from $\tilde\alpha_j$ to $\tilde q_{i,j}$, passing below the intervening
$\tilde\alpha$'s and then above all the points between
$\tilde\alpha_1$ and $\tilde q_{i,j}$. The arc for $\xi_{i,j}$ is obtained by applying a clockwise
full twist to the first six branch points. Thus, going from
$\tilde\alpha_j$ to $\tilde q_{i,j}$, the arc winds once
counterclockwise around the six points as it leaves the disk
containing them.
The oval surrounds these six branch points and $z_i$. Its inverse
image consists of two disjoint simple closed curves, and we denote
the twists about them by $\delta_i^+$ and $\delta_i^-$. These commute,
so we are free to choose the order of the two lifts.

As in \cite[Remark~3.3]{Auroux}, products are written from left to
right, i.e., $fg=g\circ f$. Thus if $t$ is the twist about a curve
$c$, then $hth^{-1}$ is the twist about $h^{-1}(c)$. We use a dot to
separate the successive terms of a factorization, and write
${}^hF$ for the factorization obtained from $F$ by conjugating each
of its terms by $h$.

For $1\le i\le 6$, set
\[
 B_i=\zeta_{i,1}\cdots\zeta_{i,5}\cdot
     \xi_{i,1}\cdots\xi_{i,5}\cdot
     \delta_i^+\cdot\delta_i^-\cdot
     (\bar\tau_1\cdot\bar\tau_2\cdot\bar\tau_3\cdot\bar\tau_4)^5.
\]
Let $\phi$ be the positive Dehn twist about the lift of the segment
joining $\alpha$ to $\tilde\alpha_5$. By
\cite[Theorems~3.2, 4.4 and~5.1]{Auroux}, the two monodromy
factorizations are
\begin{align*}
 W_{\mathrm{sp}} &=
 (B_1\cdot B_2)\cdot B_3\cdots B_6\cdot
 \delta_7^+\cdot\delta_7^-\cdot\delta_8^+\cdot\delta_8^-,\\
 W_{\mathrm{gen}} &=
 {}^\phi(B_1\cdot B_2)\cdot B_3\cdots B_6\cdot
 \delta_7^+\cdot\delta_7^-\cdot\delta_8^+\cdot\delta_8^-.
\end{align*}
Thus our goal is to conjugate $B_1\cdot B_2$ by $\phi$, leaving
the remaining factors unchanged. In fact, by
Figure~\ref{fig:canonical-cycles}, the only twists in $B_i$ which
are affected by conjugation by $\phi$ are $\zeta_{i,5}$, $\xi_{i,5}$
and $\bar\tau_4$. For $i=1,2$ their conjugates are denoted by
$\zeta'_{i,5}$, $\xi'_{i,5}$ and $\bar\tau'_4$ in
\cite[Theorem~4.4]{Auroux}.

It will be convenient to refer to the critical values of the pencil
on $\Xsp$ by the names of the corresponding factors in the above
factorization. The only ambiguity concerns the twists $\bar\tau_j$.
When necessary, we denote by $\bar\tau_j^{(i,k)}$ the $k$-th occurrence
of $\bar\tau_j$ in $B_i$ ($1\le k\le5$). For instance, the last four
critical values in $B_i$ are labelled
$\bar\tau_1^{(i,5)},\ldots,\bar\tau_4^{(i,5)}$.
These names refer to the original choice of paths. Thus, when we
change the path to $\delta_4^+$, say, the corresponding vanishing
cycle may change, but the name of the critical value stays the same.

\subsection{Hurwitz moves and partial conjugations}\label{subsec:partial-conjugations}

Choose a disk in the base of the pencil with no critical values on
its boundary. A distinguished system of paths in this disk consists
of embedded paths from a common base point on its boundary to the
critical values in its interior, disjoint except at their starting point.
Order the paths counterclockwise around the base point, so that the
product of the associated positive meridians is homotopic to the
positively oriented boundary of the disk.
Any two such systems are related by a sequence of exchanges of
adjacent paths, up to isotopy.
A half-twist exchanging two adjacent paths and its inverse act on
the corresponding factors by the two \emph{elementary Hurwitz~moves}
\[
 (a,b)\longmapsto (b,b^{-1}ab),\qquad
 (a,b)\longmapsto (aba^{-1},a).
\]
We write $F\sim F'$ if the two factorizations are related by a
sequence of such moves. These moves preserve the product of the
factors. They can be performed on any consecutive part of a
factorization, leaving the other factors unchanged.

For a factorization $F$, denote its product by $p(F)$. Suppose
that $F=U\cdot V$ is the concatenation of two factorizations.
Moving each factor of $U$ past all the factors of $V$, using
either kind of Hurwitz move throughout, gives
respectively
\begin{align}
 U\cdot V&\sim V\cdot{}^{p(V)^{-1}}U,\label{eq:exchange-left}\\
 U\cdot V&\sim{}^{p(U)}V\cdot U.\label{eq:exchange-right}
\end{align}
In \eqref{eq:exchange-left} we bring $V$ to the left unchanged
and conjugate $U$, whereas in \eqref{eq:exchange-right} we bring
$U$ to the right unchanged and conjugate $V$.
In particular, moving the first factor of $F$ to the end by
\eqref{eq:exchange-left} conjugates it by $p(F)^{-1}$. Repeating this until each factor
has been moved once realizes a full twist of the paths and gives
$F\sim{}^{p(F)^{-1}}F$.

The following observation will enable us to perform partial
conjugations. The argument is essentially that of
\cite[Lemma~6(a),(b)]{Stable}, except that we only require the
product of the factors to commute with one of them.

\begin{lemma}\label{lem:pencil-conjugation}
Suppose that $F$ is Hurwitz equivalent to a factorization in which
$h$ occurs as a factor, and that $h$ commutes with $p(F)$. Then
$F\sim{}^hF$.
\end{lemma}

\begin{proof}
Move $h$ to the front by \eqref{eq:exchange-left}, which leaves
the factor moving to the left unchanged. Thus $F\sim(h)\cdot V$.
Since $h$ commutes with $h\,p(V)$, it commutes with $p(V)$. Applying
\eqref{eq:exchange-right} twice gives
\[
 (h)\cdot V\sim {}^hV\cdot(h)\sim(h)\cdot{}^hV,
\]
where the last equivalence uses $p({}^hV)=p(V)$. This proves the
claim since simultaneous conjugation preserves Hurwitz equivalence.
\end{proof}

In geometric terms, suppose that a vanishing path in the disk gives
a vanishing cycle $c$ which is preserved up to isotopy by the
monodromy around the boundary of the disk. Complete this path to a
distinguished system of paths in the disk. The twist about $c$ now
occurs as a factor and commutes with the boundary monodromy.
Lemma~\ref{lem:pencil-conjugation} allows us to conjugate all the
factors in the disk by this twist, leaving the factors outside the
disk unchanged.

One can equally well conjugate the factors on the other side of
the circle. Indeed, write the entire factorization as $U\cdot V$,
where $V$ corresponds to the disk under consideration, and let $h$
be the twist about $c$. Since the product of all the factors is
central, applying Lemma~\ref{lem:pencil-conjugation} first to
$U\cdot V$ and then to $V$ gives
\[
 U\cdot V\sim {}^hU\cdot{}^hV\sim{}^hU\cdot V.
\]

For instance, take $U=B_1\cdot B_2$ and let $V$ consist of the
remaining factors of $W_{\mathrm{sp}}$. Comparing the products of
$W_{\mathrm{sp}}$ and $W_{\mathrm{gen}}$, we see that $\phi$ commutes
with $p(U)$, and hence also with $p(V)$. Thus, to prove Theorem~D
it would suffice to find a vanishing path giving rise to $\phi$
on either side of the circle separating $U$ from $V$. The fact
that $\phi$ belongs to the monodromy group of the whole pencil
\cite[Proposition~6.1]{Auroux} does not give us such a path.
In fact, $\phi$ belongs to neither of the monodromy groups generated
by the factors of $U$ and $V$ separately.

To see this, fix $k\in\{1,\ldots,8\}$ and consider the class in
$H^1(\Sigma\setminus\{\alpha\};\mathbb Z/2)$ which takes the value
one on the meridians of $\alpha$ and the seven punctures $z_i$ with
$i\ne k$, and zero on the meridian of $z_k$. Its pullback extends
over the ramification point above $\alpha$, since a small circle
about this point projects twice around $\alpha$. The resulting class on
$\widetilde\Sigma$ evaluates to one on the lift of
$[\alpha,\tilde\alpha_5]$ and to zero on the lifts of all the arcs
in Figure~\ref{fig:canonical-cycles}. Indeed, the lift of an arc
is isotopic to either lift of the boundary of a small neighborhood
of the arc. Moreover, the oval for $\delta_i^\pm$ encloses $\alpha$
and $z_i$, so the class vanishes on both lifts unless $i=k$.
Thus all the factors of $W_{\mathrm{sp}}$ except $\delta_k^\pm$
preserve this class. The twist $\phi$ changes its value on the
vanishing cycle of $\bar\tau_4$, since this cycle meets the lift
of $[\alpha,\tilde\alpha_5]$ once. Taking $k=3$ for $U$ and $k=1$ for $V$ proves
the assertion.

We shall instead realize the desired partial conjugation in several
steps, using different choices of the separating circle.

\subsection{Two vanishing cycles of the canonical pencil on \texorpdfstring{$\Xsp$}{Xsp}}\label{subsec:two-paths}

We now construct two vanishing cycles which we will use to perform
partial conjugations. We explain first how the genus-two
fibration suggests which curves to look for. Recall that a generic member
of the pencil on $\F_6$ is a section of the ruling. Thus the restriction
of the genus-two fibration to a fiber of the canonical pencil is precisely
the double covering $\widetilde\Sigma\to\Sigma$ of
Section~\ref{subsec:pencil-words}, upon deleting the base points.
In particular, each lift of a simple closed curve enclosing an even
number of branch points projects one-to-one onto the curve.

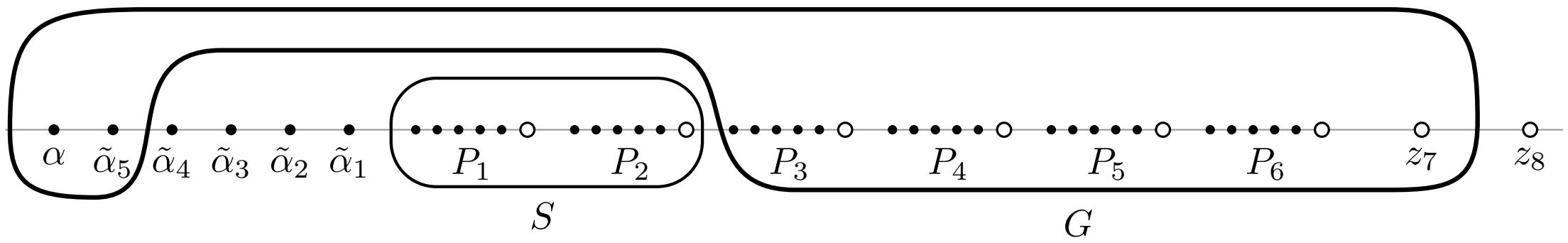
\begin{figure}[htb]
\centering
\begin{tikzpicture}[x=1cm,y=1cm,font=\small,line cap=round,line join=round]
\draw[black!40,thin] (-.45,0)--(14.05,0);
\draw[thick,rounded corners=12pt] (3.14,-.53) rectangle (6.04,.48);
\draw[very thick] (-.41,0) .. controls (-.41,.95) and (-.20,1.12) .. (.85,1.12)
 -- (12.44,1.12) .. controls (13.16,1.12) and (13.26,.86) .. (13.26,.08)
 .. controls (13.26,-.48) and (13.03,-.56) .. (12.45,-.56)
 -- (6.90,-.56) .. controls (5.86,-.56) and (6.47,.74) .. (5.62,.74)
 -- (1.56,.74) .. controls (.50,.74) and (1.21,-.63) .. (.38,-.63)
 .. controls (-.25,-.63) and (-.41,-.49) .. cycle;
\foreach \n in {0,...,5}{
 \fill (.55*\n,0) circle (1.45pt);}
\node[below=1pt] at (0,0) {$\alpha$};
\foreach \j [count=\n] in {5,4,3,2,1}
 \node[below=1pt] at (.55*\n,0) {$\tilde\alpha_{\j}$};
\foreach \i in {1,...,6}{
 \begin{scope}[shift={({3.37+1.48*(\i-1)},0)}]
 \foreach \j in {0,...,4} \fill (.20*\j,0) circle (1.24pt);
 \draw[fill=white,semithick] (1.04,0) circle (1.85pt);
 \node[below=1pt] at (.52,0) {$P_\i$};
 \end{scope}}
\foreach \x/\i in {12.74/7,13.75/8}{
 \draw[fill=white,semithick] (\x,0) circle (1.85pt);
 \node[below=1pt] at (\x,0) {$z_\i$};}
\node at (4.55,-.80) {$S$};
\node at (9.54,-.87) {$G$};
\end{tikzpicture}
\caption{The projections of $S$ and $G$ to $\Sigma$. Each $P_i$ consists of five branch points and a puncture.}\label{fig:sg}
\end{figure}

Group together the points
$P_i=\{\tilde q_{i,1},\ldots,\tilde q_{i,5},z_i\}$.
For the analogue of the section disk, we take a circle enclosing
$P_1$ and $P_2$. For the analogue of the diagonal disk of
Section~\ref{sec:pants} we start with a circle enclosing
$P_3,\ldots,P_6$. The desired motion in the genus-two fiber is along
the curve $c$, the lift of an arc joining the branch point at infinity
$\alpha$ to one of the five finite branch points. We choose
$\tilde\alpha_5$ in view of the conjugating twist $\phi$.
This suggests joining our circle to a small circle enclosing $\alpha$
and $\tilde\alpha_5$ by a band passing above the intervening points,
as in Figure~\ref{fig:sg}. We do not claim that there is an
identification of the resulting thimbles with the Lagrangian disks
constructed earlier, and our argument does not rely on any such
identification.

We include one more puncture, say $z_7$, in the larger contour.
It then encloses 22 branch points (including $\alpha$) and five
punctures, whereas the smaller contour encloses ten branch points
and two punctures. In both cases the calculations in
\cite[Section~6, following Lemma~6.5]{Auroux} show that the Dehn twists
about both lifts belong to the monodromy group of the pencil.
This suggests looking for vanishing paths realizing these curves.

To distinguish the two lifts of each contour, choose a base point
above the real axis in $\Sigma$ and label its two preimages $+$ and
$-$. Use paths in the upper half-plane to approach each contour
from above. We use the same convention for $\delta_i^\pm$ in
Figure~\ref{fig:canonical-cycles}.

\begin{proposition}\label{prop:two-paths}
Let $S$ be the $-$ lift of the smaller contour in Figure~\ref{fig:sg},
and $G$ the $+$ lift of the larger one. Then $S$ and $G$ are the vanishing
cycles of embedded paths contained in the disks corresponding to
$B_1\cdot B_2$ and
$B_3\cdot B_4\cdot B_5\cdot B_6\cdot\delta_7^+\cdot\delta_7^-$,
respectively.
\end{proposition}

\begin{proof}
We give explicit paths, with a common starting point and otherwise
disjoint. The corresponding thimbles are therefore embedded Lagrangian
disks with disjoint interiors. As usual, vanishing cycles are specified up to isotopy in
the complement of the base points. At any stage of the construction we may
set aside any paths in the distinguished system that we no longer
need. Indeed, by \eqref{eq:exchange-left} we can move their factors to the end
without changing the other paths, and continue in a smaller disk.

\smallskip
\noindent\textit{The path for $S$.}
For $i=1,2$ let $Z_i=\zeta_{i,1}\cdots\zeta_{i,5}$.
Keep just $Z_1,\delta_1^+,Z_2,\delta_2^-$, in this order. Move
each $\delta$ to the left of the corresponding $Z_i$ by
\eqref{eq:exchange-right}, and set aside both $Z_i$.
The two remaining twists are
\[
 l=Z_1\delta_1^+Z_1^{-1},\qquad r=Z_2\delta_2^-Z_2^{-1}.
\]
The path we want goes once counterclockwise around $\delta_1^+$
and then to $\delta_2^-$. In other words, we replace $(l,r)$ by
$(lrl^{-1},l)$.

To see the effect in the fiber, start with the oval for $\delta_i^\pm$.
Transporting it by $Z_i^{-1}$ replaces $\tilde\alpha_j$ by
$\tilde q_{i,j}$ successively for $j=5,4,3,2,1$. We obtain the oval
enclosing $\alpha$ and $P_i$, passing above the intervening points.
The two ovals can be drawn to meet twice, bounding a lens containing just
$\alpha$. Thus either lift of one meets each lift of the other once.
The inverse twist about the first chosen lift takes the second to $S$.

\hypertarget{free-loop-notation}{Before explaining the last assertion,} we set forth some notations and
conventions for describing free loops in $\widetilde\Sigma$.
We represent a loop by its initial sheet and a word in the positive
meridians of the branch points and punctures
in $\Sigma$, based as above. We use the same notation for a point
and its meridian, and for $P_i$ and the product of its six meridians
in order from left to right. A branch point meridian changes sheets and its square lifts to a
contractible loop. A puncture meridian preserves sheets and we keep
track of its sign. Cyclically permuting a word requires changing the
initial sheet whenever we pass a branch point meridian.

With these notations, the curves of $l$ and $r$ are represented by
$(\alpha P_1)_+$ and $(\alpha P_2)_-$.
An inverse twist inserts the inverse of the boundary word on
entering the oval on the chosen sheet, and the boundary word on
leaving it on that sheet. The meridian $\alpha$ in the second word
enters on the $-$ sheet and leaves on the $+$ sheet. Thus
\[
 (\alpha P_2)_-\ \longmapsto (\alpha\, (\alpha P_1)\,P_2)_-=(P_1P_2)_-,
\]
as claimed. The same operation on the two ovals is described
geometrically in \cite[Lemma~6.5 and Figure~10]{Auroux}.

Observe that the last step of this construction can be carried out
whenever the two twists $l,r$ occur in this order among the factors
of the monodromy, since we can bring them to the front unchanged by
\eqref{eq:exchange-left}. We will use this observation in
Section~\ref{sec:hurwitz} with a different choice of distinguished paths.

\smallskip
\noindent\textit{The path for $G$.}
The principle is the same, except that we now approach the critical
value $\delta_4^+$ by going around several groups of critical values,
alternately from the left and from the right. Figure~\ref{fig:sg-paths}
shows the two paths in the base of the pencil.

\begin{figure}[htb]
\centering
\begin{tikzpicture}[font=\small, line join=round,line cap=round]
\begin{scope}[shift={(0,0)}]
\foreach \x/\t in {0/l,1.48/r}{
 \draw[densely dashed,black!60] (\x,0)--(\x,-1.02);
 \fill (\x,0) circle (1.7pt);
 \node at (\x,-1.27) {$\t$};}
\draw[very thick,rounded corners=8pt] (1.92,1.66)--(-.59,1.66)--(-.59,-.54)--(.65,-.54)--(.65,.71)--(1.48,.71)--(1.48,0);
\draw[very thick,->] (1.56,1.66)--(.21,1.66);
\draw[very thick,->] (-.27,-.54)--(.30,-.54);
\draw[fill=white] (1.92,1.66) circle (2pt);
\node at (.73,2.36) {$S$};
\end{scope}
\begin{scope}[shift={(3.70,0)},x=1.15cm,y=1cm]
\foreach \x/\t/\n in {0/L_1/3,1/L_2/19,2/L_3/1,3/L_4/4,4/\delta_4^+/1,5/R_4/5,6/R_3/1,7/R_2/6,8/R_1/10}{
 \node at (\x,-1.27) {$\t$};
 \ifnum\n>1
   \draw[thin] (\x,0) ellipse (.29 and .15);
   \node[font=\scriptsize] at (\x,0) {\n};
   \draw[densely dashed,black!60] (\x,-.15)--(\x,-1.02);
 \else
   \draw[densely dashed,black!60] (\x,0)--(\x,-1.02);
   \fill (\x,0) circle (1.7pt);
 \fi}
\draw[very thick,rounded corners=3pt]
(8.68,3.41)--(-.63,3.41)--(-.63,-.61)--(.42,-.61)--(.42,3.03)
--(8.62,3.03)--(8.62,-.61)--(7.58,-.61)--(7.58,2.65)
--(.58,2.65)--(.58,-.61)--(1.42,-.61)--(1.42,2.27)
--(7.42,2.27)--(7.42,-.61)--(6.58,-.61)--(6.58,1.89)
--(1.58,1.89)--(1.58,-.61)--(2.42,-.61)--(2.42,1.51)
--(6.42,1.51)--(6.42,-.61)--(5.58,-.61)--(5.58,1.13)
--(2.58,1.13)--(2.58,-.61)--(3.42,-.61)--(3.42,.75)
--(5.42,.75)--(5.42,-.61)--(4,-.61)--(4,0);
\foreach \y/\d in {3.41/-1,3.03/1,2.65/-1,2.27/1,1.89/-1,1.51/1,1.13/-1,.75/1}
 \draw[very thick,->] (3.97,\y)--++(.37*\d,0);
\draw[fill=white] (8.68,3.41) circle (2pt);
\node at (4,3.8) {$G$};
\end{scope}
\end{tikzpicture}
\caption{Vanishing paths for $S$ and $G$, drawn in their respective
disks. Each starts at the open circle. A numbered oval groups together
the indicated number of consecutive critical values. Crossing a dashed
cut from left to right gives a positive meridian around the group.}
\label{fig:sg-paths}
\end{figure}
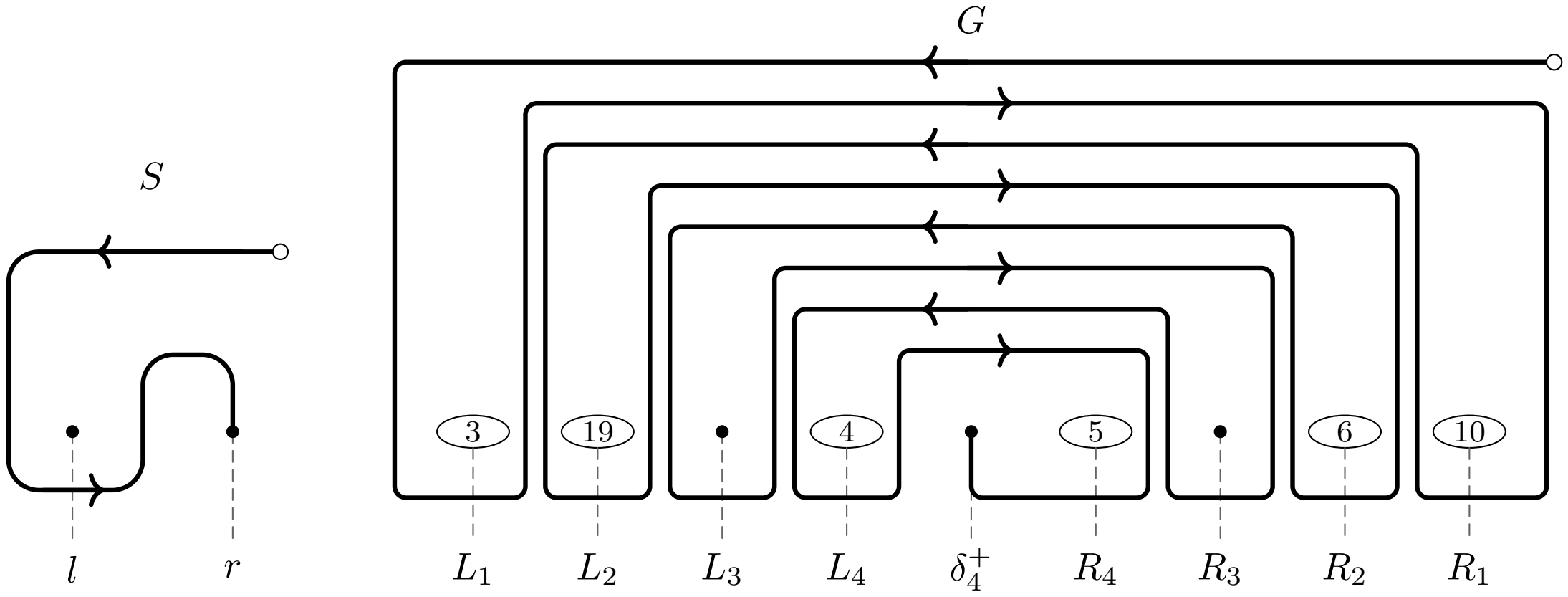

More precisely, we shall modify the distinguished system of paths
by Hurwitz moves and set aside some of the paths so that the
remaining part of the monodromy factorization takes the form
\[
 L_1\cdot L_2\cdot L_3\cdot L_4\cdot(\delta_4^+)\cdot
 R_4\cdot R_3\cdot R_2\cdot R_1,
\]
where $L_i$ and $R_i$ are ordered collections of Dehn twists
which we describe below. We also write $L_i$ and $R_i$ for their
respective products. The path for $G$ in Figure~\ref{fig:sg-paths} goes
counterclockwise around the critical values corresponding to $L_1$,
then clockwise around those corresponding to $R_1$, and so on.
The monodromy along these successive detours is
\begin{equation}\label{eq:g-detours}
 L_1 R_1^{-1} L_2 R_2^{-1} L_3 R_3^{-1} L_4 R_4^{-1}.
\end{equation}
Thus the Dehn twist associated to this path is the conjugate of
$\delta_4^+$ by \eqref{eq:g-detours}.

\smallskip
\noindent\textit{Choice of the distinguished paths.}
We chose the groups $L_i,R_i$ by working backwards from $G$. Write $a_j=\tilde\alpha_j$ and
$Q_{ij}=\tilde q_{i,j}$ for the corresponding meridians, and set
\[
 T=a_4a_3a_2a_1,\qquad A=a_5T,\qquad F=\alpha A,\qquad
 P_i=Q_{i1}\cdots Q_{i5}z_i .
\]
Then $G$ is represented by $(\alpha a_5 P_3P_4P_5P_6 z_7)_+$.
As we follow the path towards $\delta_4^+$, we wish to peel off
the points of $P_3P_4P_5P_6$ alternately from the two ends, leaving
a single consecutive subword at each turn. The first two pairs of
turns will remove $P_3$ and $P_6$, and the last two will reduce
$P_4P_5$ to $z_4$. To use the same calculation twice on the right,
we arrange for $z_6$ and $z_5$ to be followed by the same word
$z_7\alpha T$ when we come to remove them.

All the exchanges take place within
$B_3\cdots B_6\cdot\delta_7^+\cdot\delta_7^-$.
In the lists below we use the names of the critical values to
keep track of the paths. The twists themselves are conjugated
as prescribed by \eqref{eq:exchange-left} and \eqref{eq:exchange-right}.
We abbreviate the chain
$\bar\tau_1\cdot\bar\tau_2\cdot\bar\tau_3\cdot\bar\tau_4$
to $1234$, and similarly for other sequences of these twists.

First bring $\delta_7^+,\delta_7^-$ to the left of $B_5\cdot B_6$
by \eqref{eq:exchange-left}, and set aside $\delta_7^-$.
We will need six copies of $1234$ in $B_5$. To this end, transfer
the first copy in $B_6$ to the end of $B_5$, moving it to the left
across the first twelve factors of $B_6$ by \eqref{eq:exchange-right}.

This last exchange leaves the four twists unchanged. Indeed, the
product of the twelve factors commutes with each $\bar\tau_j$.
Consider the segments
$[\tilde\alpha_{j+1},\tilde\alpha_j]$ and
$[\tilde q_{6,j},\tilde q_{6,j+1}]$ in
Figure~\ref{fig:canonical-cycles}. The product of the five
$\zeta_{6,k}$ exchanges their lifts. To see this, observe that
only the arcs for $k=j,j+1$ meet either segment. Putting
$u=a_{j-1}\cdots a_1$ (empty for $j=1$) and $v=a_{j+1}a_j u$,
we find that $\zeta_{6,j}\zeta_{6,j+1}$ takes
\[
 a_{j+1}a_j\longmapsto v\,Q_{6j}Q_{6,j+1}\,v^{-1},
 \qquad Q_{6j}Q_{6,j+1}\longmapsto u^{-1}a_{j+1}a_j u .
\]
This gives the assertion since either lift of a small oval about
a segment is isotopic to the lift of the segment. The full twist
about the first six branch points preserves both segments, so the
product of the five $\xi_{6,k}$ also exchanges their lifts. Thus the ten twists together preserve the
curve of $\bar\tau_j$, as do $\delta_6^\pm$. The initial exchange
with $\delta_7^\pm$ does not affect this argument, since both of
these twists commute with $\bar\tau_j$.

In each block, interleave the $\zeta$'s and $\xi$'s by bringing
$\xi_{i,j}$ to the left just after $\zeta_{i,j}$ by
\eqref{eq:exchange-right}, in order of increasing $j$. For example,
the twist at $\xi_{3,4}$ is now $\zeta_{3,5}\xi_{3,4}\zeta_{3,5}^{-1}$.
In each block retain only the $\zeta$'s, $\xi$'s and $\delta$
listed in \eqref{eq:g-choices}, followed by the indicated number
of copies of $1234$. Write $E_i$ for the list in the $\xi$ column.
\begin{equation}\label{eq:g-choices}
\renewcommand{\arraystretch}{1.13}
\begin{array}{c|ccc|c|c}
 i&\zeta&\xi&\delta&\text{copies of }1234&\text{retain afterwards}\\ \hline
 3&\zeta_{3,1},\zeta_{3,2},\zeta_{3,3}&\xi_{3,4},\xi_{3,5}&\delta_3^-&5&(1234)^4\\
 4&\zeta_{4,1}&\xi_{4,2},\ldots,\xi_{4,5}&\delta_4^+&5&4321\\
 5&\zeta_{5,1}&\xi_{5,2},\ldots,\xi_{5,5}&\delta_5^-&6&43221\\
 6&\zeta_{6,1}&\xi_{6,2},\ldots,\xi_{6,5}&\delta_6^+&4&1234
\end{array}
\end{equation}
In each row move the first available copy of $1234$ to the left
across $E_i$ and the indicated $\delta$ by \eqref{eq:exchange-left},
then set it aside. This changes the twists at $E_i$ and leaves the
$\delta$ unchanged. From the remaining copies of $1234$ keep only the paths
listed in the last column. In the third and sixth blocks we take
whole copies of $1234$, starting with the first that remains. In the fourth
and fifth blocks we take one twist from each successive copy of $1234$.
For instance, $43221$ in the fifth block means
\[
 \bar\tau_4^{(5,2)},\quad \bar\tau_3^{(5,3)},\quad
 \bar\tau_2^{(5,4)},\quad \bar\tau_2^{(5,5)},\quad
 \bar\tau_1^{(6,1)}.
\]
In the sixth block we may also reserve the path to
$\bar\tau_4^{(6,4)}$ at the far right for use in Section~\ref{subsec:matching-path}.

Finally, using \eqref{eq:exchange-right}, move $\delta_7^+$ to the
right as far as the gap between $\zeta_{6,1}$ and $E_6$. Then,
again using \eqref{eq:exchange-right}, move $4321$ from the fourth
block to the right across $\zeta_{5,1}$ alone and set it aside.
The paths are now in the order shown in Figure~\ref{fig:sg-paths}.
We list the groups on either side of $\delta_4^+$ in the order
in which they occur in the factorization, reading down each column.
\begin{equation}\label{eq:g-turns}
\begin{array}{c@{\quad}l@{\qquad}c@{\quad}l}
 L_1:& \zeta_{3,1},\zeta_{3,2},\zeta_{3,3}
      &R_4:&\zeta_{5,1},E_5\\
 L_2:& E_3,\delta_3^-,(1234)^4 &R_3:&\delta_5^-\\
 L_3:& \zeta_{4,1} &R_2:&43221,\zeta_{6,1}\\
 L_4:& E_4 &R_1:&\delta_7^+,E_6,\delta_6^+,1234 .
\end{array}
\end{equation}

\smallskip
\noindent\textit{Verification of the vanishing cycle.}
To follow $G$ along the path \eqref{eq:g-detours}, we read the
left column of \eqref{eq:g-turns} from the top and the right column
from the bottom, applying $L_1,R_1^{-1},L_2,R_2^{-1},\ldots$ in turn.
The table below gives the successive images of $G$. We write $[x,y]$ for the consecutive subword
of $P_3P_4P_5P_6$ from $x$ through $y$. The second and third columns
together give the word, starting on the sheet indicated in the
last column. We include two intermediate steps in $R_1^{-1}$ and
$R_2^{-1}$ to explain the choices in \eqref{eq:g-choices}.
\[
\renewcommand{\arraystretch}{1.12}
\begin{array}{c@{\qquad}l@{\quad}l@{\qquad}c}
\text{After}&\text{Remaining subword}&\text{Followed by}&\text{Sheet}\\ \hline
 L_1 &[Q_{34},z_6]&z_7\alpha a_5a_3a_2a_1&-\\
 (1234)^{-1}\text{ in }R_1^{-1}&[Q_{34},z_6]&z_7\alpha T&-\\
 R_1^{-1}&[Q_{34},Q_{61}]&A^{-1}\alpha A&-\\
 L_2 &[Q_{41},Q_{61}]&a_1a_2a_3&-\\
 \zeta_{6,1}^{-1}\text{ in }R_2^{-1}&[Q_{41},z_5]&z_7 F a_2a_3&-\\
 R_2^{-1}&[Q_{41},z_5]&z_7\alpha a_4a_3a_2&-\\
 L_3 &[Q_{42},z_5]&z_7\alpha T&+\\
 R_3^{-1}&[Q_{42},Q_{55}]&z_7 A^{-1} T&+\\
 L_4 &[z_4,Q_{55}]&z_7 T^{-1}\alpha T F&+\\
 R_4^{-1}&z_4& F&+
\end{array}
\]

For example, $L_1$ replaces $Q_{31}Q_{32}Q_{33}$ by $a_3a_2a_1$.
Moving $\alpha a_5a_3a_2a_1$ to the end of the word changes the
initial sheet from $+$ to $-$. We then read $R_1$ from right to
left, applying the inverse twists. The inverse chain replaces
$a_5a_3a_2a_1$ by $T$. The inverse twist at $\delta_6^+$ takes
$z_6 z_7\alpha T$ to $z_7 A^{-1}T$, and the four inverse twists
at $E_6$ remove $Q_{65},\ldots,Q_{62}$ in turn, leaving $z_7 A$
after $Q_{61}$. Finally $(\delta_7^+)^{-1}$ replaces $z_7 A$ by
$A^{-1}\alpha A$.

We can now explain the choice of $43221$ in $R_2$.
After the inverse twist at $\zeta_{6,1}$ we want to change
$F a_2a_3$ into $\alpha a_4a_3a_2$, since $L_3$ will supply the
missing $a_1$. Two inverse copies of $4321$ achieve this.
Writing just $j$ above an arrow for $\bar\tau_j^{-1}$, in the order
in which the twists are applied, we have
\[
 F a_2a_3 \xrightarrow{1\,2}\alpha a_5a_4a_3
 \xrightarrow{3\,4\,1}\alpha a_5a_4a_3
 \xrightarrow{2\,3\,4}\alpha a_4a_3a_2 .
\]
Omitting the three twists which fix the intermediate word and
reversing the order gives $43221$. After $L_3$ we can thus repeat
the calculation for $\delta_6^+$, this time with $\delta_5^-$.
The initial sheet has changed, which accounts for the choice of
the other lift.

The last turn explains why we moved $4321$ across $\zeta_{5,1}$.
Applying the four inverse twists at $E_5$ to the image of $G$
under the first seven turns leaves
\[
 \big(z_4\,\underline{Q_{51}z_7\alpha T}\,F\big)_+ .
\]
Immediately before the exchange the vanishing cycle at
$\zeta_{5,1}$ was $(Q_{51}z_7\alpha a_5a_4a_3a_2)_+$, up to
orientation. Applying the inverse of $4321$ replaces
$a_5a_4a_3a_2$ by $T$, giving precisely the underlined loop.
The last inverse twist removes this loop, leaving
$(z_4 F)_+$. This is the vanishing cycle of $\delta_4^+$, since
moving $z_4$ to the end of the word does not change sheets.

We recall how to check the substitutions used in the table. A positive
half-twist on two consecutive branch points with meridians $x,y$
takes $(x,y)$ to $(xyx^{-1},x)$. To use this rule for $\zeta_{i,j}$,
move $a_j$ to the end of the first six meridians, replacing it by
$u^{-1}a_ju$, where $u=a_{j-1}\cdots a_1$. Move $Q_{ij}$ just after
it, replacing each intervening meridian $v$ by $Q_{ij}^{-1}vQ_{ij}$.
These changes of generators follow the two parts of the arc in
Figure~\ref{fig:canonical-cycles}. Apply the half-twist in this
basis and return to the original generators. For $\xi_{i,j}$ first
replace each of the first six meridians $x$ by $FxF^{-1}$, apply the
rule for $\zeta_{i,j}$, then undo the substitution. For
$\delta_i^\pm$ bring $z_i$ just after the first six meridians by
the same change of generators as for $Q_{ij}$. Each time a path
enters the oval on the specified sheet insert $Fz_i$, and each time
it leaves on that sheet insert $(Fz_i)^{-1}$. Then return to the
original generators. These rules apply to the original factors.
The exchanges \eqref{eq:exchange-left} and \eqref{eq:exchange-right}
tell us which conjugates
to use along the path.
\end{proof}

\subsection{Digression: a matching path and a vanishing cycle}\label{subsec:matching-path}

The vanishing cycle $G$ we have just constructed can be used to
produce an explicit matching sphere in $\Xgen$,
answering \cite[Question~8.2]{Auroux}. For $\Xsp$ the same construction
strengthens \cite[Proposition~6.1]{Auroux} by exhibiting $\phi$ as
a factor after Hurwitz moves. This subsection is not needed for the
proof of Theorem~D and may be skipped, as these results can also be
obtained as consequences of Theorem~D.

\begin{proposition}\label{prop:matching-path}
In the canonical pencil of $\Xgen$ there is a matching path joining
the critical values labelled $\delta_8^+$ and $\delta_4^+$. The
associated Lagrangian sphere has intersection number $\pm1$ with
a fiber of the genus-two fibration, so its class lies outside the
span of the algebraic vanishing cycles.

In the canonical pencil of $\Xsp$ there is an embedded vanishing
path to $\delta_8^+$ whose vanishing cycle is the lift $c$ of the
segment joining $\alpha$ to $\tilde\alpha_5$.
\end{proposition}

\begin{proof}
Put $b=\bar\tau_4$ and $L=b(G)$. In the construction of $G$ in
Section~\ref{subsec:two-paths} we reserved a path to
$\bar\tau_4^{(6,4)}$ immediately after the path to $\delta_4^+$.
Exchange these two paths by \eqref{eq:exchange-left}, then set
aside the path to $\bar\tau_4^{(6,4)}$. The vanishing cycle at
$\delta_4^+$ is now $L$ in both pencils. This construction of $L$
from $G$ takes place in the disk corresponding to
$B_3\cdots B_6\cdot\delta_7^+\cdot\delta_7^-$.

Working entirely in the complementary disk, corresponding in cyclic
order to $\delta_8^+\cdot\delta_8^-\cdot B_1\cdot B_2$, we shall
arrange that the path to $\delta_8^+$ gives $L$ in $\Xgen$ and
$\phi(L)$ in $\Xsp$. Set aside $\delta_8^-$, leaving $\delta_8^+$ followed by $B_1\cdot B_2$.

Transfer the first four copies of $1234$ in $B_2$ to the end
of $B_1$ by \eqref{eq:exchange-right} across the first twelve
factors of $B_2$. As in Section~\ref{subsec:two-paths}, this
leaves the chain unchanged. Of the nine consecutive copies
retain the first seven, the first twist of the eighth and the whole
of the ninth. Thus, besides $\delta_8^+$, we keep just
\[
 \zeta_{1,1},\ldots,\zeta_{1,5},\quad \xi_{1,4},\quad\delta_1^-,\quad
 (1234)^7\,1\,1234,\quad \zeta_{2,1},\ldots,\zeta_{2,5},\quad
 \xi_{2,1},\ldots,\xi_{2,5},\quad\delta_2^+ .
\]
These are the actual factors for $\Xsp$. For $\Xgen$ they are
conjugated by $\phi$ as in Section~\ref{subsec:pencil-words}.
We use the labels of $\Xsp$ for both pencils.

Using \eqref{eq:exchange-right} for both exchanges, move
$Z_2=(\zeta_{2,1},\ldots,\zeta_{2,5})$ to the right across the five
$\xi$'s, set aside $\zeta_{2,5}$, then move the other four $\zeta$'s
past $\delta_2^+$ and set them aside. Again using
\eqref{eq:exchange-right}, move $\delta_1^-$ and then $\zeta_{1,4}$
to the right past all the factors following them, setting each aside
in turn. Move $\delta_8^+$ past the remaining
44 factors by \eqref{eq:exchange-left}.

Let $h$ be the product of these 44 factors in $\Xsp$. By
\eqref{eq:exchange-left} the new vanishing cycle is the image
under $h$ of $(z_8 F)_+$. The point of the construction is that,
writing $P=P_1P_2$ and $Y=P_3\cdots P_6$, we have
\[
 z_8F=(z_8FP)P^{-1}=(Yz_7)^{-1}P^{-1}.
\]
Each of the 44 factors belongs to the subgroup generated by the
factors of $B_1\cdot B_2$, all of which fix $Yz_7$. Thus to compute
$h((z_8F)_+)$ it suffices to apply the 44 factors successively to the
\emph{based} loop $P$ starting on the $+$ sheet.
For example, $Z_1$ takes $Q_{11}\cdots Q_{15}$ to $A$ and fixes
$z_1P_2$. The table gives the successive images of $P$ after expanding
the conjugations in $h$, using the conventions of
Section~\ref{subsec:two-paths}.
\[
\renewcommand{\arraystretch}{1.12}
\begin{array}{l|l}
 \text{Successive subwords of }h
   &\text{Image of $P$ so far}\\ \hline
 Z_1 & A z_1P_2\\
 \xi_{1,4}\,\delta_1^- & FQ_{14}z_1 T^{-1}a_4T\alpha P_2\\
 (1234)^7\,1\,1234 & FQ_{14}z_1 A a_5 A^{-1}\alpha P_2\\
 Z_2\,\xi_{2,1}\cdots\xi_{2,5}\,\zeta_{2,5}^{-1} & FQ_{14}z_1 Q_{21}\cdots Q_{24}T^{-1}\alpha T z_2\\
 \delta_2^+\,\zeta_{2,4}^{-1}\cdots\zeta_{2,1}^{-1} & FQ_{14}z_1\alpha a_5\alpha\\
 (\delta_1^-)^{-1} & F Q_{14}T^{-1}\alpha\\
 \zeta_{1,4}^{-1} & \alpha a_5a_4\alpha
\end{array}
\]
Substituting gives
\[
 h\big((z_8 F)_+\big)=\big((Yz_7)^{-1}\alpha a_4a_5\alpha\big)_+ .
\]
This is $\phi(L)$ with the opposite orientation. Indeed, starting
from $G=(\alpha a_5Yz_7)_+$, we obtain
$L=(\alpha a_5a_4a_5Yz_7)_+$ and
$\phi(L)=(\alpha a_5a_4\alpha Yz_7)_+$.
In $\Xgen$ the product is $\phi h\phi^{-1}$. Since $\phi$ fixes
the original cycle of $\delta_8^+$, the new cycle is
$\phi^{-1}(\phi(L))=L$.

We have thus obtained two consecutive paths, to $\delta_8^+$ and
$\delta_4^+$, with vanishing cycles $(L,L)$ in $\Xgen$ and
$(\phi(L),L)$ in $\Xsp$. To see that $c$ meets $L$ once, apply
$b^{-1}=\bar\tau_4^{-1}$ to $c$. The resulting arc downstairs joins $\alpha$ to
$\tilde\alpha_4$ and crosses the larger contour in
Figure~\ref{fig:sg} just once. Thus by the braid relation the
positive twist about $L$ takes $\phi(L)$ to $c$, so one more
exchange by \eqref{eq:exchange-left} in $\Xsp$ gives $(L,c)$.

In $\Xgen$ the two paths together give a matching path, since the
cycles agree up to isotopy in the complement of the base points
\cite[Section~8]{Auroux}. To compute the intersection of the
resulting Lagrangian sphere with a genus-two fiber, use the ruling
fiber over $z_8$. Before separating the two critical values at $z_8$
this is a component of the corresponding pencil member
\cite[Sections~3 and~4]{Auroux}. The only part of the matching path entering a small disk about
this pair of critical values is the final segment to $\delta_8^+$.
Thus we may let the two values coalesce for this computation.
At the chosen node the thimble meets the component transversely
once, as is clear in the local model $xy=t$ with thimble $y=\bar x$
and component $x=0$.
The assertion about algebraic vanishing cycles follows from
Lemma~\ref{lem:vanishing-span}.
\end{proof}

\medskip
\noindent\emph{Remark.}
For the first Horikawa pair, Proposition~\ref{prop:matching-path}
gives another proof of the first part of Corollary~C. Orient the
matching sphere
$\Lambda$ in $\Xgen$ so that $F\cdot[\Lambda]=1$, where $F$ is the
genus-two fiber class. Since $\Lambda$ is Lagrangian, $K\cdot[\Lambda]=0$.
As in \cite[Proposition~9.3]{smooth}, for every $z\in K^\perp$ the
class $z-(F\cdot z)[\Lambda]$ pairs trivially with both $K$ and $F$.
Thus, in the notation of Section~\ref{sec:sphere-span},
\[
 K^\perp=V_{\mathrm{gen}}\oplus\mathbb Z[\Lambda]
\]
as abelian groups. Lemma~\ref{lem:vanishing-span} now gives the result
for $\Xgen$, and Theorem~A, proved via Theorem~D, gives it for $\Xsp$.

\section{Hurwitz equivalence of the canonical pencils}\label{sec:hurwitz}

We now use the two vanishing cycles constructed in
Section~\ref{subsec:two-paths} to complete the proof of Theorem~D.
Let $s$ and $g$ be the positive Dehn twists about $S$ and $G$,
respectively. Recall that we wish to conjugate $B_1\cdot B_2$ by
$\phi$, leaving the other factors unchanged.

We first enlarge the disk in the base of the pencil containing the
critical values of $B_1$ and $B_2$ to include $\delta_8^+$ as well.
Indeed, we can exchange the two commuting twists $\delta_8^\pm$ and
bring $\delta_8^+$ to the front by a cyclic permutation, since the
product of all the factors is central. Moreover, $\delta_8^+$ commutes
with $\phi$, so we may include it among the factors to be conjugated.
Thus, putting
\[
 U=\delta_8^+\cdot B_1\cdot B_2,\qquad
 V=B_3\cdots B_6\cdot\delta_7^+\cdot\delta_7^-,
\]
we have
\begin{equation}\label{eq:split-words}
 W_{\mathrm{sp}}\sim U\cdot V\cdot\delta_8^-,
 \qquad W_{\mathrm{gen}}\sim{}^\phi U\cdot V\cdot\delta_8^- .
\end{equation}

Our first goal is to obtain $U\sim{}^{g\phi}U$. For this we will
use the path for $S$ and a full twist of a smaller disk containing
just nine of the 65 critical values of $U$. The extra twist $g$
arises from a lantern relation in the fiber of the pencil. The path
for $G$ on the other side of the separating circle, in the disk
corresponding to $V$, will then allow us to undo the conjugation by $g$.

\subsection{The choice of nine paths}\label{subsec:split}

Besides $\delta_8^+$, we will use four critical values from each of
$B_1$ and $B_2$, namely $\xi_{i,5},\delta_i^+,\delta_i^-,\zeta_{i,5}$.
We want to choose the paths to these nine critical values so that
we can construct $S$ using these paths alone. Moreover, since the full twist in
the disk containing these nine paths will leave the other 56 paths
unchanged, we want their vanishing cycles to be disjoint from both
$G$ and the support curve of $\phi$.

\begin{figure}[htb]
\centering
\begin{tikzpicture}[x=1cm,y=1cm,font=\small,line cap=round,line join=round]
\newcommand{\splitaxis}[1]{%
\draw[black!40] (-.44,0)--(#1,0);
\foreach \x in {0,.68,1.48,2.10,2.72,3.34} \fill (\x,0) circle (1.45pt);
\node[below=1pt] at (0,0) {$\alpha$};
\node[below=1pt] at (.68,0) {$\tilde\alpha_5$};
\foreach \x/\j in {1.48/4,2.10/3,2.72/2,3.34/1}
 \node[below=1pt] at (\x,0) {$\tilde\alpha_\j$};
\foreach \x/\i in {4.16/1,6.67/2}{
 \foreach \k in {0,...,4} \fill (\x+.31*\k,0) circle (1.38pt);
 \draw[fill=white,semithick] (\x+1.6,0) circle (1.9pt);
 \node[below=1pt] at (\x+.77,0) {$P_\i$};}}
\begin{scope}
\fill[black!8,rounded corners=11pt] (1.22,-.53) rectangle (8.59,.44);
\splitaxis{13.8}
\draw[thick,densely dotted,rounded corners=11pt] (1.22,-.53) rectangle (8.59,.44);
\draw[very thick] (-.4,0) .. controls (-.4,1.08) and (-.28,1.18) .. (.76,1.18)
 --(12.15,1.18) .. controls (12.88,1.18) and (13.01,1.01) .. (13.01,.10)
 .. controls (13.01,-.49) and (12.87,-.63) .. (12.25,-.63)
 -- (9.48,-.63) .. controls (8.22,-.63) and (9.33,.77) .. (8.06,.77)
 -- (1.85,.77) .. controls (.68,.77) and (1.56,-.63) .. (.55,-.63)
 .. controls (-.33,-.63) and (-.4,-.52) .. cycle;
\foreach \x/\i in {9.4/3,10.09/4,10.78/5,11.47/6}{
 \draw[fill=black!12] (\x,0) ellipse (.27 and .1);
 \node[below=1pt] at (\x,0) {$P_\i$};}
\foreach \x/\i in {12.37/7,13.49/8}{
 \draw[fill=white,semithick] (\x,0) circle (1.9pt);
 \node[below=1pt] at (\x,0) {$z_\i$};}
\draw[very thick] (0,0)--(.68,0);
\node at (4.91,-.82) {$N_1,N_2$};
\node at (11, .83) {$G$};
\end{scope}
\begin{scope}[xshift=2.45cm,yshift=-2.42cm]
\fill[black!8,rounded corners=11pt] (1.22,-.53) rectangle (6.07,.44);
\draw[thick,densely dotted,fill=black!8] (-.4,0) .. controls (-.4,1.08) and (-.28,1.18) .. (.76,1.18)
 --(7.78,1.18) .. controls (8.5,1.18) and (8.65,.97) .. (8.65,.10)
 .. controls (8.65,-.49) and (8.51,-.63) .. (7.89,-.63)
 -- (6.96,-.63) .. controls (5.8,-.63) and (6.76,.77) .. (5.59,.77)
 -- (1.85,.77) .. controls (.68,.77) and (1.56,-.63) .. (.55,-.63)
 .. controls (-.33,-.63) and (-.4,-.52) .. cycle;
\splitaxis{8.85}
\draw[thick,densely dotted,rounded corners=11pt] (1.22,-.53) rectangle (6.07,.44);
\node at (3.64,-.82) {$N_1$};
\node at (7.46,.77) {$M_2$};
\end{scope}
\end{tikzpicture}
\caption{Disks in $\Sigma$ over which the vanishing cycles lie after the exchanges \eqref{eq:four-paths}. Above, the shaded disk is disjoint from the
projection of $G$ and from the segment defining $\phi$.
Each small ellipse represents a group of six points.
Below, the two shaded disks have disjoint preimages supporting
the twists of $N_1$ and $M_2$, respectively.}
\label{fig:split-disks}
\end{figure}
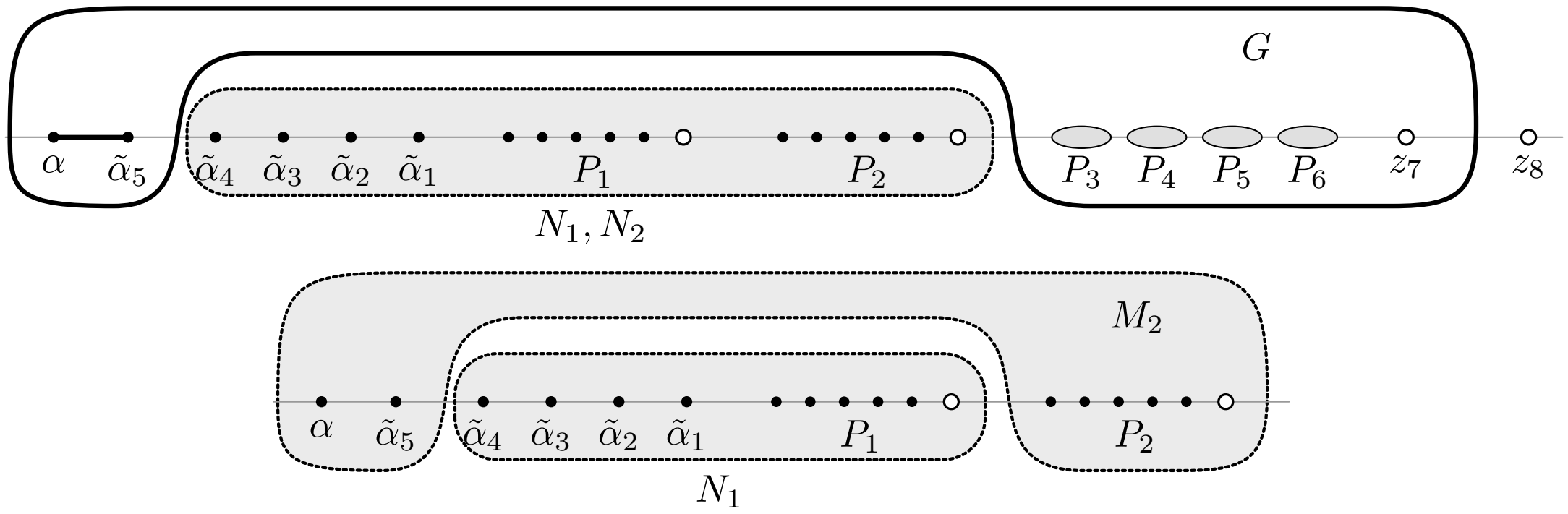

Consider the gap in the contour for $G$ in Figure~\ref{fig:sg}.
The points $\tilde\alpha_4,\ldots,\tilde\alpha_1$ and the two groups
$P_1,P_2$ lie in this gap (Figure~\ref{fig:split-disks}, top).
The arcs $\zeta_{i,j}$ for $1\le j\le4$ already lie in the gap.
The corresponding arcs $\xi_{i,j}$ wind around $\alpha$ and
$\tilde\alpha_5$ as well, and one of the four segments in the chain,
that for $\bar\tau_4$, has an endpoint at $\tilde\alpha_5$.
We shall move the whole chain to the five branch points of $P_i$.

\smallskip
\noindent\textit{Changing the paths in $B_i$.}
For $i=1,2$ write
\[
 B_i=\zeta_{i,1}\cdots\zeta_{i,5}\cdot
     \xi_{i,1}\cdots\xi_{i,4}\cdot X_i\cdot\Lambda,\qquad
 X_i=\xi_{i,5}\cdot\delta_i^+\cdot\delta_i^-,
\]
where $\Lambda=(\bar\tau_1\cdot\bar\tau_2\cdot\bar\tau_3\cdot\bar\tau_4)^5$.
First bring $X_i\cdot\Lambda$ to the left of
$\xi_{i,1},\ldots,\xi_{i,4}$ by \eqref{eq:exchange-left}.
Next move $\zeta_{i,1},\ldots,\zeta_{i,5}$ to the right of
$X_i\cdot\Lambda$ by \eqref{eq:exchange-right}. Recalling that
$Z_i=\zeta_{i,1}\cdots\zeta_{i,5}$, write $\Lambda_i={}^{Z_i}\Lambda$
for the resulting chain of twists repeated five times.
Finally, move $\Lambda_i\cdot\zeta_{i,1}\cdots\zeta_{i,4}$ past
$\zeta_{i,5}$ by \eqref{eq:exchange-right}. We obtain
\begin{equation}\label{eq:four-paths}
 B_i\sim
 \underbrace{{}^{Z_i}X_i\cdot u_i}_{M_i}\ \cdot\
 \underbrace{\Lambda_i\cdot\zeta_{i,1}\cdots\zeta_{i,4}\cdot
 {}^{p(X_i\cdot\Lambda)^{-1}}(\xi_{i,1}\cdots\xi_{i,4})}_{N_i},
\end{equation}
where
\[
 u_i={}^{p(\Lambda_i)Z_i}\zeta_{i,5}
     ={}^{Z_i p(\Lambda)}\zeta_{i,5}.
\]
Indeed, we can include $\zeta_{i,5}$ itself at the end of the
conjugating word, and $p(\Lambda_i)=Z_i p(\Lambda)Z_i^{-1}$.

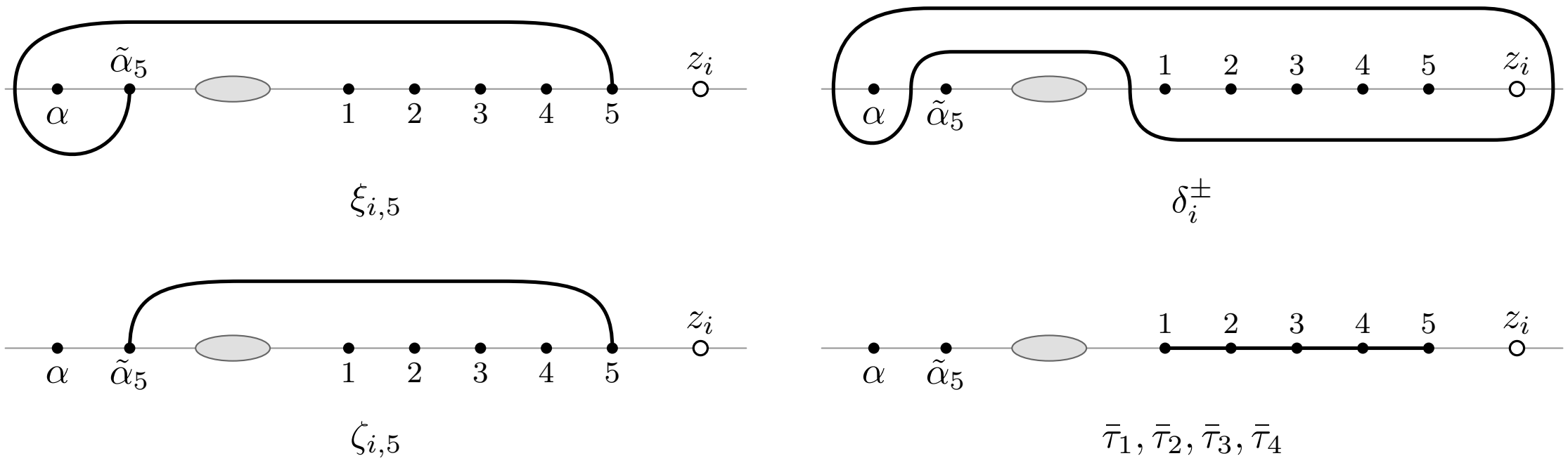
\begin{figure}[htbp]
\centering
\begin{tikzpicture}[x=1cm,y=1cm,font=\small,line join=round,line cap=round,
  strand/.style={line width=.95pt},every node/.style={inner sep=1pt}]
\def\labelside{1}
\newcommand{\dirow}[1][1]{%
  \draw[black!40,thin] (-.49,0)--(6.48,0);
  \draw[fill=black!12,draw=black!60,thin] (1.65,0) ellipse (.35 and .12);
  \foreach \x in {0,.68,2.74,3.36,3.98,4.60,5.22}
     \fill (\x,0) circle (1.5pt);
  \draw[fill=white,semithick] (6.05,0) circle (1.9pt);
  \node at (0,-.25) {$\alpha$};
  \node at (.68,{-.25*#1}) {$\tilde\alpha_5$};
  \foreach \x/\j in {2.74/1,3.36/2,3.98/3,4.60/4,5.22/5}
     \node[font=\scriptsize] at (\x,{.23*#1*\labelside}) {$\j$};
  \node at (6.05,.24) {$z_i$};}
\begin{scope}
 \dirow[-1]
 \draw[strand] (.68,0) .. controls (.68,-.82) and (-.40,-.82) .. (-.40,0)
  .. controls (-.40,.51) and (.05,.63) .. (.72,.63)
  -- (4.18,.63) .. controls (4.92,.63) and (5.22,.53) .. (5.22,0);
 \node at (3,-1.06) {$\xi_{i,5}$};
\end{scope}
\begin{scope}[xshift=7.68cm]
 \dirow
 \draw[strand] (-.38,0) .. controls (-.38,.56) and (-.03,.76) .. (.52,.76)
  --(5.70,.76) .. controls (6.22,.76) and (6.39,.52) .. (6.39,0)
  .. controls (6.39,-.34) and (6.20,-.48) .. (5.83,-.48)
  -- (2.89,-.48) .. controls (2.55,-.48) and (2.41,-.32) .. (2.41,0)
  .. controls (2.41,.27) and (2.25,.35) .. (1.96,.35)
  -- (.74,.35) .. controls (.47,.35) and (.35,.23) .. (.35,0)
  .. controls (.35,-.68) and (-.38,-.68) .. cycle;
 \node at (3,-1.06) {$\delta_i^\pm$};
\end{scope}
\begin{scope}[yshift=-2.44cm]
 \def\labelside{-1}
 \dirow
 \draw[strand] (.68,0) .. controls (.68,.53) and (1.02,.63) .. (1.72,.63)
 -- (4.18,.63) .. controls (4.92,.63) and (5.22,.53) .. (5.22,0);
 \node at (3,-.86) {$\zeta_{i,5}$};
\end{scope}
\begin{scope}[xshift=7.68cm,yshift=-2.44cm]
 \dirow
 \foreach \x/\y in {2.74/3.36,3.36/3.98,3.98/4.60,4.60/5.22}
   \draw[strand] (\x,0)--(\y,0);
 \node at (3,-.86) {$\bar\tau_1,\bar\tau_2,\bar\tau_3,\bar\tau_4$};
\end{scope}
\end{tikzpicture}
\caption{The vanishing cycles of $M_i$ and $\Lambda_i$ in
\eqref{eq:four-paths}, labelled by the original critical values.
The twists of Figure~\ref{fig:canonical-cycles} have been conjugated
by $Z_i$, and the twist labelled $\zeta_{i,5}$ has also been
conjugated by the full twist about the five points
$1,\ldots,5$ representing $\tilde q_{i,1},\ldots,\tilde q_{i,5}$.
The gray ellipse represents $\tilde\alpha_4,\ldots,\tilde\alpha_1$
for $i=1$, and these points together with $P_1$ for $i=2$.
The chain in the lower right panel occurs five times.}
\label{fig:di-curves}
\end{figure}

Figure~\ref{fig:di-curves} shows the vanishing cycles of $M_i$
and $\Lambda_i$ in this order. To read the figure, recall that
conjugating a twist by $Z_i$ amounts to applying $Z_i^{-1}$ to its
vanishing cycle. As in the construction of $S$, the successive
half-twists carry $\tilde\alpha_j$ to $\tilde q_{i,j}$, in order
from $j=5$ to $j=1$. Thus the oval for $\delta_i^\pm$ now encloses
$\alpha$ and $P_i$, and the four segments of the chain now join the
five consecutive points $\tilde q_{i,1},\ldots,\tilde q_{i,5}$.

Both arcs in Figure~\ref{fig:di-curves} join $\tilde\alpha_5$ to
$\tilde q_{i,5}$, passing above the intervening points.
In the arc labelled $\xi_{i,5}$ the detour around the six leftmost
branch points of Figure~\ref{fig:canonical-cycles} has become a
detour around $\alpha$ alone.

For the arc labelled $\zeta_{i,5}$, recall that the original arc
passes below $\tilde\alpha_4,\ldots,\tilde\alpha_1$. Its image by
$Z_i^{-1}$ therefore passes below $\tilde q_{i,1},\ldots,\tilde q_{i,4}$.
To obtain the arc for $u_i$ we must still apply $p(\Lambda_i)^{-1}$.
Since $p(\Lambda_i)$ covers the full twist of the five branch points
of $P_i$, its inverse takes this portion of the arc above the first
four points, as shown in the lower left panel.

\smallskip
\noindent\textit{The remaining paths.}
We check that all 28 vanishing cycles of $N_i$ lie over the shaded
disk at the top of Figure~\ref{fig:split-disks}, and for $i=1$ even
over the smaller shaded disk at the bottom. We have already seen
this for $\Lambda_i$ and $\zeta_{i,1},\ldots,\zeta_{i,4}$. By
\eqref{eq:four-paths}, the last four vanishing cycles are obtained
by applying $p(X_i\cdot\Lambda)$ to the original vanishing cycles
of $\xi_{i,1},\ldots,\xi_{i,4}$.

We follow the four arcs downstairs in $\Sigma$. Write $F$ for
the disk about the six leftmost branch points and $A$ for the
smaller disk about $\tilde\alpha_5,\ldots,\tilde\alpha_1$.
Denote by $T_F,T_A$ the positive twists about their boundaries,
and by $T_{Fz_i}$ the twist about the oval in
Figure~\ref{fig:canonical-cycles}. Recall that the $\xi$ arcs are
the images of the $\zeta$ arcs by $T_F^{-1}$. Thus if $h$ is the
half-twist about the arc of $\zeta_{i,5}$, the half-twist about
the arc of $\xi_{i,5}$ is $T_F h T_F^{-1}$. Starting with the four
arcs of $\zeta_{i,1},\ldots,\zeta_{i,4}$, we must therefore apply
\begin{equation}\label{eq:gap-motion}
 T_F^{-1}(T_F h T_F^{-1})\,T_{Fz_i} T_A
       =(h T_A)(T_F^{-1}T_{Fz_i}),
\end{equation}
since $\delta_i^+\delta_i^-$ covers $T_{Fz_i}$ and $p(\Lambda)$
covers $T_A$, which commutes with both $T_F$ and $T_{Fz_i}$.

First consider $h T_A$. The twist $T_A$ takes the arc of
$\zeta_{i,5}$, which passes below $\tilde\alpha_4,\ldots,\tilde\alpha_1$,
to the arc from $\tilde\alpha_5$ to $\tilde q_{i,5}$ passing
above all the intervening points, as in the lower left panel of
Figure~\ref{fig:di-curves}. Denoting the half-twist about this
latter arc by $b$, we have
\[
                   h T_A=T_A b=b\,T_{b(A)} .
\]
The arc of $b$ is disjoint from our four arcs. Moreover, $b$ takes
$A$ to the disk obtained by joining $\tilde q_{i,5}$ to the group
$\tilde\alpha_4,\ldots,\tilde\alpha_1$ by a band above the intervening
points. Thus $T_{b(A)}$ is supported entirely in the shaded disk,
and the four arcs still lie to the left of $z_i$.

Finally, $T_F^{-1}T_{Fz_i}$ pushes $z_i$ once counterclockwise
around $F$, approaching it above the intervening points. We can draw the path of $z_i$ so that it first meets the
four arcs on its way back, as it passes upwards between
$\tilde\alpha_1$ and $\tilde q_{1,1}$. From then on the motion
can be supported entirely in the shaded disk, so the four arcs
remain in this disk. This completes the verification that all the
vanishing cycles of $N_i$ lie over the shaded disks of
Figure~\ref{fig:split-disks}.

On the other hand, all four curves of $M_i$ lie over the disk
obtained by joining a small disk about $\alpha,\tilde\alpha_5$
to one about $P_i$ by a band above the intervening points.
For $i=2$ this disk misses the one supporting $N_1$, as shown at
the bottom of Figure~\ref{fig:split-disks}. We can therefore
exchange $N_1$ and $M_2$ without changing any of the twists.
Thus
\begin{equation}\label{eq:nine-paths}
 U\sim M\cdot N,\qquad M=\delta_8^+\cdot M_1\cdot M_2,\qquad
 N=N_1\cdot N_2 ,
\end{equation}
where each factor of $N$ commutes with both $g$ and $\phi$.

\begin{samepage}
Observe that the factors labelled $\delta_1^+$ in $M_1$ and
$\delta_2^-$ in $M_2$ are precisely
$l=Z_1\delta_1^+Z_1^{-1}$ and $r=Z_2\delta_2^-Z_2^{-1}$.
Thus the construction of $S$ in Section~\ref{subsec:two-paths}
can be carried out entirely within the nine paths of $M$.
Indeed, bring $l$ and $r$ to the front in this order by
\eqref{eq:exchange-left} and apply \eqref{eq:exchange-right} to
the pair to obtain $lrl^{-1}=s$ as the first factor.
\par\end{samepage}

\subsection{A lantern relation and a full twist}\label{subsec:lantern}

We next compute the monodromy around the nine critical values of $M$.
We will see that the product of the four twists of $M_i$ moves the
disk containing $\alpha,\tilde\alpha_5$ once around $P_i$, apart
from a twist inside $P_i$. By arranging for the two arcs to approach
$\tilde q_{i,5}$ from the same side, we have made this last twist
disjoint from all four vanishing cycles.

\smallskip
\noindent\textit{The product of the four twists.}
Write $C$ for a small disk about $\alpha,\tilde\alpha_5$.
For the moment we work downstairs in $\Sigma$, in the disk joining
$C$ to $P_i$ above the intervening points. Indeed, the two factors
labelled $\delta_i^\pm$ are consecutive in $M_i$ and together lift
a single twist about the oval, while the other two factors lift
half-twists.

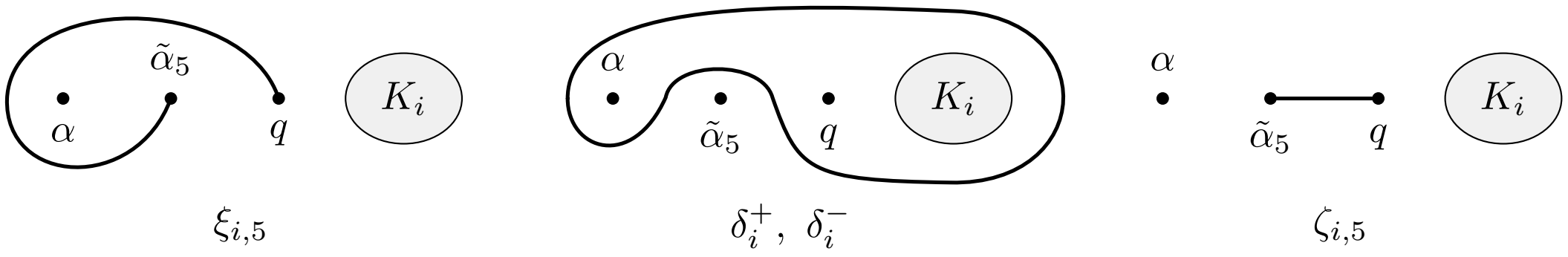
\begin{figure}[htbp]
\centering
\begin{tikzpicture}[scale=.96,font=\small,line cap=round]
\foreach \x in {0,5.1,10.2}{
 \begin{scope}[xshift=\x cm]
 \foreach \t/\lab in {0/\alpha,1/\tilde\alpha_5,2/q}{
 \fill (\t,0) circle (1.65pt);
 \ifdim\x pt=0pt
   \ifnum\t=1 \node at (1,.36) {$\lab$};
   \else \node at (\t,-.32) {$\lab$};\fi
 \else
   \ifnum\t=0 \node at (0,.34) {$\lab$};
   \else \node at (\t,-.36) {$\lab$};\fi
 \fi}
 \filldraw[fill=black!6] (3.16,0) ellipse (.54 and .42);
 \node at (3.16,0) {$K_i$};
 \end{scope}}
\draw[line width=.95pt,black] (1,0) .. controls (.67,-.89) and (-.55,-.81) .. (-.52,0)
 .. controls (-.47,.99) and (1.67,.99) .. (2,0);
\begin{scope}[xshift=5.1cm]
\draw[line width=.95pt,black] (-.42,0) .. controls (-.42,.95) and (1.69,.87) .. (3.17,.81)
 .. controls (4.56,.76) and (4.48,-.81) .. (3.13,-.78)
 .. controls (1.82,-.76) and (1.72,-.68) .. (1.48,.01)
 .. controls (1.38,.36) and (.56,.36) .. (.49,.01)
 .. controls (.18,-.68) and (-.42,-.48) .. (-.42,0);
\end{scope}
\draw[line width=.95pt,black] (11.2,0)--(12.2,0);
\node at (1.65,-1.18) {$\xi_{i,5}$};
\node at (6.75,-1.18) {$\delta_i^+,\ \delta_i^-$};
\node at (11.85,-1.18) {$\zeta_{i,5}$};
\end{tikzpicture}
\caption{The four vanishing cycles of $M_i$, after bringing
$q=\tilde q_{i,5}$ to the front of $P_i$. The shaded disk $K_i$
contains $\tilde q_{i,1},\ldots,\tilde q_{i,4}$ and $z_i$.}
\label{fig:four-arcs}
\end{figure}

Straighten the band joining the two disks and move
$q=\tilde q_{i,5}$ to the left of the other four branch points of
$P_i$, passing above them. This is just a change of coordinates
in the picture of the fiber. The arc labelled $\zeta_{i,5}$ is now
the straight segment from $\tilde\alpha_5$ to $q$. The four points
we have passed over and the puncture $z_i$ lie in a disk $K_i$
disjoint from both arcs and contained in the oval
(Figure~\ref{fig:four-arcs}).

Denote by $a,b$ the positive half-twists about the segments
$[\alpha,\tilde\alpha_5]$ and $[\tilde\alpha_5,q]$ respectively.
Number the four objects $\alpha,\tilde\alpha_5,q,K_i$ from left to
right, and let $T_{j\ldots k}$ denote the positive twist about the
boundary of a disk enclosing consecutive objects $j$ through $k$.
The first arc in Figure~\ref{fig:four-arcs} is the image of the last
one by $a^2$, and the middle oval is the image by $a$ of the oval
enclosing the last three objects. Thus $p(M_i)$ covers the braid
\[
 (a^{-2}ba^2)(a^{-1}T_{234}a)b
          =a^{-2}ba\,T_{234}\,ab .
\]

To compute $ba\,T_{234}\,ab$, first shrink $K_i$ to a point
and let $c$ be the positive half-twist on the last segment.
Since $T_{234}=bc^2bc^2$, the braid relations give
\[
 ba(bc^2bc^2)ab
 =ab c^2(aba)c^2 b
 =(ab c^2ba)(bc^2b)
 =T_{1234}T_{34}^{-1}.
\]
Indeed the first parenthesis moves the first point once around
the last three, and the second moves the second point around the
last two. To complete the full twist we need only twist the last
two points about each other.

Throughout these motions $K_i$ moves as a rigid disk, so to
restore it we need only keep track of its rotation about its center. On the left $T_{234}$ gives it one full
turn, whereas on the right the turns due to $T_{1234}$ and
$T_{34}^{-1}$ cancel. Thus we must include one positive twist
$T_{K_i}$ about its boundary on the right. Since $a^2$ is the
twist $T_C$ about the boundary of $C$, we conclude that $p(M_i)$
covers
\begin{equation}\label{eq:four-product}
                  T_{CP_i}T_C^{-1}T_{P_i}^{-1}T_{K_i},
\end{equation}
where $T_{CP_i}$ is the twist about the boundary of the disk
joining $C$ to $P_i$.

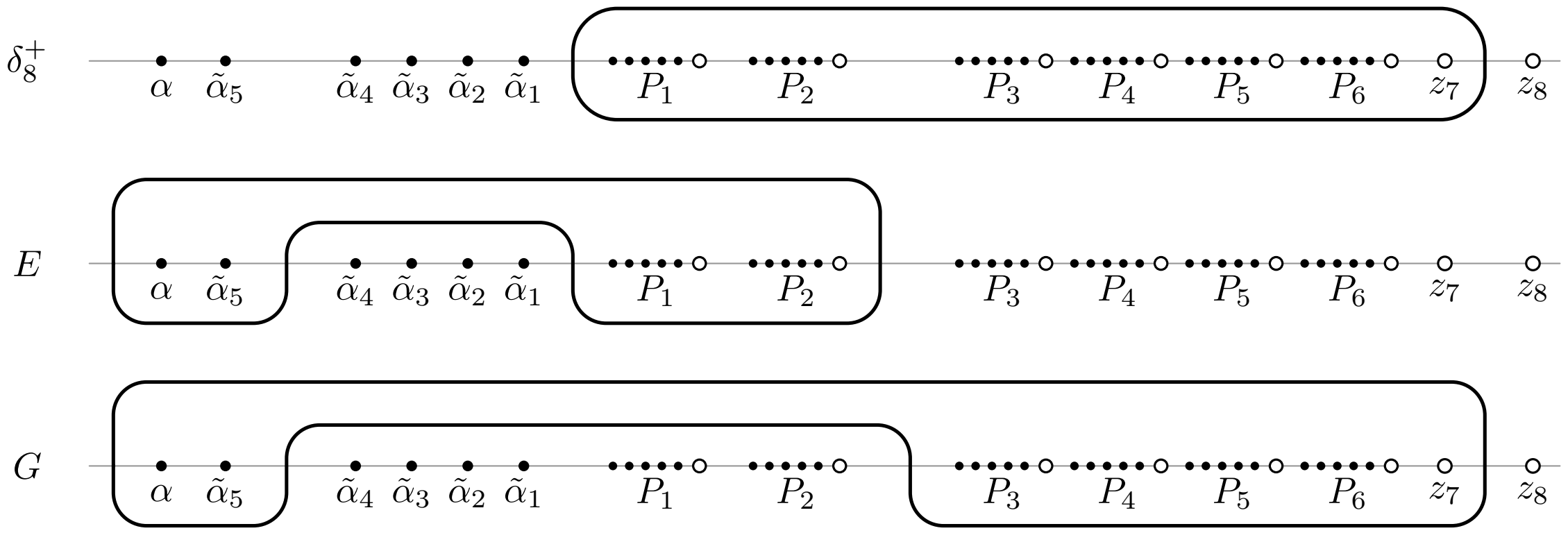
\begin{figure}[htbp]
\centering
\begin{tikzpicture}[x=.954cm,y=1cm,font=\small,line join=round,line cap=round,
  contour/.style={line width=.95pt},every node/.style={inner sep=1pt}]
\newcommand{\lanternrow}{%
 \draw[black!40,thin] (-.72,0)--(13.97,0);
 \foreach \x in {0,.64,1.94,2.50,3.06,3.62}
     \fill (\x,0) circle (1.45pt);
 \node at (0,-.26) {$\alpha$};
 \foreach \x/\j in {.64/5,1.94/4,2.50/3,3.06/2,3.62/1}
     \node at (\x,-.26) {$\tilde\alpha_\j$};
 \foreach \x/\i in {4.51/1,5.91/2,7.97/3,9.12/4,10.27/5,11.42/6}{
   \begin{scope}[shift={(\x,0)}]
    \foreach \j in {0,...,4} \fill (.163*\j,0) circle (1.16pt);
    \draw[fill=white,semithick] (.865,0) circle (1.72pt);
    \node at (.43,-.26) {$P_\i$};
   \end{scope}}
 \foreach \x/\i in {12.82/7,13.70/8}{
    \draw[fill=white,semithick] (\x,0) circle (1.83pt);
    \node at (\x,-.26) {$z_\i$};}}
\begin{scope}
 \lanternrow
 \node at (-1.34,0) {$\delta_8^+$};
 \draw[contour,rounded corners=12pt] (4.11,-.56) rectangle (13.22,.5);
\end{scope}
\begin{scope}[yshift=-1.93cm]
 \lanternrow
 \node at (-1.34,0) {$E$};
 \draw[contour,rounded corners=9pt] (-.48,0)--(-.48,.80)--(7.18,.80)
  --(7.18,-.57)--(4.11,-.57)--(4.11,.39)--(1.25,.39)
  --(1.25,-.57)--(-.48,-.57)--(-.48,0);
\end{scope}
\begin{scope}[yshift=-3.86cm]
 \lanternrow
 \node at (-1.34,0) {$G$};
 \draw[contour,rounded corners=9pt] (-.48,0)--(-.48,.80)--(13.22,.80)
  --(13.22,-.57)--(7.48,-.57)--(7.48,.39)--(1.25,.39)
  --(1.25,-.57)--(-.48,-.57)--(-.48,0);
\end{scope}
\end{tikzpicture}
\caption{The lantern relation \eqref{eq:lantern} uses the $+$ lifts of
these three contours. (Neither lift of $E$ is a vanishing cycle.)}
\label{fig:lantern}
\end{figure}

The first three twists in \eqref{eq:four-product} turn the two
disks together once and undo the turn of each about its own center.
Equivalently, $C$ goes once counterclockwise around $P_i$ without
rotating, while $P_i$ stays fixed. The two successive motions of $C$
around $P_1$ and $P_2$ give the motion around their union, since
the product of the two meridians based above the real axis is a
meridian of the whole group. The twist
about $K_1$ is disjoint from the second motion. Thus, writing $P$
for the disk about $P_1,P_2$ and $E$ for the contour enclosing $C$
and $P$ in Figure~\ref{fig:lantern}, we find that $p(M_1\cdot M_2)$
covers
\[
                    T_E T_C^{-1}T_P^{-1}T_{K_1}T_{K_2}.
\]

\smallskip
\noindent\textit{The lantern.}
To see how $\delta_8^+$ enters the calculation, let $Z$ be the
disk about $P_3,\ldots,P_6$ and $z_7$. In the notation of
Section~\ref{subsec:two-paths} we have
\[
 C=\alpha a_5,\qquad P=P_1P_2,\qquad Z=P_3P_4P_5P_6z_7 .
\]
The contour $E$ encloses $C$ and $P$, and the projection of $G$
encloses $C$ and $Z$, passing above $P$. The third contour we need
encloses $P$ and $Z$. This is precisely the oval for $\delta_8^\pm$,
drawn around the complementary set of points on the sphere.
Moreover $\delta_8^+$ is the twist about the $+$ lift of this
contour. Indeed, $FPZz_8=1$, so $z_8 F=(PZ)^{-1}$, and passing
from $Fz_8$ to $z_8 F$ does not change the initial sheet.

Join $C,P,Z$ in order by bands above the intervening points and
denote the outer boundary by $O$. Removing the interiors of $C,P,Z$
gives a four-holed sphere containing the three contours of
Figure~\ref{fig:lantern}. Since the three disks contain respectively
2, 10 and 20 branch points, the four-holed sphere lifts to two
disjoint copies, labelled $+$ and $-$ using paths of access from above.

Write $e_\pm$ for the twists about the two lifts of $E$ and
$s_\pm,y_\pm,o_\pm$ for those about the lifts of the boundaries of
$P,Z$ and the outer disk, respectively. The two lifts of $\partial C$
are isotopic to the lift of $[\alpha,\tilde\alpha_5]$, so both
give the same twist $\phi$. Recall that $S$ is the $-$ lift of
$\partial P$, so $s=s_-$. Both $G$ and the vanishing cycle of
$\delta_8^+$ lie in the interior of the $+$ copy. The classical
lantern relation on this copy gives
\begin{equation}\label{eq:lantern}
                  \delta_8^+\,e_+\,g=\phi\,s_+\,y_+\,o_+ .
\end{equation}
To check the order, shrink $C,P,Z$ to points and let $\sigma_1,\sigma_2$
be the consecutive positive half-twists. The arc from $C$ to $Z$
above $P$ is the image of the second segment by $\sigma_1$, so
the left-hand side becomes
$\sigma_2^2\sigma_1^2(\sigma_1^{-1}\sigma_2^2\sigma_1)
=(\sigma_2\sigma_1)^3$.

\begin{lemma}\label{lem:nine-product}
Let $R$ be the product of the twists about the two lifts of
$\partial K_1$ and the two lifts of $\partial K_2$.
The product of the nine factors of $M$ is
\begin{equation}\label{eq:nine-product}
             p(M)=R\,y_+o_+e_-\,g^{-1}s^{-1}\phi^{-1}.
\end{equation}
The factors on the right-hand side commute pairwise.
Moreover, $R,y_+,o_+$ and $e_-$ commute with every factor of $M$.
\end{lemma}

\begin{proof}
Recall that $p(M_1\cdot M_2)$ covers
$T_E T_C^{-1}T_P^{-1}T_{K_1}T_{K_2}$. Each contour encloses an
even number of branch points, so the twist about it lifts to the
product of the twists about its two lifts. Here we choose the lift
which is the identity outside the preimage of the supporting disk.
Thus
\[
 p(M_1\cdot M_2)=R\,(e_+s_+^{-1}\phi^{-1})(e_-s_-^{-1}\phi^{-1}).
\]
Multiplying on the left by $\delta_8^+$ and using
\eqref{eq:lantern} to replace $\delta_8^+ e_+$ by
$\phi s_+y_+o_+g^{-1}$ gives \eqref{eq:nine-product}.

For the first commutativity assertion, the two interior curves
giving $g$ and $e_-$ lie on opposite sheets of the four-holed
sphere. The other twists are about boundary components or are
supported inside the preimage of $P$ away from its boundary.

For the second assertion, the eight curves of $M_1\cdot M_2$
project to the interior of $E$, so they miss the curves of
$y_+,o_+$ and $e_-$. The vanishing cycle of $\delta_8^+$ misses
these three curves as well, since it lies in the interior of
the $+$ copy of the four-holed sphere. Finally, $\partial K_i$
misses the two arcs and the oval of Figure~\ref{fig:four-arcs},
and lies inside $P_i$, away from the four curves of the other
block and from the contour enclosing $P$ and $Z$.
\end{proof}

\begin{proof}[Proof of Theorem~D]
Recall from \eqref{eq:split-words} that we wish to pass from
$U\cdot V$ to $ {}^\phi U\cdot V$, leaving $\delta_8^-$ unchanged.
By \eqref{eq:nine-paths} we have $U\sim M\cdot N$. The path for
$S$ constructed in Section~\ref{subsec:two-paths} gives $s$ as a
factor after exchanges within $M$, and $s$ commutes with $p(M)$ by
Lemma~\ref{lem:nine-product}. Thus Lemma~\ref{lem:pencil-conjugation}
gives $M\sim{}^s M$, or equivalently $M\sim{}^{s^{-1}}M$.

We now perform a full twist of the disk corresponding to the
nine paths. Since $p({}^{s^{-1}}M)=p(M)$, this conjugates the nine
factors by $p(M)^{-1}$. In view of \eqref{eq:nine-product} the
conjugation by $s^{-1}$ cancels, and by Lemma~\ref{lem:nine-product}
the twists $R,y_+,o_+,e_-$ have no effect. Thus
\[
 M\sim{}^{s^{-1}}M\sim{}^{p(M)^{-1}s^{-1}}M={}^{g\phi}M .
\]
Since each factor of $N$ commutes with both $g$ and $\phi$, we obtain
\[
 U\sim M\cdot N\sim{}^{g\phi}M\cdot N
       ={}^{g\phi}(M\cdot N)\sim{}^{g\phi}U .
\]

It remains to undo the conjugation by $g$. By
Lemma~\ref{lem:nine-product}, $g$ commutes with $p(M)$, and we
have seen that it commutes with each factor of $N$. Thus $g$
commutes with $p(U)$, and also with $p({}^\phi U)$ since $g$
and $\phi$ commute.

The construction of $G$ in Proposition~\ref{prop:two-paths} takes
place entirely within $V$. We can therefore bring $g$ to the front
of $V$ by Hurwitz moves within $V$. Applying
\eqref{eq:exchange-left} twice gives
\[
 {}^{g\phi}U\cdot(g)\sim(g)\cdot{}^\phi U
                         \sim{}^\phi U\cdot(g),
\]
where the second exchange leaves $g$ unchanged by the preceding
paragraph. Undoing the moves in $V$ now gives
\[
 W_{\mathrm{sp}}\sim U\cdot V\cdot\delta_8^-
 \sim{}^{g\phi}U\cdot V\cdot\delta_8^-
 \sim{}^\phi U\cdot V\cdot\delta_8^-\sim W_{\mathrm{gen}} .
 \qedhere
\]
\end{proof}

\appendix
\section{A computer verification of Theorem~D}\label{app:verification}

The ancillary files accompanying this paper give an alternative way
to check Theorem~D. We first describe the contents of the directory
\texttt{hurwitz\_verify}. The file \texttt{moves.txt} lists $11{,}508$
elementary Hurwitz moves taking $W_{\mathrm{sp}}$ to $W_{\mathrm{gen}}$.
Read the list from left to right. For $i>0$, the entry $i$ prescribes
\eqref{eq:exchange-left} and the entry $-i$ prescribes
\eqref{eq:exchange-right}, applied to the two factors currently in
positions $i$ and $i+1$, numbered from~1.

The script \texttt{generate.py} produces this list by following the proof
of Theorem~D. In particular, it constructs the path for $S$ within
the nine paths of $M$, performs the full twist of
Section~\ref{subsec:lantern}, and uses
\eqref{eq:g-choices} and \eqref{eq:g-turns} to construct the path
for $G$ in Section~\ref{subsec:two-paths}. Whenever we set paths
aside, the script moves the corresponding factors to the end of
the block by \eqref{eq:exchange-left}, leaving the retained factors
unchanged.

There is one minor difference in the implementation of
\eqref{eq:split-words}. After exchanging $\delta_8^+$ and $\delta_8^-$,
we bring $\delta_8^+$ to the front by \eqref{eq:exchange-left}.
This conjugates both right-hand sides of \eqref{eq:split-words}
by $(\delta_8^+)^{-1}$. Since Hurwitz moves commute with simultaneous
conjugation, we can carry out the proof unchanged and simply undo
these initial exchanges at the end.

By default the C++ program \texttt{verify.cpp} first performs all
$11{,}508$ moves starting from $W_{\mathrm{sp}}$ and compares the
result with $W_{\mathrm{gen}}$, factor by factor. It then checks
the same identity more efficiently by working from both ends of
the list. It applies the first $6{,}446$ moves to $W_{\mathrm{sp}}$
and undoes the last $5{,}062$ moves in reverse order starting from
$W_{\mathrm{gen}}$, then compares the two resulting factorizations.
The comparison takes place just after $g$ has been moved to the
left across the 65 factors of $U$ and back to the right, before we
undo the construction of the path for $G$.

Write $t_j$ for the $j$-th twist of $W_{\mathrm{sp}}$ and $c_j$
for its vanishing cycle. The program records each factor as
$p\,t_j\,p^{-1}$, where $p$ is a word in $t_1,\ldots,t_{196},\phi$
and their inverses. When working from both ends, the two factors
in each of the 196 positions are conjugates of the same $t_j$.
In the last 130 positions the conjugating words themselves agree
after free cancellation.

In the first 66 positions, corresponding
to the 65 factors of $U$ and the twist $g$, the two conjugating
words $p$ and $q$ differ. To see that $p\,t_j\,p^{-1}=q\,t_j\,q^{-1}$ we
compare the curves $p^{-1}(c_j)$ and $q^{-1}(c_j)$, following the
convention of Section~\ref{subsec:pencil-words}. Applying the
successive twists to $c_j$ as in Section~\ref{subsec:two-paths}
gives two words in the meridians, each with a specified starting
sheet. In every case the reduced words agree up to cyclic
permutation and possibly reversal of orientation, with the starting
sheet adjusted accordingly. Thus the two curves are freely homotopic
up to orientation in $\widetilde\Sigma$, hence isotopic, and the
corresponding Dehn twists agree.

The Lean files in the subdirectory \texttt{lean} use Mathlib to
check the calculation starting from both ends. The theorem in \texttt{Main.lean} holds in any group
in which one can associate
an element to each loop subject to four conditions, stated in
\texttt{Algebra.lean}. Reduction, cyclic permutation and reversal of
the loop must leave the element unchanged, and the action of a
Dehn twist on loops must correspond to conjugation in the group.
The accompanying note \texttt{algebraic\_check.pdf} explains why
these conditions hold for Dehn twists and how to identify the curves
in \texttt{Page.lean} with those of Figure~\ref{fig:canonical-cycles}.

Finally, \texttt{second.py} checks some intermediate steps of the
proof, including the successive images of $G$ in the table following
\eqref{eq:g-turns} and the effect on each factor of $M$ of the two
successive conjugations in Section~\ref{subsec:lantern}.

\medskip
\noindent\textbf{A shorter sequence of Hurwitz moves.}
In \texttt{shorter\_verify}, the file \texttt{moves.txt}
gives a sequence of $1{,}462$ elementary Hurwitz moves taking
$W_{\mathrm{sp}}$ to $W_{\mathrm{gen}}$, with the same conventions as above.
Most of the saving comes from a different choice of vanishing path
for $G$, which allows us to bring $g$ to the front of $V$ in 293
moves instead of $4{,}866$. We also perform the operations on the
nine paths of Section~\ref{subsec:lantern} between the blocks $B_1$
and $B_2$, bringing four factors to the end of $B_1$ and four to
the beginning of $B_2$, and inserting $\delta_8^+$ immediately
after these eight factors.

The C++ program \texttt{verify.cpp} performs all $1{,}462$ moves.
The Lean verification compares the factorizations obtained by applying
the first 812 moves to $W_{\mathrm{sp}}$ and undoing the last 650
moves starting from $W_{\mathrm{gen}}$. This second Lean project is self-contained,
using only Lean's standard library. The group axioms are stated in \texttt{Group.lean}. The file \texttt{README.md}
in each directory gives instructions for running the checks.

\end{document}